\documentclass[11pt,reqno]{amsart}
\usepackage[margin=1in]{geometry}
\usepackage{amssymb,mathtools}
\usepackage{graphicx}
\usepackage{microtype}
\usepackage{mathrsfs}
\usepackage{color}
\usepackage{tabularx}
\usepackage{makecell}
\usepackage{placeins}
\usepackage[hidelinks]{hyperref}
\allowdisplaybreaks[3]

\newcommand{\beq}[1]{\begin{equation} \label{#1}}
\newcommand{\eeq}{\end{equation}}
\newcommand{\bea}{\bed\begin{array}{rl}}
\newcommand{\eea}{\end{array}\eed}
\newcommand{\bed}{\begin{displaymath}}
\newcommand{\eed}{\end{displaymath}}
\newcommand{\barray}{\begin{array}{ll}}
\newcommand{\earray}{\end{array}}
\newcommand{\disp}{\displaystyle}
\newcommand{\ad}{&\hskip-2\arraycolsep\disp{}}
\newcommand{\aad}{&\hskip-2\arraycolsep\disp{}}
\newcommand{\beqa}[1]{\begin{equation}\label{#1}\barray}
\newcommand{\eeqa}{\earray\end{equation}}
\newcommand{\al}{\alpha}
\newcommand{\e}{\varepsilon}

\newcommand{\sg}{\sigma}
\newcommand{\Sg}{\Sigma}
\newcommand{\ga}{\gamma}
\newcommand{\Ga}{\Gamma}
\newcommand{\dl}{\delta}
\newcommand{\Dl}{\Delta}

\def\phi{\varphi}
\newcommand{\dini}{\varpi}
\def\indi{{\bf 1}}
\def\half{\frac{1}{2}}

\newcommand{\CA}{{\mathcal A}}
\newcommand{\CF}{{\mathcal F}}
\newcommand{\CM}{\mathcal{M}}

\newcommand{\I}{\mathcal{I}}

\newcommand{\CB}{\mathcal{B}}

\newcommand{\CL}{\mathcal{L}}

\newcommand{\CE}{\mathcal{E}}

\newcommand{\CD}{\mathcal{D}}
\newcommand{\CR}{\mathcal{R}}
\newcommand{\CS}{\mathcal{S}}

\newcommand{\CH}{\mathcal{H}}

\newcommand{\CG}{\mathcal{G}}

\newcommand{\CW}{\mathcal{W}}
\newcommand{\CI}{\mathcal{I}}

\newcommand{\EE}{{\mathbb E}}
\newcommand{\PP}{{\mathbb P}}

\newcommand{\rr}{{\mathbb R}}
\newcommand{\QQ}{{\mathbb Q}}

\newcommand{\wdt}{\widetilde}
\newcommand{\wdh}{\widehat}

\newcommand{\diag}{{\rm diag}}

\numberwithin{equation}{section}
\theoremstyle{plain}
\newtheorem{theorem}{Theorem}[section]
\newtheorem{thm}[theorem]{Theorem}
\newtheorem{lem}[theorem]{Lemma}
\newtheorem{cor}[theorem]{Corollary}
\newtheorem{prop}[theorem]{Proposition}

\newtheorem{defn}[theorem]{Definition}
\newtheorem{ass}[theorem]{Assumption}
\theoremstyle{definition}
\newtheorem{rem}[theorem]{Remark}

\newcommand{\thmref}[1]{Theorem~{\rm \ref{#1}}}
\newcommand{\lemref}[1]{Lemma~{\rm \ref{#1}}}

\newcommand{\corollaryref}[1]{Corollary~{\rm \ref{#1}}}
\newcommand{\propref}[1]{Proposition~{\rm \ref{#1}}}
\newcommand{\defref}[1]{Definition~{\rm \ref{#1}}}

\newcommand{\assmref}[1]{Assumption~{\rm \ref{#1}}}
\newcommand{\secref}[1]{Section~{\rm \ref{#1}}}

\newcommand{\appref}[1]{Appendix~{\rm \ref{#1}}}

\DeclareMathOperator*{\Tr}{Tr}

\newcommand{\proofstep}[1]{\par\smallskip\noindent\textit{#1.}\ }

\begin{document}

\title[Degenerate multiscale diffusions]{Poisson equations under sharp Dini conditions and limit theorems for multiscale degenerate diffusions}
\author{Hongjiang Qian}
\address{Department of Mathematics, Wayne State University, Detroit, MI 48202, United States}
\email{hjqian@wayne.edu}
\thanks{The author was supported by a start-up fund from Wayne State University.}
\subjclass[2020]{Primary 60F17, 60H10; Secondary 60J60, 35B65}
\keywords{Multiscale diffusions, Poisson equation, degenerate noise, Dini continuity, sharp regularity, controllable diffusions, diffusion approximation, normal deviations, kinetic Langevin dynamics}

\begin{abstract}
This work investigates the regularity of parameter-dependent Poisson equations associated with diffusions driven by degenerate noise. Under a weighted contraction condition and suitable growth conditions, we establish the joint $C^2$ regularity of the solution in the parameter and the state variable when the second derivatives of the drift, the diffusion coefficient and the source term are Dini continuous in the state variable. The Dini condition is strictly weaker than H\"older continuity and is sharp within the class of concave moduli. For every concave modulus of continuity failing the Dini condition, we construct counterexamples in which the solution is not twice differentiable in the parameter. Moreover, even with smooth coefficients, exponential convergence to equilibrium in every Wasserstein distance of finite order does not guarantee this regularity. However, without the contraction condition, the same regularity persists for controllable diffusions with degenerate additive noise, such as nonconvex kinetic Langevin dynamics. This regularity is then used to establish diffusion approximations and normal deviations for fully coupled multiscale degenerate diffusions with correlated noise.
\end{abstract}

\maketitle
\tableofcontents

\section{Introduction}
Fast-slow stochastic differential equations (SDEs) arise naturally in molecular dynamics, random environments, and the dimension reduction of stochastic systems with hidden variables \cite{FW12,PS08}. A central problem in this setting is to identify the effective dynamics for the slow component along with the fluctuations around this limit. The standard approach relies on a Poisson equation associated with the generator of the fast process with the slow variable frozen \cite{PV01,PV03}. While the regularity of its solutions is well understood when the diffusion coefficient of the fast process is uniformly elliptic \cite{PV01,PV03,RX21,CDGOS26}, noise in many applications acts only on a subset of the fast coordinates, for instance, in the kinetic Langevin equation, where noise enters the velocity but not the position. In such degenerate regimes, existing results typically require the frozen fast process to be dissipative in the Euclidean norm, and the coefficients to be globally Lipschitz with bounded derivatives \cite{RSX21,HLLS23,HLS25}. However, these conditions fail in many models of interest. Examples include kinetic Langevin equations with nonconvex potentials and diffusions with polynomially growing drifts.

Let $d_1,d_2,n_1,n_2\geq1$ be integers. On a filtered probability space $(\Omega,\CF,(\CF_t)_{t\geq0},\PP)$ satisfying the usual conditions, let $W^1$ and $W^2$ be independent standard $(\CF_t)$-Brownian motions in $\rr^{n_1}$ and $\rr^{n_2}$, respectively. Let $F,H\colon\rr^{d_1}\times\rr^{d_2}\to\rr^{d_1}$, $G\colon\rr^{d_1}\times\rr^{d_2}\to\rr^{d_1\times n_1}$, $b,c\colon\rr^{d_1}\times\rr^{d_2}\to\rr^{d_2}$ and $\sg_i\colon\rr^{d_1}\times\rr^{d_2}\to\rr^{d_2\times n_i}$ for $i\in\{1,2\}$ be measurable functions.

For positive parameters $\al_\e,\beta_\e,\ga_\e$ tending to zero as $\e\to0$, we consider
\beq{fast-slow}
\begin{cases}
dX_t^\e=F(X_t^\e,Y_t^\e)dt+\dfrac{1}{\ga_\e}H(X_t^\e,Y_t^\e)dt+G(X_t^\e,Y_t^\e)dW_t^1,\\[1mm]
dY_t^\e=\dfrac{1}{\al_\e^2}b(X_t^\e,Y_t^\e)dt+\dfrac{1}{\beta_\e}c(X_t^\e,Y_t^\e)dt+\dfrac{1}{\al_\e}\big[\sg_1(X_t^\e,Y_t^\e)dW_t^1+\sg_2(X_t^\e,Y_t^\e)dW_t^2\big],\\[1mm]
X_0^\e=x_0\in\rr^{d_1},\quad Y_0^\e=y_0\in\rr^{d_2}.
\end{cases}
\eeq
 For any fixed $x \in \rr^{d_1}$, we consider the frozen equation
\beq{frozen}
dY_t=b(x,Y_t)dt+\sg_1(x,Y_t)dW_t^1+\sg_2(x,Y_t)dW_t^2,\qquad Y_0=y.
\eeq
Its generator is given by
\bed
\CL^x:=\sum_{i=1}^{d_2}b^i(x,y)\frac{\partial}{\partial y_i}+\frac12\sum_{i,j=1}^{d_2}(\sg_1\sg_1^\top+\sg_2\sg_2^\top)^{ij}(x,y)\frac{\partial^2}{\partial y_i\partial y_j}.
\eed
Let $\sg := (\sg_1, \sg_2) \in \rr^{d_2 \times n_0}$ and $W:=(W^1,W^2)$ with $n_0 := n_1 + n_2$, and define $a := \sg\sg^\top$. Let $\mu^x$ denote the invariant measure of $\CL^x$. For a $\mu^x$-integrable function $\phi$ on $\rr^{d_2}$, we write $\mu^x(\phi):=\int\phi(y)\,\mu^x(dy)$. We assume $H$ satisfies the ``centering'' condition $\mu^x(H(x, \cdot)) = 0$ for every $x \in \rr^{d_1}$. 

For a given function $h(x,y)$ of polynomial growth in $y$, our analysis relies on the solution $u_h$ to the Poisson equation
\beq{Poi}
\CL^x u_h(x,\cdot)=h(x,\cdot)-\bar h(x),\qquad \mu^x(u_h(x,\cdot))=0,
\eeq
where $
\bar h(x):=\mu^x(h(x,\cdot))$. The dependence of $u_h$ on $x$ is particularly crucial.
However, the diffusion matrix $a$ may be degenerate, and the invariant measure $\mu^x$ may be singular. A central question is then how much regularity of $b$, $\sg$, and $h$ is required to ensure that $u_h$ is twice continuously differentiable in $(x,y)$. We use this joint $C^2$ regularity to prove diffusion approximation and normal deviations for \eqref{fast-slow} \textit{without ellipticity}.

In this paper, we develop regularity theory for \eqref{Poi} without ellipticity, identify the boundary where $C^2$ regularity fails, and apply our results to new limit theorems for \eqref{fast-slow}.

\begingroup
\makeatletter
\renewcommand{\paragraph}{\@startsection{paragraph}{4}{\z@}%
  {1.6ex \@plus .4ex \@minus .2ex}{-1em}{\normalfont\normalsize\bfseries}}
\makeatother
\paragraph{Sharp Dini regularity under flow contraction.}
We first prove that $u_h \in C^2(\rr^{d_1+d_2})$ for frozen diffusions \eqref{frozen} whose stochastic flow is contractive, provided the second-order derivatives of the coefficients and of $h$ admit a modulus of continuity $\dini$ in $y$ satisfying $\int_0^1 \dini(r) r^{-1} \, dr < \infty$ (\thmref{thm:Poisson}). Notably, this condition is sharp. For every concave modulus $\dini$ with $\int_0^1 \dini(r) r^{-1} \, dr = \infty$, \thmref{prop:sharp} constructs examples in which the second derivative $\partial_x^2 u_h$ in $x$ fails to exist even when only one of $h$, $b$, or $\sg$ exhibits the modulus $\dini$. Furthermore, we show that exponential ergodicity of \eqref{frozen} alone does not suffice for such regularity. \thmref{prop:wasserstein} exhibits a smooth one-dimensional diffusion with uniform moment bounds and exponential convergence to equilibrium in every Wasserstein distance of finite order, yet its invariant average $\bar{h}$ is not twice differentiable in $x$, and \eqref{Poi} admits no $C^2$ solution.

\paragraph{Regularity beyond contraction via controllability.}
Without synchronous contraction, we still obtain joint $C^2$ regularity of $u_h$ for controllable diffusions with degenerate additive noise (\thmref{thm:harris}). Specifically, we consider the frozen equation
\beq{eq:kalman}
dY_t=(AY_t+Bf(x,Y_t))dt+B\,dW_t,
\eeq
where the full drift $Ay+Bf(x,y)$ satisfies the dissipativity condition \eqref{eq:matchedlyap} and the nonlinear perturbation $f$ acts solely in the directions of the noise. Under the Kalman rank condition for $(A,B)$, a Girsanov change of measure allows us to differentiate the transition operator with respect to both $x$ and the initial state without differentiating the test function. Geometric ergodicity then ensures that $I - P_1^x$ has a bounded inverse on functions modulo constants, where $P_1^x$ is the transition operator at time one. In related settings, Hairer and Majda \cite[Theorem 2.3]{HM10} deduced differentiability of invariant averages from a spectral gap and parameter differentiability of a transition operator, while Carigi, Kuna, and Br\"ocker \cite{CKB24} combined Girsanov differentiation with a spectral gap to analyze the linear response of dissipative stochastic PDEs under additive forcing. By contrast, \thmref{thm:harris} requires no Dini condition on the second derivative $\nabla^2 h$ and applies directly to kinetic Langevin dynamics with a quadratic confining potential plus a nonconvex perturbation whose gradient need not be small. In this regime, convergence to equilibrium was established via coupling by Eberle, Guillin, and Zimmer \cite{EGZ19}.

\paragraph{Diffusion approximations and normal deviations.}
Turning to the multiscale system \eqref{fast-slow}, we prove the joint convergence of the slow component and the driving Brownian motions (\thmref{thm:conv}). Using the solution $\Phi$ to $\CL^x\Phi(x,\cdot)=-H(x,\cdot)$ to eliminate $H/\ga_\e$, we identify the averaged coefficients via occupation measures of the fast process. By Cherny's joint uniqueness theorem \cite[Theorem 3.1]{Che02}, convergence holds jointly with $(W^1, W^2)$ whenever the martingale problem for the limiting slow process is well-posed, without requiring any nondegeneracy on the residual covariance $D$ in \eqref{eq:effective}. Finally, we establish normal deviations of $X^\e$ around the averaged limit (\thmref{thm:clt}). Assuming $G$ is independent of $y$ and $\al_\e/\ga_\e \to 0$ whenever $H \not\equiv 0$, a single normalization $\eta_\e$ in \eqref{eta-choice} unifies all scaling regimes of $\al_\e, \beta_\e, \ga_\e$ in \thmref{thm:clt}. One way to prove this convergence is to find a $C^2$ solution $\Xi$ of a second Poisson equation. When $\al_\e^2/(\beta_\e \ga_\e)$ has a positive limit, the source term contains $\partial_y\Phi\,c$ and may be less regular than $H$. Instead, we work directly with the perturbed frozen generator $\CL^x + z c \cdot \nabla_y$ at $z = \al_\e^2/\beta_\e$, recovering the drift correction from the $z$-derivatives of its invariant averages. The example in \secref{sec:separation} gives a contracting degenerate diffusion to which \thmref{thm:clt} applies even though the second Poisson equation admits no $C^2$ solution satisfying \eqref{Phi-est}.
\par\endgroup

We now place our results in the context of the existing literature. Early foundational work by Pardoux and Veretennikov \cite{PV01,PV03,PV05} established the solvability of Poisson equations under recurrence and regularity conditions, including certain degenerate models. In the uniformly elliptic setting, R\"ockner and Xie \cite{RX21,RX21-cmp} developed sharp regularity estimates and derived diffusion approximations and normal deviations for general multiscale systems. For singular diffusions with a fixed generator, Hashemi and Heunis \cite{HH05} exploited the stability of the stochastic flow. In contrast, the generator in \eqref{Poi} depends on the parameter $x$, and the derivatives of the flow with respect to $x$ need not decay. Flow-based methods were also employed by R\"ockner, Sun, and Xie \cite{RSX21} and Hong et al.\ \cite{HLLS23,HLS25} for multiscale McKean--Vlasov equations, assuming either H\"older-continuous second derivatives \cite{RSX21,HLLS23} or three bounded derivatives \cite{HLS25} of the coefficients. By comparison, \thmref{thm:Poisson} accommodates superlinear drifts under a contraction condition in the weighted norm $(z^\top Qz)^{1/2}$ for a symmetric positive definite matrix $Q$, replacing the H\"older requirement with the Dini condition \eqref{eq:dini}, which is shown to be sharp in \thmref{prop:sharp}.

In the direction of multiscale limit theorems, Crisan et al.\ \cite{CDGOS26} used strong exponential stability to derive Poisson estimates and uniform-in-time averaging for systems with superlinear coefficients, assuming a uniformly elliptic diffusion matrix of the fast equation, $H = c = \sg_1 = 0$, and $\al_\e = \sqrt{\e}$. Similarly, Cheng, Liu, and R\"ockner \cite{CLR23} proved averaging principles and normal deviations under polynomial growth, but required uniform ellipticity of the diffusion matrix of the fast equation, three derivatives of the coefficients of the fast equation, independent driving Brownian motions, and the absence of a singular drift of the form $H/\ga_\e$. For degenerate fast diffusions, common noise was treated in \cite{HLS25} under the restriction $\al_\e = \beta_\e = \ga_\e$, while normal deviations were obtained in \cite{HLLS23} when $H = 0$ and $c = 0$. Theorems \ref{thm:conv} and \ref{thm:clt} overcome these limitations by allowing common noise and $H \not\equiv 0$ without requiring $\al_\e = \beta_\e = \ga_\e$. Moreover, our convergence holds jointly with $(W^1, W^2)$, and \thmref{thm:clt} avoids solving a second Poisson equation with source $\partial_y\Phi\,c$. Table~\ref{tab:comp} summarizes the comparison between our hypotheses and results and those of \cite{CDGOS26,CLR23} and \cite{RSX21,HLLS23,HLS25}. Beyond averaging and fluctuations, Poisson equations also serve as essential tools for establishing moderate deviation principles in fast Markovian environments \cite{Qia26a,QY26} and the Smoluchowski--Kramers approximation in random environments \cite{Qia26b,Qia26c}.

\begin{table}[h!]
\caption{Comparison of the hypotheses and main results of this paper with closely related works. A check mark indicates coverage. A dash denotes an absent or untreated feature. The regularity row gives the derivative order in $y$ and, for order two, the modulus of continuity.}\label{tab:comp}
\vspace{6pt}
\footnotesize
\renewcommand{\arraystretch}{1.2}
\setlength{\tabcolsep}{2pt}
\begin{tabular*}{\textwidth}{@{\extracolsep{\fill}}>{\raggedright\arraybackslash\hangindent=0.8em\hangafter=1}p{0.46\textwidth}cccccc@{}}
\noalign{\hrule height 0.8pt}
\rule{0pt}{2.4ex} & CDGOS & CLR & RSX & HLLS & HLS & This \\
 & \cite{CDGOS26} & \cite{CLR23} & \cite{RSX21} & \cite{HLLS23} & \cite{HLS25} & paper \\[2pt]
\hline
\rule{0pt}{2.4ex}%
Degenerate diffusion of the fast process & -- & -- & $\checkmark$ & $\checkmark$ & $\checkmark$ & $\checkmark$\\
Superlinear drift of the fast process & $\checkmark$ & $\checkmark$ & -- & -- & -- & $\checkmark$\\
Contraction in $(z^\top Qz)^{1/2}$ or non-contractive regime & -- & -- & -- & -- & -- & $\checkmark$\\
Regularity in $y$ of the coefficients & 4 & 3 & 2, & 2, & 3 & 2, \\[-2pt]
\hspace*{0.8em}of the fast process & & & H\"older & H\"older & & Dini \\
Sharpness of regularity assumptions & -- & -- & -- & -- & -- & $\checkmark$\\
Superlinear growth in $y$ of the diffusion coefficient of the slow process & -- & -- & -- & -- & -- & $\checkmark$\\
Common driving noise & -- & -- & -- & -- & $\checkmark$ & $\checkmark$\\
Singular drift term $H/\ga_\e$ in slow equation & -- & -- & -- & -- & $\checkmark$ & $\checkmark$\\
Drift term $c/\beta_\e$ in fast equation & -- & $\checkmark$ & -- & -- & $\checkmark$ & $\checkmark$\\
Normal deviations (CLT) & -- & $\checkmark$ & -- & $\checkmark$ & -- & $\checkmark$\\
Normal deviations without a $C^2$ second Poisson solution & -- & -- & -- & -- & -- & $\checkmark$\\[2pt]
\noalign{\hrule height 0.8pt}
\end{tabular*}\par\smallskip
\noindent The Dini condition applies only in the contraction case. \assmref{as:kalman} requires no Dini condition. We allow superlinear growth of $G$ in $y$ for diffusion approximation and assume $G=G(x)$ for normal deviations.
\end{table}

Two recent works are particularly close to the present study. Xie and Zhang \cite{XZ26} investigated uniform-in-time diffusion approximations and the joint law of the slow and fast variables at each fixed time. However, their Poisson estimates rely on Assumption (A$_\beta^\al$)(b), which imposes a positive weighted lower bound on the frozen diffusion matrix and thus excludes the singular invariant measures and kinetic fast equations with noiseless position coordinates considered here. Furthermore, the joint law in our work characterizes the path distribution of the slow process together with the original driving Brownian motions. Kassing and Miwa \cite[Theorem 1.5]{KM26} established strong averaging with degenerate noise toward an averaged ordinary differential equation under a time-dependent separation of scales, whereas in our setting the slow variable is driven by its own noise and the diffusion and fluctuation limits require the mixed derivatives $\partial_{xy}^2 u_h$. Notably, none of these prior works cover the kinetic and cubic examples analyzed in \secref{sec:examples}.

The rest of the paper is organized as follows. After introducing the notation and assumptions in \secref{sec:assumptions}, we state the main results in \secref{sec:main}. \secref{sec:poisson} proves Theorems~\ref{thm:Poisson}--\ref{prop:wasserstein}, and \secref{sec:harris} proves \thmref{thm:harris}. We then prove the diffusion approximation in \secref{sec:diffusion} and the normal deviations in \secref{sec:clt}, and present concrete examples in \secref{sec:examples}. \appref{app:proofs} contains the proofs of the lemmas used in \secref{sec:poisson}, while \appref{app:wellposed} provides sufficient conditions for the well-posedness of the limiting martingale problem.

\FloatBarrier
\section{Notation and assumptions}\label{sec:assumptions}
\subsection{Notation}\label{sec:notation}
We use $|\cdot|$ for the Euclidean norm of a vector and the Hilbert--Schmidt norm of a matrix, and $\|\cdot\|$ for the operator norm. For matrices of the same size, $A:B:=\Tr(AB^\top)$. For a symmetric matrix $Q$, let $\Lambda_-:=\Lambda_{\min}(Q)$ and $\Lambda_+:=\Lambda_{\max}(Q)$ be its smallest and largest eigenvalues. If $Q$ is positive definite, we write $|y|_Q:=(y^\top Qy)^{1/2}$ and $V_r(y):=(1+|y|_Q^2)^{r/2}$ for $r>0$. We denote the identity matrix by $I$ or $I_n$, the $i$th coordinate vector by $e_i$ and the indicator of $E$ by $\indi_E$. We write $a\wedge b:=\min\{a,b\}$ and $a\vee b:=\max\{a,b\}$.

For integers $k\geq0$, $C^k$ consists of functions with continuous derivatives through order $k$, and $C^\infty:=\bigcap_{k\geq0}C^k$. The subscript $b$ requires the function and its indicated derivatives to be bounded, and $c$ denotes compact support. In particular, $C_b$ is the space of bounded continuous functions. We use $\|\cdot\|_\infty$ for the supremum norm and $[g]_{\rm Lip}$ for the Lipschitz constant of $g$. For $g=g(x,y)$ and $R>0$, we write $\|g\|_{\infty,R}:=\sup_{|x|\leq R,\,y\in\rr^{d_2}}|g(x,y)|$.

For $g(x,y)$, let $\partial_xg$ and $\partial_yg$ denote the Jacobians in $x$ and $y$. For scalar $g$, these are row vectors, so $\nabla_xg=(\partial_xg)^\top$ and $\nabla_yg=(\partial_yg)^\top$ are column gradients. The Hessians are $\partial_x^2g$ and $\partial_y^2g$, and the $i$th row of $\partial_{xy}^2g=(\partial_{x_i}\partial_{y_k}g)_{i,k}$ is $\partial_{x_i y}^2g$. For vector- or matrix-valued functions, we take higher derivatives componentwise.

Let $\nabla^jg$ denote the $j$th total derivative of $g$, with $\nabla^0g:=g$. We write $|\nabla^jg|$ for the Euclidean norm of the array of its components. A subscript specifies the variables of differentiation. In particular, $\nabla_{x,y}$ keeps any additional parameter fixed. For $g\in C_b^2$, set $\|g\|_{C^2}:=\sum_{j=0}^2\|\nabla^jg\|_\infty$. We write $\partial_i$ for the $i$th coordinate derivative and $\partial_{ij}:=\partial_i\partial_j$. For directions $u,v$, we write $\nabla g[u]:=\sum_ku_k\partial_kg$ and $\nabla^2g[u,v]:=\sum_{k,l}u_kv_l\partial_{kl}g$.
We also write $\nabla g[u]$ as $\nabla g\cdot u$ for scalar $g$ and $\nabla g\,u$ for vector- or matrix-valued $g$.

For a multi-index $\rho=(\al,\beta)\in\mathbb N_0^{d_1}\times\mathbb N_0^{d_2}$, where $\mathbb N_0:=\{0,1,2,\ldots\}$, set $|\rho|:=|\al|+|\beta|=\sum_i\al_i+\sum_k\beta_k$ and $\partial^\rho:=\partial_x^\al\partial_y^\beta$. For functions of $(x,y)$, we order the coordinates as $(x_1,\ldots,x_{d_1},y_1,\ldots,y_{d_2})$. Thus, $\partial_i=\partial^{e_i}$ and $\partial_{ij}=\partial^{e_i+e_j}$ whenever the mixed partials commute. We abbreviate $\partial_{x_i}\partial_{x_j}$ to $\partial_{x_ix_j}$ and similarly for other second derivatives. For the coordinate maps, $\partial_{x_i}(x,y)=(e_i,0)$ and $\partial_{y_k}(x,y)=(0,e_k)$.

Expectations under $\PP$ and $\QQ$ are denoted by $\EE$ and $\EE^\QQ$, respectively. For $1\leq q<\infty$, let $\|Z\|_q:=(\EE|Z|^q)^{1/q}$. A partial $L^q$-derivative of a random field $Z^u$ is a coordinate derivative of $u\mapsto Z^u$ in this norm (\defref{def:L2-der}). We use $\Rightarrow$ for weak convergence and $\CW_q$ for the Wasserstein distance of order $q$ on probability measures with finite $q$th moments. We equip $C([0,T];\rr^d)$ with the uniform norm.

For the solution $Y^{x,y}$ of \eqref{frozen} starting at $y$, we write $P_t^x(y,E):=\PP(Y_t^{x,y}\in E)$ for Borel sets $E\subset\rr^{d_2}$ and $P_t^x\phi(y):=\EE\phi(Y_t^{x,y})$ whenever the expectation exists. For measurable $h(x,y)$, we write $h^x:=h(x,\cdot)$. In $\partial_x(P_t^xh^x)(y)$, we differentiate with respect to both occurrences of $x$. For $p'\geq1$ and $h\colon\rr^{d_2}\to\rr$, we define
\bed
[h]_{p'}:=\sup_{y\neq y'}\frac{|h(y)-h(y')|}{|y-y'|\big((1+|y|)^{p'-1}+(1+|y'|)^{p'-1}\big)}.
\eed

Throughout the paper, $C$ and $\kappa$ denote generic positive constants that may vary from line to line. Subscripts indicate parameter dependence. An estimate containing $C_R$ or $\kappa_R$ holds for every $R>0$ and all $|x|\leq R$.

For $\phi\in C^2(\rr^{d_1+d_2})$, by It\^o's formula and \eqref{fast-slow}, we have
\beq{eq:ito}
\begin{split}
d\phi(X_t^\e,Y_t^\e)&=\Big[\al_\e^{-2}\CL_0\phi+\beta_\e^{-1}c\cdot\nabla_y\phi+\ga_\e^{-1}H\cdot\nabla_x\phi+\al_\e^{-1}G\sg_1^\top:\partial_{xy}^2\phi+F\cdot\nabla_x\phi\\
&\qquad+\half GG^\top:\partial_x^2\phi\Big]dt+\big(\partial_x\phi\,G+\al_\e^{-1}\partial_y\phi\,\sg_1\big)dW_t^1+\al_\e^{-1}\partial_y\phi\,\sg_2\,dW_t^2,
\end{split}
\eeq
where all functions are evaluated at $(X_t^\e,Y_t^\e)$. Define
\bed
\begin{split}
\CL_0\phi(x,y)&:=\CL^x\phi^x(y),\quad
\CL_c\phi:=\sum_{k=1}^{d_2}c_k\partial_{y_k}\phi,\quad
\CL_H\phi:=\sum_{i=1}^{d_1}H_i\partial_{x_i}\phi,\\
\CL_{xy}\phi&:=\sum_{i=1}^{d_1}\sum_{k=1}^{d_2}(G\sg_1^\top)_{ik}\partial_{x_i}\partial_{y_k}\phi,\quad
\CL_F\phi:=F\cdot\nabla_x\phi+\half GG^\top:\partial_x^2\phi.
\end{split}
\eed
Then, the generator of $(X^\e,Y^\e)$ is
\beq{CL-e}
\CL^\e:=\al_\e^{-2}\CL_0+\beta_\e^{-1}\CL_c+\ga_\e^{-1}\CL_H+\al_\e^{-1}\CL_{xy}+\CL_F.
\eeq
\subsection{Assumptions}\label{sec:assump}
For $\theta\geq0$, let $\theta_*=\max\{\theta,1\}$. Fix a nondecreasing continuous function $\dini:[0,1]\to[0,\infty)$ with $\dini(0)=0$ such that
\beq{eq:dini}
\int_0^1\frac{\dini(r)}{r}dr<\infty.
\eeq
\begin{ass}[Contraction and Dini continuity]\label{as:dini}
\begin{itemize}
\item[\rm (i)] The drift $b$ and the diffusion coefficient $\sg$ belong to $C^2(\rr^{d_1+d_2})$. For some $\theta\geq0$ and all $g \in \{b, \sg\}$ and $j \in \{1, 2\}$, we have
\beq{eq:coefgrowth}
\begin{split}
|\nabla^j g(x,y)| &\leq C_R (1 + |y|)^\theta,\\
|\nabla^2 g(x,y) - \nabla^2 g(x,y')| &\leq C_R (1 + |y| + |y'|)^\theta \dini(|y - y'|)
\end{split}
\eeq
for every $R>0$, all $|x|\leq R$ and $y, y' \in \rr^{d_2}$ with $|y - y'| \leq 1$ in the second inequality.
\item[\rm (ii)] There exists a constant $\mu_0 \geq 0$ such that, for all $x \in \rr^{d_1}$ and $y, w \in \rr^{d_2}$,
\[
\Big\|\sum_{i=1}^{d_2} w_i \partial_{y_i}\sg(x,y)\Big\| \leq \mu_0 \vert w \vert.
\]
\item[\rm (iii)] Let $J(x,y):=\partial_y b(x,y)$. There exist a symmetric positive definite matrix $Q \in \rr^{d_2 \times d_2}$ and an exponent $p > 4\theta + 4\theta_* + 2$ such that
\beq{eq:contraction}
\mu_1:=\sup_{x,y}\Lambda_{\max}\big\{QJ(x,y)+J^\top(x,y)Q\big\}<-(d_2+p-2)\mu_0^2\Lambda_+.
\eeq
\end{itemize}
\end{ass}
Under \assmref{as:dini}, \lemref{lem:mom-Y} ensures that \eqref{frozen} has a unique global strong solution $Y^{x,y}$ and a unique invariant measure $\mu^x$. For two solutions driven by the same Brownian motion, \eqref{coup} yields $\EE|Y_t^{x,y}-Y_t^{x,y'}|^q\leq Ce^{-q\ga_*t}|y-y'|^q$ for $2\leq q\leq p$, where $\ga_*>0$ is defined in \eqref{eq:mu1q}. If $\sg$ is independent of $y$, we may take $\mu_0=0$, and \eqref{eq:contraction} reduces to $\mu_1<0$ for every $p$. 

For \eqref{Poi}, we consider the representation
\beq{uh}
u_h(x,y)=-\int_0^\infty\big[P_s^xh^x(y)-\bar h(x)\big]ds.
\eeq

For $m \geq 1$, let $\CH_m^\dini$ consist of the functions $h\in C^2(\rr^{d_1}\times\rr^{d_2})$ satisfying, for every $R>0$, all $|x|\leq R$ and $y,y'\in\rr^{d_2}$,
\beq{eq:hclass}
\begin{split}
|h|+|\partial_xh|+|\partial_x^2h|&\leq C_R (1+|y|)^m,\\
|\partial_yh|+|\partial_{xy}^2h|+|\partial_y^2h|&\leq C_R (1+|y|)^{m-1},\\
|\nabla^2h(x,y)-\nabla^2h(x,y')|&\leq C_R(1+|y|+|y'|)^{m-1}\dini(|y-y'|),\qquad |y-y'|\leq1.
\end{split}
\eeq
For vector-valued $h$, we understand $h\in\CH_m^\dini$ componentwise.
\begin{rem}\label{rem:dini}
The modulus $\dini$ is required only in the fast variable $y$. In particular, no H\"older condition on the second derivatives in $x$ is needed.
\end{rem}
We now state our assumptions on the coefficients of the slow equation.
\begin{ass}[Slow coefficients]\label{ass:slow}
The coefficients $F, H, G, c$ are locally Lipschitz on $\rr^{d_1} \times \rr^{d_2}$. For some $m\geq1$, every $R>0$, $|x|\leq R$ and $y \in \rr^{d_2}$, we have 
\beq{eq:slowgrowth}
|F(x,y)| + |H(x,y)| + |G(x,y)| \leq C_R(1 + |y|)^m, \qquad |c(x,y)| \leq C_R(1 + |y|).
\eeq
Moreover, $H \in \CH_m^\dini$ and $\mu^x(H^x) = 0$ for every $x$. For all sufficiently small $\e>0$, \eqref{fast-slow} admits a global strong solution. The exponents $\theta$ and $p$ in \assmref{as:dini} satisfy
\beq{eq:moment}
p > \max\{4m + 4\theta, 2m + 8\theta\}.
\eeq
\end{ass}

\section{Main results}\label{sec:main}
\subsection{Regularity of the Poisson equation under contraction}\label{sec:mainpoisson}
The following theorem extends the stochastic flow approach for singular diffusions developed in \cite{HH05,RSX21} to second-order derivatives in $x$ under weighted Dini continuity.
\begin{thm}\label{thm:Poisson}
Let \assmref{as:dini} hold, and let $h \in \CH_m^\dini$ with $p > m + 2\theta + 2\theta_*$. Then, $\bar{h} \in C^2(\rr^{d_1})$, and the function $u_h$ defined in \eqref{uh} belongs to $C^2(\rr^{d_1+d_2})$ and solves \eqref{Poi}. Moreover, for every $R>0$ and all $|x|\leq R$ and $y \in \rr^{d_2}$, we have
\beq{Phi-est}
\begin{alignedat}{3}
|u_h| &\leq C_R(1+|y|)^m, &\;\; |\partial_x u_h| &\leq C_R(1+|y|)^{m+2\theta}, &\;\; |\partial_y u_h| &\leq C_R(1+|y|)^{m-1}, \\
|\partial_{xy}^2 u_h| &\leq C_R(1+|y|)^{m-1+2\theta}, &\;\; |\partial_y^2 u_h| &\leq C_R(1+|y|)^{m-1+\theta}, &\;\; |\partial_x^2 u_h| &\leq C_R(1+|y|)^{m+4\theta}.
\end{alignedat}
\eeq
The solution is unique among classical solutions $v$ of \eqref{Poi} with $|v(x,y)| \leq C_R(1+|y|)^k$ for every $R>0$ and some $k < p$. Suppose also that $b(\cdot,0)$ and $\sg(\cdot,0)$ are bounded and that the constants in \eqref{eq:coefgrowth} and \eqref{eq:hclass} are independent of $R$. Then, the constants in \eqref{Phi-est} are independent of $R$ and depend on $h$ only through the constant in \eqref{eq:hclass}.
\end{thm}

The Dini condition enters when we differentiate \eqref{uh} twice in $x$. We have
\bed
\partial_x^2u_h=-\int_0^\infty\big(\partial_x^2(P_t^xh^x)-\partial_x^2\bar h\big)dt,
\eed
provided that the integrand is integrable in $t$. By \propref{prop:second}, for $|x|\leq R$ and some $\kappa>0$, we have
\bed
|\partial_x^2(P_t^xh^x)-\partial_x^2\bar h|\leq C\big(e^{-\kappa t}+\dini(e^{-\kappa t})\big)(1+|y|)^{m+4\theta}
\eed
and $\int_0^\infty\dini(e^{-\kappa t})dt=\kappa^{-1}\int_0^1\dini(r)r^{-1}dr<\infty$ by \eqref{eq:dini}.

For degenerate diffusions, $C^2$ regularity alone does not suffice. The next theorem shows that the Dini condition \eqref{eq:dini} is sharp for each of $h$, $b$ and $\sg$.
\begin{thm}\label{prop:sharp}
Let $\dini \colon [0,1] \to [0,\infty)$ be continuous, nondecreasing and concave, with $\dini(0)=0$ and $\int_0^1\dini(r)r^{-1}dr=\infty$. For every $1\leq p<\infty$ and each $g\in\{h,b,\sg\}$, there exists an example in which $\nabla^2g$ has modulus $\dini$, the other two functions are smooth, and the following properties hold.
\begin{itemize}
\item[(i)] The contraction condition \eqref{eq:contraction} holds for this $p$. The diffusion matrix is nonzero and degenerate, and the invariant measure $\mu^x$ is singular.
\item[(ii)] All growth and regularity bounds in \assmref{as:dini} and \eqref{eq:hclass} hold with this modulus $\dini$.
\item[(iii)] The solution $u_h$ to \eqref{Poi} fails to be twice differentiable in $x$ at some point.
\end{itemize}
\end{thm}

In \thmref{prop:sharp}, synchronous contraction \eqref{eq:contraction} holds, and the loss of $C^2$ regularity stems from the insufficient smoothness of the second derivatives of $h$, $b$, or $\sg$. Without contraction, a different obstruction arises: even with smooth coefficients, exponential ergodicity in every finite-order Wasserstein distance $\CW_p$ ($p \geq 1$) does not guarantee a $C^2$ solution to \eqref{Poi}. Consider the scalar equation
\beq{eq:Wbad}
dY_t = (-Y_t + \tanh x) \, dt + \sqrt{2}\tanh(Y_t) \, dW_t, \qquad Y_0 = y,
\eeq
with $x \in \rr$ and a one-dimensional standard Brownian motion $W$. Both $b(x,y):=-y+\tanh x$ and $\sg(y):=\sqrt2\tanh y$ have bounded derivatives of all positive orders. 

\begin{thm}\label{prop:wasserstein}
For every $x \in \rr$, equation \eqref{eq:Wbad} admits a unique invariant probability measure $\mu^x$, and the map $x \mapsto \mu^x$ is weakly continuous. Moreover, for every $p \geq 1$, there exists a constant $C_p > 0$ such that
\beq{eq:Wbadmix}
\CW_p(P_t^x(y,\cdot), \mu^x) \leq C_p(1 + |y|)e^{-t/(2p-1)}, \qquad t \geq 0, \; x, y \in \rr.
\eeq
Nevertheless, for $h(y) := y^2/(1 + y^2)$, the invariant average $\bar{h}(x) := \mu^x(h)$ is even with $\bar{h}(0) = 0$ and satisfies
\beq{eq:Wbadlimit}
\lim_{x \to 0} \frac{\bar{h}(x)}{x^2} = +\infty.
\eeq
In particular, $\bar{h}$ is not twice differentiable at $x = 0$, and the Poisson equation $\CL_0 u = h - \bar{h}(x)$ admits no solution $u \in C^2(\rr^2)$.
\end{thm}

Theorems \ref{thm:Poisson}, \ref{prop:sharp}, and \ref{prop:wasserstein} are proved in \secref{sec:poisson}.

\subsection{Regularity of the Poisson equation without contraction}\label{sec:mainharris}

\begin{ass}[Controllable frozen equation]\label{as:kalman}The frozen equation \eqref{frozen} has the form \eqref{eq:kalman},
where $A\in\rr^{d_2\times d_2}$ and $B\in\rr^{d_2\times n_0}$ are constant matrices and $(A,B)$ is controllable, that is, $[B, AB, \ldots, A^{d_2-1}B]$ has full row rank $d_2$. The matrix $B$ itself need not have full row rank. We assume that $f \colon \rr^{d_1} \times \rr^{d_2} \to \rr^{n_0}$ belongs to $C^2$. For every $R>0$, $\nabla f$ and $\nabla^2f$ are bounded on $\{|x|\leq R\}\times\rr^{d_2}$, and $\nabla^2f$ is uniformly continuous there. Thus, $f$ may grow linearly in $y$. There exists a symmetric positive definite matrix $Q \in \rr^{d_2 \times d_2}$ such that, for every $R>0$,
\beq{eq:matchedlyap}
2y^\top Q(Ay + Bf(x,y)) \leq -\kappa_R |y|^2 + C_R, \qquad |x|\leq R, \; y \in \rr^{d_2},
\eeq
for some constants $\kappa_R > 0$ and $C_R > 0$.
\end{ass}

No sign or smallness condition on $\partial_y f$ is required. If $A$ is Hurwitz and $f$ is bounded, \eqref{eq:matchedlyap} holds for the solution of $A^\top Q + QA = -I$.

\begin{thm}\label{thm:harris}
Under \assmref{as:kalman}, for every $x \in \rr^{d_1}$ and $y \in \rr^{d_2}$, equation \eqref{eq:kalman} admits a unique global strong solution and a unique invariant probability measure $\mu^x$. Let $m_0 \geq 0$ and $h \in C^2(\rr^{d_1+d_2})$ satisfy $|\nabla^j h(x,y)| \leq C_R(1 + |y|)^{m_0}$ for every $R>0$, all $(x,y) \in \{|x|\leq R\}\times\rr^{d_2}$, and $j \in \{0,1,2\}$. Then, $\bar{h} \in C^2(\rr^{d_1})$, and the function $u_h$ defined in \eqref{uh} belongs to $C^2(\rr^{d_1+d_2})$ and solves \eqref{Poi}. Moreover, for every $R>0$, every $k>m_0$, and all $(x,y) \in \{|x|\leq R\}\times\rr^{d_2}$, we have
\beq{eq:harrisbound}
 |u_h(x,y)|+ |\nabla^1 u_h(x,y)|+ |\nabla^2 u_h(x,y)| \leq C_{R,k}(1 + |y|)^k.
\eeq
In particular, $u_h$ satisfies \eqref{Phi-est} with $\theta = 0$ and any $m \geq k + 1$. The solution $u_h$ is unique among classical solutions $v$ of \eqref{Poi} with $|v(x,y)|\leq C_R(1+|y|)^{k'}$ for some $k'>0$ and every $R>0$.
\end{thm}

\subsection{Diffusion approximation}\label{sec:maindiff}

Under Assumptions \ref{as:dini} and \ref{ass:slow}, let $\Phi := -u_H$. By \eqref{eq:moment}, we have $p > 4m + 4\theta \geq m + 2\theta + 2\theta_*$. Hence, $\Phi \in C^2(\rr^{d_1+d_2})$. Since $\CL_0\Phi=-H$, by \eqref{CL-e}, we have
\bed
\CL^\e\Phi=-\al_\e^{-2}H+\beta_\e^{-1}\CL_c\Phi+\ga_\e^{-1}\CL_H\Phi+\al_\e^{-1}\CL_{xy}\Phi+\CL_F\Phi.
\eed
To cancel $H/\ga_\e$, we multiply \eqref{eq:ito} for $\phi=\Phi$ by $\al_\e^2/\ga_\e$ and add the slow equation in \eqref{fast-slow}. Then, the process
\beq{Xdec-id}
\wdt X_t^\e:=X_t^\e+\frac{\al_\e^2}{\ga_\e}\big(\Phi(X_t^\e,Y_t^\e)-\Phi(x_0,y_0)\big)
\eeq
satisfies
\beq{eq:corrected}
\begin{split}
d\wdt X_t^\e&=\big(F+\frac{\al_\e^2}{\beta_\e\ga_\e}\CL_c\Phi+\frac{\al_\e}{\ga_\e}\CL_{xy}\Phi+\frac{\al_\e^2}{\ga_\e^2}\CL_H\Phi+\frac{\al_\e^2}{\ga_\e}\CL_F\Phi\big)dt\\
&\quad+\big(G+\frac{\al_\e}{\ga_\e}\partial_y\Phi\,\sg_1+\frac{\al_\e^2}{\ga_\e}\partial_x\Phi\,G\big)dW_t^1+\frac{\al_\e}{\ga_\e}\partial_y\Phi\,\sg_2dW_t^2,
\end{split}
\eeq
where the coefficients are evaluated at $(X_t^\e,Y_t^\e)$. Suppose the limits
\bed
\ell_1 := \lim_{\e \to 0} \frac{\al_\e}{\ga_\e}, \qquad
\ell_2 := \lim_{\e \to 0} \frac{\al_\e^2}{\beta_\e\ga_\e}
\eed
exist and are finite. Since $\ga_\e,\al_\e\to0$, we have $\al_\e^2/\beta_\e\to0$ and $\al_\e^2/\ga_\e\to0$ as $\e\to0$. Under the hypotheses of \thmref{thm:conv}, we apply \eqref{clt-corr-L2} to the truncated system and use Step 3 of the proof to obtain $\sup_{t\leq T}|\wdt X_t^\e-X_t^\e|\to0$ in probability as $\e\to0$ for every $T>0$. For fixed $(x,y)$, the drift and the two diffusion coefficients in \eqref{eq:corrected} converge to
\beq{eq:limcoef}
F_\Phi:=F+\ell_2\CL_c\Phi+\ell_1\CL_{xy}\Phi+\ell_1^2\CL_H\Phi,\quad G_1:=G+\ell_1\partial_y\Phi\,\sg_1,\quad G_2:=\ell_1\partial_y\Phi\,\sg_2,
\eeq
respectively. We apply \lemref{lem:occupation} after truncation in $x$. For $|x|\leq R$, the frozen equation is unchanged, so we average the drift, the covariance and the covariations with $W^1,W^2$ over $\mu^x$. We define
\begin{equation}\label{eq:effective}
\begin{aligned}
\bar F_\Phi(x) &:= \mu^x(F_\Phi^x), &
\bar{G}_i(x) &:= \mu^x(G_i^x), \quad i \in \{1,2\}, \\
\bar a_\Phi(x) &:= \mu^x\big[G_1^x(G_1^x)^\top+G_2^x(G_2^x)^\top\big], &
D(x) &:= \bar a_\Phi(x) - \sum_{i=1}^2 \bar{G}_i(x)\bar{G}_i(x)^\top.
\end{aligned}
\end{equation}
The limiting martingale has quadratic variation density $\bar a_\Phi$ and covariation density $\bar G_i$ with $W^i$. Subtracting the integrals of $\bar G_i$ against $W^i$ leaves a martingale orthogonal to both Brownian motions, with quadratic variation density $D$. This matrix is symmetric and positive semidefinite since
\beq{eq:rescov}
D(x) = \sum_{i=1}^2 \mu^x\big[(G_i^x-\bar{G}_i(x))(G_i^x-\bar{G}_i(x))^\top\big].
\eeq
Since $m < p$, any two solutions $\Phi_1, \Phi_2$ of $\CL_0\Phi = -H$ satisfying \eqref{Phi-est} differ by a $C^2$ function of $x$ by \lemref{lem:unique}. Thus, $\partial_y\Phi_1=\partial_y\Phi_2$ and $\mu^x[(\CL_H(\Phi_1-\Phi_2))^x]=\partial_x(\Phi_1-\Phi_2)\mu^x(H^x)=0$. Hence, \eqref{eq:effective} is independent of the choice of $\Phi$.

Let $\wdt W$ be a $d_1$-dimensional Brownian motion independent of $(W^1,W^2)$. We consider the stochastic differential equation
\beq{eq:diffusion}
d\bar{X}_t = \bar F_\Phi(\bar{X}_t) \, dt + \bar{G}_1(\bar{X}_t) \, dW_t^1 + \bar{G}_2(\bar{X}_t) \, dW_t^2 + D(\bar{X}_t)^{1/2} \, d\wdt{W}_t,
\qquad \bar{X}_0 = x_0.
\eeq
By \eqref{eq:effective}, we have $\bar G_1\bar G_1^\top+\bar G_2\bar G_2^\top+D=\bar a_\Phi$. 
Hence, the generator of \eqref{eq:diffusion} is $\bar{\CL}f:=\bar F_\Phi\cdot\nabla f+\half\bar a_\Phi:\nabla^2f$ for $f\in C_c^\infty(\rr^{d_1})$.

For $f \in C_c^\infty(\rr^{d_1+n_0})$ with arguments $(x,w_1,w_2)$, the generator of $(\bar X,W^1,W^2)$ is 
\beq{eq:jointgen}
\CA f = \bar F_\Phi \cdot \nabla_x f + \half \bar a_\Phi : \partial_x^2 f +
\sum_{i=1}^2 \big(\bar{G}_i : \partial_{xw_i}^2 f + \half \Tr\partial_{w_i}^2 f\big).
\eeq
We say that a martingale problem is \emph{well-posed} if, for every initial state, it admits a solution on the space of continuous paths that is unique in law and nonexplosive.

\begin{thm}\label{thm:conv}
Let Assumptions \ref{as:dini} and \ref{ass:slow} hold, and suppose that $\al_\e/\ga_\e \to \ell_1$ and $\al_\e^2/(\beta_\e\ga_\e) \to \ell_2$ as $\e \to 0$. Assume further that the martingale problem for $\bar{\CL}$ is well-posed. Then, for every $T > 0$, we have
\beq{eq:jointconv}
(X^\e, W^1, W^2) \Rightarrow (\bar{X}, W^1, W^2) \quad \text{in } C([0,T]; \rr^{d_1+n_0}),
\eeq
where $\bar{X}$ solves \eqref{eq:diffusion}.
 In particular, the martingale problem for $\CA$ is well-posed.
\end{thm}

\begin{rem}\label{rem:WP}
By \propref{prop:wellposed} in \appref{app:wellposed}, the martingale problem for $\bar{\CL}$ is well-posed if the coefficients in \eqref{eq:effective} are continuous, $\bar a_\Phi(x)$ is positive definite for every $x$, and the maximal local solution is nonexplosive for every initial state.
\end{rem}

The proof of \thmref{thm:conv} uses \assmref{as:dini} and $H\in\CH_m^\dini$ only through \lemref{lem:P12}. In case (II) of \secref{sec:general}, the same lemma applies to \eqref{eq:kalman}, and we obtain \propref{prop:convgen}.

\subsection{Normal deviations}\label{sec:pertmain}
Throughout this subsection, Assumptions \ref{as:dini} and \ref{ass:slow} hold, $G(x,y) = G(x)\in C^1(\rr^{d_1})$, and $F \in \CH_m^\dini$. In addition to $\Phi := -u_H$ in \secref{sec:maindiff}, let $\Upsilon := -u_F$. By \thmref{thm:Poisson}, $\Upsilon \in C^2(\rr^{d_1+d_2})$ solves $\CL_0\Upsilon = -(F - \bar F(x))$ and satisfies \eqref{Phi-est}. We consider the following two cases:
\begin{itemize}
\item[(a)] $H \equiv 0$ and $\al_\e^2/\beta_\e \to 0$ as $\e \to 0$. In this case, $\ga_\e$ drops out of \eqref{fast-slow}, $\Phi \equiv 0$, and we define $\ell_2:=0$.
\item[(b)] $H \not\equiv 0$, $\al_\e/\ga_\e \to 0$, and $\al_\e^2/(\beta_\e\ga_\e) \to \ell_2 \in [0,\infty)$ as $\e \to 0$. 
\end{itemize}
Since $\Phi\equiv0$ in case (a) and $\ell_1=0$ in case (b), in both cases we have $F_\Phi=F+\ell_2\CL_c\Phi$, $G_1=G$, $G_2=0$, $D=0$ and $\bar F_\Phi(x)=\mu^x[F^x+\ell_2(\CL_c\Phi)^x]$. Thus, \eqref{eq:diffusion} reduces to 
\beq{eq:averaged}
d\bar{X}_t = \bar F_\Phi(\bar{X}_t) \, dt + G(\bar{X}_t) \, dW_t^1, \qquad \bar{X}_0 = x_0.
\eeq

To find the order of $X^\e-\bar X$, suppose first that the Poisson equation
\beq{eq:secondPoisson}
\CL_0\Xi=-(F+\ell_2\CL_c\Phi-\bar F_\Phi)
\eeq
has a solution $\Xi\in C^2(\rr^{d_1+d_2})$ satisfying \eqref{Phi-est}. If $\ell_2=0$, then $\Xi=\Upsilon$ solves \eqref{eq:secondPoisson}. We define
\bed
r_0^\e:=\frac{\al_\e^2}{\ga_\e^2}\CL_H\Phi+\frac{\al_\e^2}{\ga_\e}\big(\CL_F\Phi+\CL_H\Xi\big)+\al_\e^2\CL_F\Xi,\qquad
r_1^\e:=\Big(\frac{\al_\e^2}{\ga_\e}\partial_x\Phi+\al_\e^2\partial_x\Xi\Big)G.
\eed
By \eqref{eq:ito} with $\phi=\Phi$ and $\phi=\Xi$, $\CL_0\Phi=-H$ and \eqref{eq:secondPoisson}, we have
\beq{eq:devdecomp}
\begin{split}
&d\Big(X_t^\e-\bar X_t+\frac{\al_\e^2}{\ga_\e}\Phi+\al_\e^2\Xi\Big)\\
&=\Big[\bar F_\Phi(X_t^\e)-\bar F_\Phi(\bar X_t)+\Big(\frac{\al_\e^2}{\beta_\e\ga_\e}-\ell_2\Big)\CL_c\Phi+\frac{\al_\e}{\ga_\e}\CL_{xy}\Phi+\frac{\al_\e^2}{\beta_\e}\CL_c\Xi+\al_\e\CL_{xy}\Xi+r_0^\e\Big]dt\\
&\quad+\Big[G(X_t^\e)-G(\bar X_t)+\Big(\frac{\al_\e}{\ga_\e}\partial_y\Phi+\al_\e\partial_y\Xi\Big)\sg_1+r_1^\e\Big]dW_t^1+\Big(\frac{\al_\e}{\ga_\e}\partial_y\Phi+\al_\e\partial_y\Xi\Big)\sg_2\,dW_t^2,
\end{split}
\eeq
where $\Phi$, $\Xi$ and their derivatives are evaluated at $(X_t^\e,Y_t^\e)$. In case (a), $\Phi=H=0$, so the explicit powers of the scales in \eqref{eq:devdecomp} are $\al_\e$, $\al_\e^2/\beta_\e$ and $\al_\e^2=o(\al_\e)$ as $\e\to0$. In case (b), dividing $\al_\e$, $\al_\e^2/\ga_\e^2$, $\al_\e^2/\ga_\e$ and $\al_\e^2$ by $\al_\e/\ga_\e$ yields $\ga_\e$, $\al_\e/\ga_\e$, $\al_\e$ and $\al_\e\ga_\e$, respectively. All four ratios tend to zero as $\e\to0$. Taking the maximum of the remaining factors in absolute value, we define the fluctuation scale
\beq{eta-choice}
\eta_\e :=
\begin{cases}
\max\{\al_\e, \al_\e^2/\beta_\e\}, & \text{in case (a)}, \\
\max\{\al_\e/\ga_\e, \al_\e^2/\beta_\e, |\al_\e^2/(\beta_\e\ga_\e) - \ell_2|\}, & \text{in case (b)}
\end{cases}
\eeq
and the normalized deviation process
\beq{Z-def}
Z_t^\e := \frac{X_t^\e - \bar{X}_t}{\eta_\e}, \qquad t \geq 0.
\eeq
In case (b), we define
\bed
\lambda_{0,\e} := \frac{1}{\eta_\e}\Big(\frac{\al_\e^2}{\beta_\e\ga_\e} - \ell_2\Big), \qquad \lambda_{1,\e} := \frac{\al_\e}{\ga_\e\eta_\e}, \qquad \lambda_{2,\e} := \frac{\al_\e^2}{\beta_\e\eta_\e},\qquad \Theta := \Phi.
\eed
In case (a), we define $\lambda_{0,\e} := 0$, $\lambda_{1,\e} := \al_\e/\eta_\e$, $\lambda_{2,\e} := \al_\e^2/(\beta_\e\eta_\e)$ and $\Theta := \Upsilon$. After division by $\eta_\e$, the additional drift in \eqref{eq:devdecomp} is $\lambda_{0,\e}\CL_c\Phi+\lambda_{1,\e}\CL_{xy}\Theta+\lambda_{2,\e}\CL_c\Xi$, and the additional coefficient of $dW^i$ is $\lambda_{1,\e}\partial_y\Theta\,\sg_i$, up to remainders that vanish as $\e\to0$ by \eqref{Zdec} and \eqref{eq:Rbound}. By \eqref{lin-err}, the normalized differences of $\bar F_\Phi$ and $G$ can be replaced by $\nabla\bar F_\Phi(\bar X_t)Z_t^\e$ and $\nabla G(\bar X_t)Z_t^\e$, respectively.

Assume that $\lambda_{i,\e} \to \lambda_i$ as $\e \to 0$ for $i=0,1,2$. Then, $\lambda_0\in[-1,1]$ and $\lambda_1,\lambda_2\in[0,1]$. Averaging as in \eqref{eq:effective}, we define for $i=1,2$
\beq{eq:cltcoeff}
\begin{aligned}
S_i(x):= \lambda_1\overline{\partial_y\Theta\,\sg_i}(x), \quad \Sg(x) := \lambda_1^2\overline{\partial_y\Theta\,a\,(\partial_y\Theta)^\top}(x),\quad 
\Sg_\perp(x):= \Sg(x) - \sum_{i=1}^2 S_i(x)S_i(x)^\top.
\end{aligned}
\eeq
As in \eqref{eq:rescov}, the matrix $\Sg_\perp(x)$ is symmetric and positive semidefinite.

For $\ell_2>0$, suppose that $\Psi\in C^2$ satisfies \eqref{Phi-est} and solves $\CL_0\Psi=-(\CL_c\Phi-\overline{\CL_c\Phi}(x))$. Then, $\Xi=\Upsilon+\ell_2\Psi$ solves \eqref{eq:secondPoisson}. The averaged drift correction is
\bed
\mu^x\big[(\lambda_0\CL_c\Phi + \lambda_1\CL_{xy}\Theta + \lambda_2\CL_c\Upsilon)^x\big]+\lambda_2\ell_2\overline{\CL_c\Psi}(x).
\eed
However, because $\CL_c\Phi = \partial_y\Phi\,c$ involves the first derivatives of $\Phi$, it need not be twice differentiable.
To bypass this obstruction, we use the invariant measures of a perturbed frozen diffusion. Specifically, for $x \in \rr^{d_1}$ and $z \in \rr$, consider the frozen equation \eqref{frozen} with drift $b$ replaced by $b + zc$, whose generator is
\beq{eq:pertgen}
\CL^{x,z} := \CL^x + z\CL_c.
\eeq
Let $\mu^{x,z}$ denote its invariant probability measure when it exists, so $\mu^{x,0}=\mu^x$. For $z_\e:=\al_\e^2/\beta_\e$, we have $\al_\e^{-2}b+\beta_\e^{-1}c=\al_\e^{-2}(b+z_\e c)$. Thus, \eqref{CL-e} becomes
\beq{eq:pertfull}
\CL^\e = \al_\e^{-2}\CL^{x,z_\e} + \ga_\e^{-1}\CL_H + \al_\e^{-1}\CL_{xy} + \CL_F.
\eeq
In both cases, $z_\e \to 0$ as $\e \to 0$. For $h \in \{F,H\}$, define $M_h(x,z) := \mu^{x,z}(h^x)$ and consider the Poisson equation
\beq{eq:pertavg}
\qquad \CL^{x,z}\Phi_h^z = -(h - M_h(x,z)), \qquad \mu^{x,z}(\Phi_h^z(x,\cdot)) = 0,
\eeq
with the convention $\Phi_H^z \equiv 0$ when $H \equiv 0$.

Let $\Phi_\e:=\Phi_H^{z_\e}$ and $\Upsilon_\e:=\Phi_F^{z_\e}$. By \eqref{eq:pertavg}, we have
\bed
\al_\e^{-2}\CL^{x,z_\e}\Phi_\e=-\al_\e^{-2}(H-M_H(\cdot,z_\e)),\qquad \al_\e^{-2}\CL^{x,z_\e}\Upsilon_\e=-\al_\e^{-2}(F-M_F(\cdot,z_\e)).
\eed
Let $M_\e(x):=M_F(x,z_\e)+\ga_\e^{-1}M_H(x,z_\e)$. Then, $F+\ga_\e^{-1}H+\ga_\e^{-1}\CL^{x,z_\e}\Phi_\e+\CL^{x,z_\e}\Upsilon_\e=M_\e$. Suppose $\Phi_\e,\Upsilon_\e\in C^2(\rr^{d_1+d_2})$. Replacing $(\Phi,\Xi)$ by $(\Phi_\e,\Upsilon_\e)$ in $r_0^\e,r_1^\e$, we obtain $\wdh r_0^\e,\wdh r_1^\e$, respectively. By \eqref{eq:ito}, \eqref{eq:pertfull} and the identity for $M_\e$, we have
\beq{eq:pertdev}
\begin{split}
&d\Big(X_t^\e-\bar X_t+\frac{\al_\e^2}{\ga_\e}\Phi_\e+\al_\e^2\Upsilon_\e\Big)\\
&=\Big[\bar F_\Phi(X_t^\e)-\bar F_\Phi(\bar X_t)+M_\e(X_t^\e)-\bar F_\Phi(X_t^\e)+\frac{\al_\e}{\ga_\e}\CL_{xy}\Phi_\e+\al_\e\CL_{xy}\Upsilon_\e+\wdh r_0^\e\Big]dt\\
&\;+\Big[G(X_t^\e)-G(\bar X_t)+\Big(\frac{\al_\e}{\ga_\e}\partial_y\Phi_\e+\al_\e\partial_y\Upsilon_\e\Big)\sg_1+\wdh r_1^\e\Big]dW_t^1+\Big(\frac{\al_\e}{\ga_\e}\partial_y\Phi_\e+\al_\e\partial_y\Upsilon_\e\Big)\sg_2\,dW_t^2,
\end{split}
\eeq
where $\Phi_\e$, $\Upsilon_\e$ and their derivatives are evaluated at $(X_t^\e,Y_t^\e)$. Compared with \eqref{eq:devdecomp}, the terms with $\CL_c$ no longer appear, and $\big(\al_\e^2/(\beta_\e\ga_\e)-\ell_2\big)\CL_c\Phi+(\al_\e^2/\beta_\e)\CL_c\Xi$ is replaced by $M_\e(X_t^\e)-\bar F_\Phi(X_t^\e)$.

If $M_F$ and $M_H$ are $C^2$ in $z$, by Taylor's formula and $M_H(x,0) = \mu^x(H^x) = 0$, we have 
\begin{align*}
M_F(x,z_\e) &= M_F(x,0) + z_\e\partial_z M_F(x,0) + o(z_\e), \\
\frac{1}{\ga_\e}M_H(x,z_\e) &= \frac{z_\e}{\ga_\e}\partial_z M_H(x,0) + \frac{z_\e^2}{2\ga_\e}\partial_z^2 M_H(x,0) + o\Big(\frac{z_\e^2}{\ga_\e}\Big), \quad \text{ as } \e \to 0.
\end{align*}
By \eqref{eq:firstresponse}, we have $\partial_z M_H(x,0) = \overline{\CL_c\Phi}(x)$ and $\partial_zM_F(x,0)=\overline{\CL_c\Upsilon}(x)$. Thus, $\bar F_\Phi(x)=M_F(x,0)+\ell_2\partial_zM_H(x,0)$. In both cases, $z_\e/\eta_\e=\lambda_{2,\e}$. In case (a), $M_H\equiv0$. In case (b), $z_\e/\ga_\e\to\ell_2$ as $\e\to0$. Hence, we have
\bed
\frac{M_\e(x)-\bar F_\Phi(x)}{\eta_\e}=\lambda_{0,\e}\overline{\CL_c\Phi}(x)+\lambda_{2,\e}\Big(\overline{\CL_c\Upsilon}(x)+\frac{\ell_2}{2}\partial_z^2M_H(x,0)\Big)+o(1), \quad \text{ as } \e \to 0.
\eed
By \eqref{eq:respexpand}, the remainder tends to zero locally uniformly in $x$ under the hypotheses of \lemref{lem:P3}. We can therefore replace $\overline{\CL_c\Psi}(x)$ by $\half\partial_z^2M_H(x,0)$. We define
\beq{eq:mainB}
\CB(x) := \mu^x\big[(\lambda_0\CL_c\Phi + \lambda_1\CL_{xy}\Theta + \lambda_2\CL_c\Upsilon)^x\big] + \frac{\lambda_2\ell_2}{2}\partial_z^2 M_H(x,0).
\eeq
When $\ell_2=0$, we omit the last term in \eqref{eq:mainB}.

\begin{ass}[The drift $c$]\label{as:c}
The drift $c$ belongs to $C^2(\rr^{d_1+d_2})$. For every $R>0$, we have $\sup_{|x|\leq R,\, y \in \rr^{d_2}} \|\partial_y c(x,y)\| < \infty$, and \eqref{eq:coefgrowth} holds for $g = c$. Furthermore, either $\theta \geq 1$, or $\theta = 0$ and $c$ is bounded on $\{|x|\leq R\}\times\rr^{d_2}$ for every $R>0$.
\end{ass}

For the solution $\bar X$ of \eqref{eq:averaged} and the independent Brownian motion $\wdt W$ in \eqref{eq:diffusion}, we consider the linear equation
\beq{clt-lim}
\begin{split}
dZ_t &= \big[\nabla\bar F_\Phi(\bar{X}_t)Z_t + \CB(\bar{X}_t)\big] \, dt + \big[\nabla G(\bar{X}_t)Z_t + S_1(\bar{X}_t)\big] \, dW_t^1 \\
&\quad + S_2(\bar{X}_t) \, dW_t^2 + \Sg_\perp(\bar{X}_t)^{1/2} \, d\wdt{W}_t, \qquad Z_0 = 0.
\end{split}
\eeq
\begin{thm}\label{thm:clt}
Let Assumptions \ref{as:dini} and \ref{ass:slow} hold, and assume that $G(x,y) = G(x)$ belongs to $C^1(\rr^{d_1})$ and $F \in \CH_m^\dini$. Suppose that either case (a) or case (b) holds, that $\lambda_{i,\e} \to \lambda_i$ as $\e \to 0$ for $i \in \{0,1,2\}$, and that the solution to \eqref{eq:averaged} is nonexplosive. When $\ell_2 > 0$, suppose in addition that \assmref{as:c} holds. Then, for every $T > 0$, the normalized deviation process $Z^\e$ defined in \eqref{Z-def} satisfies
\beq{eq:cltconv}
(\bar{X}, Z^\e, W^1, W^2) \Rightarrow (\bar{X}, Z, W^1, W^2) \quad \text{in } C([0,T]; \rr^{2d_1+n_0}),
\eeq
where $Z$ is the unique strong solution to \eqref{clt-lim}. 
\end{thm}

\begin{rem}\label{rem:clt}
\begin{itemize}
\item[\rm (i)] Suppose $\ell_2>0$ and $\CL_c\Phi\in\CH_m^\dini$. By \thmref{thm:Poisson}, $\Psi:=-u_{\CL_c\Phi}$ solves the Poisson equation with source $\CL_c\Phi$. By \propref{prop:cltclassical} with $\Xi=\Upsilon+\ell_2\Psi$ solving \eqref{eq:secondPoisson}, we obtain \thmref{thm:clt} without \assmref{as:c} if we replace $\tfrac12\partial_z^2M_H(x,0)$ in \eqref{eq:mainB} by $\overline{\CL_c\Psi}(x)$. When \assmref{as:c} also holds, these quantities agree by \eqref{eq:firstresponse} and \eqref{eq:equivresponse}.
\item[\rm (ii)] The proof of \thmref{thm:clt} uses \assmref{as:dini}, $F,H\in\CH_m^\dini$ and \assmref{as:c} only through \thmref{thm:Poisson} and Lemmas \ref{lem:P12} and \ref{lem:P3}. For the corresponding hypotheses on controllable diffusions, we refer to Propositions \ref{prop:cltclassical} and \ref{prop:cltpert}.
\end{itemize}
\end{rem}

\section{The Poisson equation under synchronous contraction}\label{sec:poisson}
In this section, we establish moment and stability estimates for \eqref{frozen} and its stochastic flow, and we prove Theorems \ref{thm:Poisson}, \ref{prop:sharp} and \ref{prop:wasserstein}. The proofs of the auxiliary lemmas, of the corollaries and of \propref{prop:second} are given in \appref{app:proofs}. 
\subsection{The frozen process}\label{sec:frozen}
Throughout this subsection, we assume \assmref{as:dini} and fix $R>0$. The constants $C$ and $C_T$ may depend on $R$ and $q$, and $C_T$ may also depend on $T$. They are uniform in $t$, $y$ and $x$ for $|x|\leq R$. We define $K_R^*:=\sup_{|x|\leq R}(|b(x,0)|+\|\sg(x,0)\|)$ and
\beq{eq:mu1q}
\mu_{1,q}:=\mu_1+(d_2+q-2)\Lambda_+\mu_0^2,\qquad \nu_q:=-\frac{q\mu_{1,q}}{8\Lambda_+},\qquad \ga_*:=-\frac{\mu_{1,p}}{8\Lambda_+},\qquad 2\leq q\leq p.
\eeq
By \eqref{eq:contraction}, we have $\mu_{1,q}\leq\mu_{1,p}<0$ and $\nu_q/q\geq\ga_*>0$ for $2\leq q\leq p$.

Let $\zeta$ be a continuous adapted $\rr^{d_2}$-valued process solving
\beq{lin-eq}
d\zeta_t=(\mathbf J_t\zeta_t+A_t)dt+(\mathbf D_t+K_t)dW_t,
\eeq
where $\mathbf J_t,\mathbf D_t,A_t,K_t$ are progressively measurable processes with values in $\rr^{d_2\times d_2}$, $\rr^{d_2\times n_0}$, $\rr^{d_2}$, $\rr^{d_2\times n_0}$, respectively. We assume that, a.s., for all $t\geq0$,
\beqa{lin-cond}
Q\mathbf J_t+\mathbf J_t^\top Q\leq\mu_1I,\qquad \|\mathbf D_t\|\leq\mu_0|\zeta_t|,\qquad \int_0^t\big(\|\mathbf J_s\||\zeta_s|+|A_s|+|K_s|^2\big)ds<\infty.
\eeqa
\begin{lem}\label{lem:lin}
Let $2\leq q\leq p$, and suppose $\zeta$ satisfies \eqref{lin-eq} and \eqref{lin-cond}. Then, there exists a constant $C$ depending only on $q,Q,\mu_0,\mu_1,d_2$ such that, for all $t\geq0$,
\beqa{lin-est}
\EE|\zeta_t|^q\leq Ce^{-\nu_qt}\EE|\zeta_0|^q+C\int_0^te^{-\nu_q(t-s)}\big(\EE|A_s|^q+\EE|K_s|^q\big)ds.
\eeqa
\end{lem}
For $A=K=0$, \eqref{lin-est} and $\nu_q/q\geq\ga_*$ yield, for $2\leq q\leq p$ and $t\geq0$,
\beqa{eq:lindecay}
\|\zeta_t\|_q\leq C^{1/q}e^{-(\nu_q/q)t}\|\zeta_0\|_q\leq C^{1/q}e^{-\ga_*t}\|\zeta_0\|_q.
\eeqa
\begin{lem}\label{lem:mom-Y}
For every $x$ and $y$, equation \eqref{frozen} admits a unique global strong solution $Y^{x,y}$. For every $T>0$ and $2\leq q\leq p$, there exist constants $C$ and $C_T$ such that, for all $|x|\leq R$, $y,y'\in\rr^{d_2}$ and $t\geq0$, we have
\beq{mom-unif}
\sup_{t\geq0}\EE (1+|Y_t^{x,y}|)^q\leq C (1+|y|)^q,\qquad
\EE\sup_{s\leq T}(1+|Y_s^{x,y}|)^q\leq C_T(1+|y|)^q,
\eeq
\beq{coup}
\|Y_t^{x,y}-Y_t^{x,y'}\|_q\leq C e^{-\ga_*t}|y-y'|.
\eeq
Moreover, \eqref{frozen} has a unique invariant probability measure $\mu^x$ satisfying
\beq{mom-mu}
\sup_{|x|\leq R}\int_{\rr^{d_2}}(1+|y|)^p\mu^x(dy)<\infty.
\eeq
\end{lem}
The next estimate is the analogue of \cite[Proposition 5.3]{HH05}.
\begin{lem}\label{lem:wass}
Let $1\leq p'\leq p$. Then, there exists a constant $C$ such that, for all $t\geq0$, $|x|\leq R$, $y\in\rr^{d_2}$ and every measurable $h:\rr^{d_2}\to\rr$ with $[h]_{p'}<\infty$, we have
\beq{wass}
|P_t^xh(y)-\mu^x(h)|\leq C[h]_{p'}e^{-\ga_*t}(1+|y|)^{p'}.
\eeq
In particular, $\int_0^\infty|P_s^xh(y)-\mu^x(h)|ds\leq C\ga_*^{-1}[h]_{p'}(1+|y|)^{p'}$. 
\end{lem}
We now couple $Y^{x,y}$ and $Y^{x',y}$ using the same Brownian motion.
\begin{cor}\label{cor:x-lip}
Let $2\leq q\leq p/\theta_*$. Then, for all $|x|,|x'|\leq R$, $y\in\rr^{d_2}$ and $t\geq0$, we have
\beq{eq:paramlip}
\|Y_t^{x',y}-Y_t^{x,y}\|_q\leq C|x'-x|(1+|y|)^\theta.
\eeq
Consequently, the map $x\mapsto\mu^x$ is weakly continuous.
\end{cor}

\subsection{Derivatives of the frozen stochastic flow}\label{sec:flow}
In this subsection and \secref{sec:second}, we retain \assmref{as:dini}, $R$ and the convention for $C$ from \secref{sec:frozen}. The constant $\kappa\in(0,\ga_*]$ may vary from line to line.

The $x$-derivatives of the frozen flow need not decay in time. Derivatives involving at least one differentiation in $y$ decay exponentially. Since each variation solves a linear equation of the form \eqref{lin-eq}, \lemref{lem:lin} applies.
\begin{defn}\label{def:L2-der}
Let $O\subset\rr^k$ be open, $q\geq1$, and let $\{Z^u\}_{u\in O}$ be an $\rr^d$-valued random function with $\EE|Z^u|^q<\infty$ for every $u\in O$. If, for some $u\in O$ and $i\leq k$, there exists a random vector $\partial_{u_i}Z^u$ such that
\bed
\lim_{\dl\to0}\EE|\dl^{-1}(Z^{u+\dl e_i}-Z^u)-\partial_{u_i}Z^u|^q=0,
\eed
then $\partial_{u_i}Z^u$ is the partial $L^q$-derivative of $Z$ at $u$ in the direction $e_i$. We say that $Z$ is continuously differentiable in $L^q$ if all its partial $L^q$-derivatives exist on $O$ and are continuous in $L^q$.
\end{defn}
For $q=2$, this is the definition of Gihman and Skorohod \cite[p.~55]{GS72}. Higher order partial $L^q$-derivatives are defined inductively.

Let $Y=Y^{x,y}$. For $1\leq i,j\leq d_1+d_2$, we denote by $\partial_i Y$ and $\partial_{ij} Y$ the solutions of the linear equations
\beq{eq:var}
\begin{split}
d\partial_i Y_t&=(\partial_yb\,\partial_i Y_t+\partial_xb\,\partial_i x)dt+(\partial_y\sg\,\partial_i Y_t+\partial_x\sg\,\partial_i x)dW_t,\qquad \partial_i Y_0=\partial_i y,\\
d\partial_{ij} Y_t&=\big(\partial_yb\,\partial_{ij} Y_t+\nabla^2b[\partial_i(x,Y_t),\partial_j(x,Y_t)]\big)dt\\
&\quad+\big(\partial_y\sg\,\partial_{ij} Y_t+\nabla^2\sg[\partial_i(x,Y_t),\partial_j(x,Y_t)]\big)dW_t,\qquad\qquad \partial_{ij} Y_0=0,
\end{split}
\eeq
where $\partial_i(x,Y_t):=(\partial_i x,\partial_i Y_t)$ and the coefficients are evaluated at $(x,Y_t)$. For $g=b,\sg$, the processes $\partial_yg(x,Y_t)$, $\partial_xg(x,Y_t)$ and $\nabla^2g(x,Y_t)$ are continuous and adapted. Hence, the linear equations have unique solutions. By uniqueness and the symmetry of the Hessians, $\partial_{ij} Y=\partial_{ji}Y$. For H\"older's inequality, we define $q_\rho:=\frac p{(|\rho|-1)\theta+|\al|\theta_*+|\beta|}$ for $|\rho|\geq1$. For $\partial^\rho=\partial_{y_k},\partial_{x_i},\partial_{x_ix_j}$, the exponents are $p$, $q_1:=p/\theta_*$ and $q_2:=p/(\theta+2\theta_*)$, respectively. We also set $\mathfrak q:=p/(2\theta+2\theta_*)$. Since $p>4\theta+4\theta_*+2$, we have $\mathfrak q>2$ and
\beq{q-frak}
\frac1{q_{e_i+e_j}}=\frac\theta p+\frac1{q_{e_i}}+\frac1{q_{e_j}},\qquad \frac\theta p+\frac1{q_\rho}\leq\frac1{\mathfrak q}<\frac12\quad\text{for }1\leq|\rho|\leq2.
\eeq
When $\theta=0$, we interpret the H\"older exponent $p/\theta$ as $\infty$.
\begin{lem}\label{lem:flow}
Let $\rho=(\al,\beta)$ be a multi-index with $1\leq|\rho|\leq2$. Then,
\begin{itemize}
\item[(i)] For any $t\geq0$ and $1\leq q<q_\rho$, the partial $L^q$-derivative $\partial^\rho Y_t^{x,y}$ exists and admits a continuous adapted version solving \eqref{eq:var}.
\item[(ii)] There exist constants $C,\kappa>0$, independent of $t\geq0$, $|x|\leq R$ and $y\in\rr^{d_2}$, such that
\beq{flow-est}
\EE|\partial^\rho Y_t^{x,y}|^q\leq C(1+|y|)^{(2|\al|+|\beta|-1)\theta q}e^{-\kappa q\indi_{\{\beta\ne0\}}t},\qquad 2\leq q\leq q_\rho.
\eeq
\item[(iii)] For every $T>0$ and $1\leq q<q_\rho$, we have
\bed
\lim_{(x',y')\to(x,y)}\sup_{t\leq T}\EE\big|\partial^\rho Y_t^{x',y'}-\partial^\rho Y_t^{x,y}\big|^q=0,
\eed
and $t\mapsto\partial^\rho Y_t^{x,y}$ is continuous in $L^q$.
\end{itemize}
\end{lem}

\begin{cor}\label{cor:Pt}
Let $h\in\CH_m^\dini$ with $p>m+2\theta+2\theta_*$. For any multi-index $\rho=(\al,\beta)$ with $1\leq|\rho|\leq2$, the derivative $\partial_x^\al\partial_y^\beta(P_t^xh^x)(y)$ exists, is continuous in $(x,y)$, and satisfies
\beq{Pt-diff-under-E}
\partial_x^\al\partial_y^\beta(P_t^xh^x)(y)=\EE\big[\partial_x^\al\partial_y^\beta\{h(x,Y_t^{x,y})\}\big],
\eeq
that is, for $1\leq i,j\leq d_1+d_2$, we have
\beq{eq:chain}
\begin{split}
\partial_i(P_t^xh^x)(y)&=\EE \nabla h(x,Y_t)[\partial_i(x,Y_t)],\\
\partial_{ij}(P_t^xh^x)(y)&=\EE\big(\nabla^2h(x,Y_t)[\partial_i(x,Y_t),\partial_j(x,Y_t)]+\partial_yh(x,Y_t)\partial_{ij} Y_t\big).
\end{split}
\eeq
Moreover, there exist constants $C,\kappa>0$ such that, for all $t\geq0$, $|x|\leq R$ and $y\in\rr^{d_2}$,
\beq{Pt-est}
\big|\partial_x^\al\partial_y^\beta(P_t^xh^x)(y)\big|\leq
\begin{cases}
C(1+|y|)^{m-1+(2|\al|+|\beta|-1)\theta}e^{-\kappa t},&\beta\ne0,\\[1mm]
C\big[(1+|y|)^m+(1+|y|)^{m-1+(2|\rho|-1)\theta}\big],&\beta=0.
\end{cases}
\eeq
\end{cor}

\subsection{Second-order regularity in the parameter}\label{sec:second}
To differentiate \eqref{uh} under the integral sign in $x$, we need time-integrable bounds for $\partial_x(P_t^xh^x)-\partial_x\bar h$ and $\partial_x^2(P_t^xh^x)-\partial_x^2\bar h$. Since \lemref{lem:flow} yields no decay for pure $x$-derivatives, we compare variations starting at $y$ and $y'$ and use the semigroup property.
\begin{lem}\label{lem:dini}
Let $|x|\leq R$, $y,y'\in\rr^{d_2}$, $Y=Y^{x,y}$ and $Y'=Y^{x,y'}$. Let $p_1:=p/(\theta+\theta_*+1)$ and $p_2:=p/(2\theta+2\theta_*+1)$. Then, there exists $\kappa>0$ such that, for $\wdt\dini(t):=e^{-\kappa t}+\dini(e^{-\kappa t})$, all $t\geq0$ and all $i,j\leq d_1$, we have
\beq{eq:Udiff}
\|\partial_{x_i}Y_t-\partial_{x_i}Y_t'\|_{p_1}\leq Ce^{-\kappa t}(1+|y|+|y'|)^{2\theta}|y-y'|,
\eeq
\beq{eq:K}
\|\partial_{x_ix_j}Y_t-\partial_{x_ix_j}Y_t'\|_{p_2}\leq C(1+|y|+|y'|)^{4\theta}(1+|y-y'|)\wdt\dini(t).
\eeq
Moreover, $\int_0^\infty\wdt\dini(t)dt<\infty$.
\end{lem}

\begin{prop}\label{prop:second}
Let $h\in\CH_m^\dini$ with $p>m+2\theta+2\theta_*$. Then, $\bar h\in C^2(\rr^{d_1})$, and for all $t\geq0$, $|x|\leq R$ and $y\in\rr^{d_2}$, we have
\beq{second-est}
|\partial_x(P_t^xh^x)-\partial_x\bar h|\leq Ce^{-\kappa t}(1+|y|)^{m+2\theta},\quad
|\partial_x^2(P_t^xh^x)-\partial_x^2\bar h|\leq C\wdt\dini(t)(1+|y|)^{m+4\theta},
\eeq
where $\wdt\dini$ is the function in \lemref{lem:dini}.
\end{prop}

\subsection{Proof of \thmref{thm:Poisson}}
\proofstep{Step 1. Regularity of $u_h$} Let $h\in\CH_m^\dini$ with $p>m+2\theta+2\theta_*$, and let $R>0$. By \eqref{eq:hclass}, we have $|\partial_yh(x,y)|\leq C(1+|y|)^{m-1}$ for $|x|\leq R$, so the mean value theorem yields $|h(x,y)-h(x,y')|\leq C|y-y'|((1+|y|)^{m-1}+(1+|y'|)^{m-1})$, that is, $[h^x]_m\leq C$. Hence, \lemref{lem:wass} with $p'=m$ yields $|P_s^xh^x(y)-\bar h(x)|\leq Ce^{-\ga_*s}(1+|y|)^m$. Thus, the integral in \eqref{uh} converges, and $|u_h(x,y)|\leq C\ga_*^{-1}(1+|y|)^m$.

By \corollaryref{cor:Pt} and \propref{prop:second}, $(x,y)\mapsto P_s^xh^x(y)$ and $\bar h$ are $C^2$. For $|x|\leq R$ and $|y|\leq N$, \eqref{Pt-est} and \eqref{second-est} yield $|\partial(P_s^xh^x-\bar h)|\leq C_{R,N}(e^{-\kappa s}+\wdt\dini(s))$ for every partial derivative $\partial$ of order one or two. This bound is integrable on $[0,\infty)$ by \lemref{lem:dini}. Hence, differentiation under the integral sign and dominated convergence yield $u_h\in C^2(\rr^{d_1+d_2})$, with $\partial u_h=-\int_0^\infty\partial(P_s^xh^x-\bar h)\,ds$. Integrating \eqref{Pt-est} for derivatives involving $y$ and \eqref{second-est} for pure $x$-derivatives, we obtain \eqref{Phi-est}.

\proofstep{Step 2. The Poisson equation} By the invariance of $\mu^x$, we have $\mu^x(P_s^xh^x)=\bar h(x)$. Since $|P_s^xh^x(y)-\bar h(x)|\leq Ce^{-\ga_*s}(1+|y|)^m$ and $\mu^x$ has finite moments of order $p>m$ by \eqref{mom-mu}, Fubini's theorem yields $\mu^x(u_h^x)=-\int_0^\infty(\mu^x(P_s^xh^x)-\bar h(x))ds=0$. For $t>0$, the Markov property yields $P_t^x(P_s^xh^x)=P_{t+s}^xh^x$. By the same bound and \eqref{mom-unif}, we can apply Fubini's theorem again and obtain $P_t^xu_h^x(y)=-\int_0^\infty(P_{t+s}^xh^x(y)-\bar h(x))ds=-\int_t^\infty(P_s^xh^x(y)-\bar h(x))ds$, that is,
\beqa{eq:poissonidentity}
P_t^xu_h^x(y)-u_h(x,y)=\int_0^t(P_s^xh^x(y)-\bar h(x))ds.
\eeqa
By \eqref{eq:coefgrowth}, we have $|b(x,y)|\leq|b(x,0)|+C(1+|y|)^{\theta}|y|\leq C(1+|y|)^{1+\theta}$, and by \assmref{as:dini}(ii), $\|\sg(x,y)\|\leq K_R^*+\mu_0|y|$. We have $|a:\partial_y^2u_h|\leq|\sg|^2|\partial_y^2u_h|$ and $|\sg|^2\leq d_2\|\sg\|^2$. Thus, by \eqref{Phi-est}, we obtain $|\CL_0u_h|\leq|b||\partial_yu_h|+\half|\sg|^2|\partial_y^2u_h|\leq C(1+|y|)^{m+\theta+1}$ and $|\partial_yu_h\,\sg|\leq C(1+|y|)^m$. Let $\tau_N:=\inf\{t\geq0:|Y_t^{x,y}|\geq N\}$. It\^o's formula yields $\EE u_h(x,Y_{t\wedge\tau_N}^{x,y})-u_h(x,y)=\EE\int_0^{t\wedge\tau_N}\CL_0u_h(x,Y_s^{x,y})ds$, since the stochastic integral stopped at $\tau_N$ has mean zero. Since $m+\theta+1<m+2\theta+2\theta_*<p$, the second estimate in \eqref{mom-unif} provides the integrable bound $\sup_{s\leq t}(1+|Y_s^{x,y}|)^{m+\theta+1}$ for both sides, and dominated convergence allows us to let $N\to\infty$. Thus, $P_t^xu_h^x(y)-u_h(x,y)=\int_0^tP_s^x(\CL^xu_h^x)(y)ds$. Comparing with \eqref{eq:poissonidentity}, we have $\int_0^tP_s^x(\CL^xu_h^x-h^x+\bar h(x))(y)ds=0$ for all $t>0$. The function $g:=\CL^xu_h^x-h^x+\bar h(x)$ is continuous with polynomial growth, so $s\mapsto P_s^xg(y)=\EE g(Y_s^{x,y})$ is continuous at $s=0$ by the continuity of the paths, \eqref{mom-unif} and dominated convergence. Dividing by $t$ and letting $t\downarrow0$, we obtain $g(y)=0$, that is, $\CL^xu_h^x=h^x-\bar h(x)$ pointwise.

\proofstep{Step 3. Uniqueness} Let $v$ be another classical solution to \eqref{Poi} satisfying $\mu^x(v^x)=0$ and $|v|\leq C_R(1+|y|)^k$ for some $k<p$. Then, $\CL^x(v^x-u_h^x)=0$ and $|v-u_h|\leq C(1+|y|)^{\max\{k,m\}}$ with $\max\{k,m\}<p$. It\^o's formula up to $\tau_N$ yields $\EE(v-u_h)(x,Y_{t\wedge\tau_N}^{x,y})=(v-u_h)(x,y)$. Letting $N\to\infty$ by the second estimate in \eqref{mom-unif} and dominated convergence, we obtain $P_t^x(v^x-u_h^x)=v^x-u_h^x$ for all $t\geq0$. By \eqref{wass} with $p'=1$ and \eqref{mom-unif}, the laws of $Y_t^{x,y}$ converge weakly to $\mu^x$ as $t\to\infty$, and $\sup_{t\geq0}\EE(1+|Y_t^{x,y}|)^p<\infty$ with $p>\max\{k,m\}$ implies that the family $\{(v-u_h)(x,Y_t^{x,y})\}_{t\geq0}$ is uniformly integrable. Consequently, $(v-u_h)(x,y)=P_t^x(v^x-u_h^x)(y)\to\mu^x(v^x-u_h^x)=0$ as $t\to\infty$, and $v=u_h$.

\proofstep{Step 4. Dependence of the constants on $R$} In Sections \ref{sec:frozen}, \ref{sec:flow} and \ref{sec:second} as well as \appref{app:proofs}, the constants depend on $R$ solely through $K_R^*=\sup_{|x|\leq R}(|b(x,0)|+\|\sg(x,0)\|)$ and the constants $C_R$ in \eqref{eq:coefgrowth} and \eqref{eq:hclass}. This proves the final assertion. \qed 

\subsection{Proof of \thmref{prop:sharp}}\label{sec:sharp}
\proofstep{Step 1. A smooth modulus comparable to $\dini$} By concavity and $\dini(0)=0$, we have $\dini(\lambda r)\geq\lambda\dini(r)$ for $\lambda,r\in[0,1]$. In particular, $\dini(2s)\leq2\dini(s)$ for $0\leq s\leq1/2$, and $\dini(1)\leq2\dini(1/2)\leq2\dini(s)$ for $1/2<s\leq1$. Thus, $\dini(2s\wedge1)\leq2\dini(s)$. The divergence of the Dini integral implies $\dini(1)>0$. Taking $r=1$ and $\lambda=s$ gives $s\leq\dini(s)/\dini(1)$ for $0\leq s\leq1$.

Define $\dini_1(r):=\int_{1/2}^1\chi_1(s)\dini(sr)ds$ for $0<r<1$, where $\chi_1\in C_c^\infty((1/2,1))$ is nonnegative with integral one. Integrating $\half\dini(r)\leq s\dini(r)\leq\dini(sr)\leq\dini(r)$ against $\chi_1(s)ds$, we have $\half\dini(r)\leq\dini_1(r)\leq\dini(r)$. 
The change of variables $u=sr$ yields $\dini_1(r)=\int_0^1 r^{-1}\chi_1(u/r)\dini(u)du$. Define $\psi_0:=\chi_1$ and $\psi_{n+1}(s):=-(n+1)\psi_n(s)-s\psi_n'(s)$ for $n\geq0$. Each $\psi_n$ is smooth with support in $(1/2,1)$. Since $\partial_r(r^{-n-1}\psi_n(u/r))=r^{-n-2}\psi_{n+1}(u/r)$, induction yields $\partial_r^n(r^{-1}\chi_1(u/r))=r^{-n-1}\psi_n(u/r)$. For $C_n:=\|\psi_n\|_\infty$, the bound $C_n r^{-n-1}\indi_{\{r/2\leq u\leq r\}}$ on this derivative is locally uniform in $r>0$. Differentiating under the integral sign and using $\dini(u)\leq\dini(r)$ for $u\leq r$, we obtain, for $0<r<1$,
\beq{eq:modsmooth}
|\dini_1^{(n)}(r)|\leq\int_{r/2}^rC_nr^{-n-1}\dini(u)du\leq C_nr^{-n}\dini(r),\qquad n=0,1,2,3.
\eeq
\proofstep{Step 2. The function $\ell_\dini$} Let $\chi,\chi_0$ be nonnegative smooth functions such that $\chi$ is even, $\chi=1$ on $[-1,1]$, $\chi=0$ outside $[-2,2]$, $\chi_0=1$ on $[0,1/4]$ and $\chi_0(r)=0$ for $r\geq1/2$. Define
\beq{eq:badf}
\ell_\dini(x,r)=\begin{cases}x^2\chi(x/r)\chi_0(r)\dini_1(r),&0<r<1,\\0,&r\leq0\text{ or }r\geq1.\end{cases}
\eeq
By \eqref{eq:badf}, $\ell_\dini$ is nonnegative, even in $x$ and zero when $x=0$ or $r\notin(0,1/2)$. For $|x|\leq r\leq1/4$ with $r>0$, both cutoffs equal one, so $\ell_\dini(x,r)=x^2\dini_1(r)$.
On the support of $\ell_\dini$, we have $|x|\leq2r$. 

Let $\phi_{0,0}(s):=s^2\chi(s)$, so that $x^2\chi(x/r)=r^2\phi_{0,0}(x/r)$ for $r>0$. Suppose that $\partial_x^i\partial_r^j(x^2\chi(x/r))=r^{2-i-j}\phi_{i,j}(x/r)$ for a smooth function $\phi_{i,j}$ with support in $[-2,2]$. Then, $\partial_x^{i+1}\partial_r^j(x^2\chi(x/r))=r^{1-i-j}\phi_{i,j}'(x/r)$ and $\partial_x^i\partial_r^{j+1}(x^2\chi(x/r))=r^{1-i-j}((2-i-j)\phi_{i,j}(s)-s\phi_{i,j}'(s))|_{s=x/r}$. By induction on $i+j$, we obtain $|\partial_x^i\partial_r^j(x^2\chi(x/r))|\leq C_{i,j}r^{2-i-j}$ for $x\in\rr$ and $r>0$.
For $0<r<1$ and $i+j=n\leq3$, the Leibniz rule yields $\partial_x^i\partial_r^j\ell_\dini=\sum_{j_1+j_2+j_3=j}\frac{j!}{j_1!\,j_2!\,j_3!}\partial_x^i\partial_r^{j_1}(x^2\chi(x/r))\chi_0^{(j_2)}(r)\dini_1^{(j_3)}(r)$.
By the bound on $\partial_x^i\partial_r^j(x^2\chi(x/r))$ and \eqref{eq:modsmooth}, each summand is bounded by $Cr^{2-i-j_1}r^{-j_3}\dini(r)=Cr^{2-n+j_2}\dini(r)\leq Cr^{2-n}\dini(r)$. Hence, we have
\beq{eq:hwbound}
|\nabla^n\ell_\dini(x,r)|\leq C_nr^{2-n}\dini(r),\qquad x\in\rr,\ 0<r<1,\ n=0,1,2,3.
\eeq
The function $\ell_\dini$ is smooth for $r>0$ and vanishes for $r\leq0$. Fix $x_0\in\rr$. By \eqref{eq:hwbound} with $n=0$, $|\ell_\dini(x,r)|\leq Cr^2$ for $0<r<1$, so $\nabla \ell_\dini(x_0,0)=0$. For $n=1$, we have $|\nabla \ell_\dini(x,r)|\leq Cr\dini(r)=o(r)$ as $r\downarrow0$, uniformly in $x$. Thus, $\nabla^2\ell_\dini(x_0,0)=0$. For $n=2$, we have $|\nabla^2\ell_\dini(x,r)|\leq C\dini(r)\to0$ as $r\downarrow0$, so $\nabla^2\ell_\dini$ is continuous at $(x_0,0)$. Since $\ell_\dini$ has compact support, $\ell_\dini\in C_b^2(\rr^2)$.

Let $x\in\rr$ and $0<r-r'\leq1$. If $r'\leq r-r'$, then $r\leq2(r-r')$. Since $\nabla^2\ell_\dini(x,\cdot)$ vanishes outside $(0,1/2)$, \eqref{eq:hwbound} with $n=2$, monotonicity of $\dini$ and $\dini(2s\wedge1)\leq2\dini(s)$ from Step 1 yield
$
|\nabla^2\ell_\dini(x,r)|+|\nabla^2\ell_\dini(x,r')|\leq C\dini(2|r-r'|\wedge1)\leq2C\dini(|r-r'|).
$
If $r'>r-r'$, both Hessians vanish when $r'\geq1/2$. For $r-r'<r'<1/2$, we have $r<2r'<1$. By \eqref{eq:hwbound} with $n=3$ and $\dini(u)/u\leq\dini(r-r')/(r-r')$ for $r'\leq u\leq r$, we have
\bea\disp
|\nabla^2\ell_\dini(x,r)-\nabla^2\ell_\dini(x,r')|\ad \leq\int_{r'}^r|\partial_r\nabla^2\ell_\dini(x,u)|du \leq C\int_{r'}^r\frac{\dini(u)}udu \\
\aad \leq C(r-r')\frac{\dini(r-r')}{r-r'}=C\dini(|r-r'|).
\eea
Thus, by symmetry in $r,r'$, we have
\beq{eq:hwmod}
|\nabla^2\ell_\dini(x,r)-\nabla^2\ell_\dini(x,r')|\leq C\dini(|r-r'|),\qquad \forall\, x\in\rr,\ |r-r'|\leq1.
\eeq

\proofstep{Step 3. The source $h$ has modulus $\dini$} Let $d_1=1$, $d_2=2$ and $y=(q,v)$, and consider
\beq{eq:badbase}
dq_t=-q_tdt,\qquad dv_t=-v_tdt+\sqrt2\,dW_t,
\eeq
with a one-dimensional standard Brownian motion $W$. Let  $h(x,q,v)=\ell_\dini(x,q)$. The solution with initial value $(q,v)$ is $q_t=qe^{-t}$ and $v_t=ve^{-t}+\sqrt2\int_0^te^{-(t-s)}dW_s$. If $(q_0,v_0)$ has the law $\dl_0\otimes N(0,1)$ and is independent of $W$, then $q_t=0$, and $v_t$ is Gaussian with mean zero and variance $e^{-2t}+1-e^{-2t}=1$. Thus, the  invariant measure of \eqref{eq:badbase} is $\dl_0\otimes N(0,1)$, which is singular with respect to the Lebesgue measure on $\rr^2$. Since $J=-I_2$ and $\sg$ is constant, \eqref{eq:contraction} holds with $Q=I_2$, $\mu_1=-2$ and $\mu_0=0$. The coefficients $b(x,q,v)=(-q,-v)^\top$ and $\sg=(0,\sqrt2)^\top$ satisfy \assmref{as:dini}(i) with $\theta=0$, and the diffusion matrix $\sg\sg^\top$ is nonzero and has rank one. 

Since $\ell_\dini\in C_b^2(\rr^2)$, $|q-q'|\leq|y-y'|$ and $\dini$ is nondecreasing, \eqref{eq:hwmod} yields $h\in\CH_1^\dini$. Since $q_t=qe^{-t}$ is deterministic, we have $P_t^xh^x(q,v)=\ell_\dini(x,qe^{-t})$. Because $\mu^x(h^x)=\ell_\dini(x,0)=0$, \eqref{uh} reduces to $
u_h(x,q,v)=-\int_0^\infty \ell_\dini(x,qe^{-t})dt=-\int_0^q\ell_\dini(x,r)r^{-1} dr,\, q>0$. The integral converges, since $0\leq \ell_\dini(x,r)\leq Cr^2$ for all $r>0$ by \eqref{eq:hwbound} with $n=0$. For $q\leq0$, we have $\ell_\dini(x,qe^{-t})=0$, and thus $u_h(x,q,v)=0$.
For $0<|x|<q<1/4$, we use $\ell_\dini\geq0$ and $\ell_\dini(x,r)=x^2\dini_1(r)\geq x^2\dini(r)/2$ on $[|x|,q]$ to obtain
\beq{eq:baddiv}
\begin{split}
-\frac{u_h(x,q,v)}{x^2}&=\frac1{x^2}\int_0^q\frac{\ell_\dini(x,r)}rdr\geq\frac1{x^2}\int_{|x|}^q\frac{\ell_\dini(x,r)}rdr\\
&=\int_{|x|}^q\frac{\dini_1(r)}r dr\geq\half\int_{|x|}^q\frac{\dini(r)}r dr\to\infty\quad\text{as }x\to0.
\end{split}
\eeq
The limit follows from the monotone convergence theorem, since $\int_q^1\dini(r)r^{-1}dr\leq\dini(1)\ln(1/q)<\infty$ implies $\int_0^q\dini(r)r^{-1}dr=\infty$. Fix $q\in(0,1/4)$ and $v\in\rr$. If $x\mapsto u_h(x,q,v)$ were twice differentiable at $x=0$, then Taylor's formula with the Peano remainder would yield $u_h(\pm x,q,v)=u_h(0,q,v)\pm x\partial_xu_h(0,q,v)+\half x^2\partial_x^2u_h(0,q,v)+o(x^2)$, and hence
\beq{eq:symquot}
\frac{u_h(x,q,v)+u_h(-x,q,v)-2u_h(0,q,v)}{x^2}\to\partial_x^2u_h(0,q,v)\in\rr\qquad\text{as }x\to0.
\eeq 
By evenness and $\ell_\dini(0,\cdot)=0$, the quotient in \eqref{eq:symquot} equals $2u_h(x,q,v)/x^2\to-\infty$ as $x\to0$ by \eqref{eq:baddiv}. Hence, $u_h$ is not twice differentiable in $x$ at $0$.

\proofstep{Step 4. The drift $b$ has modulus $\dini$} We take  $b(x,q,v)=(-q+\dl \ell_\dini(x,q),-v)^\top$ with $\dl>0$ and $\dl\|\partial_q\ell_\dini\|_\infty<1/2$, $\sg=(0,\sqrt2)^\top$, and $h(x,q,v)=q$. Consequently, $J(x,y)$ is diagonal with entries $-1+\dl\partial_q\ell_\dini(x,q)\leq-1/2$ and $-1$, so that $QJ+J^\top Q\leq-I_2$ for $Q=I_2$. Thus, \eqref{eq:contraction} holds with $Q=I_2$, $\mu_1\leq-1$ and $\mu_0=0$ for every $p\geq1$. The invariant measure is still $\dl_0\otimes N(0,1)$, since $q=0$ is a stationary point of the first equation and the second equation is unchanged. Since the only nonlinear term is $\dl \ell_\dini$, \eqref{eq:hwmod} yields \assmref{as:dini}(i) with $\theta=0$. Also, $b(x,0)=0$ and $h\in\CH_1^\dini$.

Since $\ell_\dini(x,0)=0$, we have $-r+\dl \ell_\dini(x,r)=\int_0^r\partial_q(-q+\dl \ell_\dini(x,q))dq\leq-r/2$ for $r>0$. Let $q_t$ solve $\dot q_t=-q_t+\dl \ell_\dini(x,q_t)$ with $q_0=q$. For $q>0$, uniqueness and the equilibrium at $0$ imply $q_t>0$. Hence, $\dot q_t\leq-q_t/2$ and $0<q_t\leq qe^{-t/2}$. For $q\leq0$, we have $q_t=qe^{-t}$ since $\ell_\dini(x,qe^{-t})=0$. Thus, $|q_t|\leq|q|e^{-t/2}$ in both cases.

Since $P_t^xh^x(q,v)=q_t$ and $\bar h=0$, \eqref{uh} reads $u_h(x,q,v)=-\int_0^\infty q_tdt$, which converges by the preceding bound. For $q\leq0$, we have $u_h(x,q,v)=-\int_0^\infty qe^{-t}dt=-q$. For $q>0$, $q_t$ decreases strictly to zero as $t\to\infty$, so the substitution $r=q_t$ yields
\bed
u_h(x,q,v)=-\int_0^\infty\frac{q_t\,(-\dot q_t)}{q_t-\dl \ell_\dini(x,q_t)}dt=-\int_0^q\frac{r}{r-\dl \ell_\dini(x,r)}dr,\qquad u_h(0,q,v)=-q.
\eed
Here, $\ell_\dini(0,\cdot)=0$. For $0<|x|<q<1/4$, we use $0<r-\dl \ell_\dini(x,r)\leq r$ and the lower bound from \eqref{eq:baddiv} to obtain
\bed
\begin{split}
-\frac{u_h(x,q,v)-u_h(0,q,v)}{x^2}&=\frac1{x^2}\int_0^q\Big(\frac{r}{r-\dl \ell_\dini(x,r)}-1\Big)dr=\int_0^q\frac{\dl \ell_\dini(x,r)}{x^2(r-\dl \ell_\dini(x,r))}dr\\
&\geq\dl\int_{|x|}^q\frac{\ell_\dini(x,r)}{x^2r}dr=\dl\int_{|x|}^q\frac{\dini_1(r)}r dr \geq\frac\dl2\int_{|x|}^q\frac{\dini(r)}rdr\to\infty\quad
\end{split}
\eed 
as $x\to0$. 
By evenness of $\ell_\dini$ in $x$, the functions $q_t$ and $u_h$ are even in $x$. Hence, the quotient in \eqref{eq:symquot} equals $2(u_h(x,q,v)-u_h(0,q,v))/x^2\to-\infty$ as $x\to0$, ruling out twice differentiability at $0$.

\proofstep{Step 5. The diffusion coefficient $\sg$ has modulus $\dini$} We take $b(x,y)=(-q,-v)^\top$ and $\sg(x,q,v)=(0,\sg_*(x,q))^\top$, where $\sg_*(x,q):=\sqrt{2(1+\dl \ell_\dini(x,q))}$ with $\dl>0$. Since $\ell_\dini\geq0$ and $\ell_\dini\in C_b^2$, we have $\sg_*\geq\sqrt2$, $\sg_*\in C_b^2$, $\nabla\sg_*=\dl\nabla \ell_\dini/\sg_*$ and $\nabla^2\sg_*=\dl\nabla^2\ell_\dini/\sg_*-\dl^2\nabla \ell_\dini\otimes\nabla \ell_\dini/\sg_*^3$.

Since $1/\sg_*$, $1/\sg_*^3$ and $\nabla \ell_\dini$ are bounded and Lipschitz in $q$, and $\nabla^2\ell_\dini$ is bounded, we have $|\nabla^2\sg_*(x,q)-\nabla^2\sg_*(x,q')|\leq C|\nabla^2\ell_\dini(x,q)-\nabla^2\ell_\dini(x,q')|+C|q-q'|$. For $|q-q'|\leq1$, \eqref{eq:hwmod} and the inequality $r\leq\dini(r)/\dini(1)$ of Step 1 bound the right-hand side by $C\dini(|q-q'|)$. Thus, \assmref{as:dini}(i) holds with $\theta=0$.  We have $\partial_q\sg_*=\dl\partial_q\ell_\dini/\sg_*$ and $\sum_{i=1}^2w_i\partial_{y_i}\sg(x,y)=w_1(0,\partial_q\sg_*(x,q))^\top$ for $w\in\rr^2$. Since $|\partial_q\sg_*|\leq C_0\dl$ with $C_0:=\|\partial_q\ell_\dini\|_\infty$, \assmref{as:dini}(ii) holds with $\mu_0=C_0\dl$. Since $J=-I_2$, $Q=I_2$ and $d_2=2$, \eqref{eq:contraction} reduces to $-2<-p\mu_0^2=-pC_0^2\dl^2$. When $\theta=0$, \assmref{as:dini}(iii) requires an exponent greater than $6$. We therefore choose $\dl>0$ so that $\max\{p,7\}C_0^2\dl^2<2$. For $q=0$, $q_t=qe^{-t}=0$ and $\sg_*(x,0)=\sqrt2$, so \eqref{eq:badbase} applies and $\dl_0\otimes N(0,1)$ remains invariant.

By It\^o's formula, $dv_t^2=(-2v_t^2+2+2\dl \ell_\dini(x,q_t))dt+2v_t\sg_*(x,q_t)dW_t$ with $q_t=qe^{-t}$. For $h(x,q,v)=v^2$, we have $h\in\CH_2^\dini$ and $\bar h(x)=1$ since the second marginal is $N(0,1)$. Since $\sg_*$ is bounded and $\EE\int_0^tv_s^2ds<\infty$, the stochastic integral $\int_0^t2v_s\sg_*(x,q_s)dW_s$ has mean zero. Hence, the function $t\mapsto\EE v_t^2-1$ satisfies $\frac{d}{dt}(\EE v_t^2-1)=-2(\EE v_t^2-1)+2\dl \ell_\dini(x,qe^{-t})$ with initial value $v^2-1$. Solving this linear equation, we have $\EE v_t^2-1=e^{-2t}(v^2-1)+2\dl\int_0^te^{-2(t-s)}\ell_\dini(x,qe^{-s})ds$.

Since $P_t^xh^x(q,v)-\bar h(x)=\EE v_t^2-1$, we integrate in $t$ over $(0,\infty)$. By Tonelli's theorem, we have
\bed
\begin{split}
\int_0^\infty\int_0^t2\dl e^{-2(t-s)}\ell_\dini(x,qe^{-s})ds\,dt&=2\dl\int_0^\infty \ell_\dini(x,qe^{-s})\int_s^\infty e^{-2(t-s)}dt\,ds\\
&=\dl\int_0^\infty \ell_\dini(x,qe^{-s})ds,
\end{split}
\eed
and $\int_0^\infty e^{-2t}dt=1/2$. Hence, \eqref{uh} yields $u_h(x,q,v)=-\half(v^2-1)-\dl\int_0^\infty \ell_\dini(x,qe^{-s})ds$.

For $q\leq0$, the last integral vanishes. By evenness and $\ell_\dini(0,\cdot)=0$, $u_h$ is even in $x$ with $u_h(0,q,v)=-\half(v^2-1)$. For $0<|x|<q<1/4$, the substitution $r=qe^{-s}$ 
and \eqref{eq:baddiv} yield $2(u_h(x,q,v)-u_h(0,q,v))/x^2=-2\dl x^{-2}\int_0^q\ell_\dini(x,r)r^{-1}dr\to-\infty$ as $x\to0$. Thus, \eqref{eq:symquot} rules out twice differentiability in $x$ at $0$.

For each fixed $x$, we verify \eqref{Poi} directly. By \eqref{eq:badf}, $\ell_\dini(0,\cdot)=0$ and $\ell_\dini(x,q)=0$ for $x\ne0$ and $q<|x|/2$. Thus, near $q=0$, the three formulas for $u_h^x$ in Steps 3, 4 and 5 reduce to $0$, $-q$ and $-\half(v^2-1)$, respectively. In particular, $u_h^x\in C^2(\rr^2)$ and $\mu^x(u_h^x)=0$. For $q>0$, we differentiate the three formulas in $q$ to obtain $-\ell_\dini(x,q)/q$, $-q/(q-\dl\ell_\dini(x,q))$ and $-\dl\ell_\dini(x,q)/q$, respectively. In Step 5, the terms involving $v$ in $\CL^xu_h^x$ sum to $v^2-1-\dl\ell_\dini(x,q)$. Substitution for $q>0$ and $q\leq0$ now yields $\CL^xu_h^x=h^x-\bar h(x)$ in all three cases.

\proofstep{Step 6. Uniqueness up to functions of $x$} The proofs of Lemmas \ref{lem:mom-Y} and \ref{lem:wass} do not rely on \eqref{eq:dini}, so the integral in \eqref{uh} converges in all three cases by \eqref{wass}. In Steps 3 and 5, we have $y\cdot b(x,y)=-|y|^2$. In Step 4, we have $q(-q+\dl \ell_\dini(x,q))\leq-q^2/2$, since $r-\dl \ell_\dini(x,r)\geq r/2$ for $r>0$ and $\ell_\dini(x,r)=0$ for $r\leq0$. For $p'\geq2$ and $Q=I_2$, we have $\nabla V_{p'}(y)=p'(1+|y|^2)^{p'/2-1}y$ and $|\nabla^2V_{p'}(y)|\leq C_{p'}(1+|y|^2)^{p'/2-1}$, so that $\CL^xV_{p'}(y)\leq p'(1+|y|^2)^{p'/2-1}y\cdot b(x,y)+C_{p'}\|\sg\|_\infty^2(1+|y|^2)^{p'/2-1}$. Furthermore, since $y\cdot b(x,y)\leq-|y|^2/2$ and $\sg$ is bounded, we have $\CL^xV_{p'}(y)\leq-\kappa_{p'}V_{p'}(y)+C_{p'}$ for every $p'\geq2$, which implies \eqref{mom-unif} with every exponent $p'\geq2$ as in Step 2 of the proof of \lemref{lem:mom-Y}.

Let $u$ be a classical solution to \eqref{Poi} satisfying $\mu^x(u^x)=0$ and $|u(x,y)|\leq C(1+|y|)^k$ for some $k$. Let $\tau_N:=\inf\{t\geq0:|Y_t^{x,y}|\geq N\}$. Then, It\^o's formula yields $\EE u(x,Y_{t\wedge\tau_N}^{x,y})-u(x,y)=\EE\int_0^{t\wedge\tau_N}\big(h(x,Y_s^{x,y})-\bar h(x)\big)ds$.

We have $|u(x,Y_{t\wedge\tau_N}^{x,y})|\leq C\sup_{s\leq t}(1+|Y_s^{x,y}|)^k$ and $|h(x,Y_s^{x,y})-\bar h(x)|\leq C(1+|Y_s^{x,y}|)^2$ in all three cases, and $\tau_N\to\infty$ as $N\to\infty$. Choosing $p'>\max\{k,2\}$ in the second bound in \eqref{mom-unif} and letting $N\to\infty$ via dominated convergence yields $P_t^xu^x-u^x=\int_0^tP_s^x(h^x-\bar h(x))ds$. By Step 4 of the proof of \lemref{lem:mom-Y}, the laws of $Y_t^{x,y}$ converge weakly to $\mu^x$ as $t\to\infty$. Since $\sup_{t\geq0}\EE(1+|Y_t^{x,y}|)^{p'}<\infty$ for $p'>k$, the family $\{u(x,Y_t^{x,y})\}_{t\geq0}$ is uniformly integrable. By continuity of $u(x,\cdot)$, we have $P_t^xu^x(y)\to\mu^x(u^x)=0$ as $t\to\infty$. Passing to the limit in the semigroup identity above yields $u=u_h$ by \eqref{uh}. For any classical solution of polynomial growth without the centering condition, $u-\mu^x(u^x)$ solves the same equation and has mean zero. Hence, $u=u_h+\mu^x(u^x)$.

Let $y_0:=(-1,0)$. By Steps 3, 4 and 5, we have $u_h(x,y_0)=0$, $u_h(x,y_0)=1$ and $u_h(x,y_0)=1/2$, respectively, for all $x$. Thus, for every such solution $u$ and every $y=(q,v)$ with $0<q<1/4$, the function $x\mapsto u(x,y)-u(x,y_0)=u_h(x,y)-u_h(x,y_0)$ is not twice differentiable at $x=0$. Hence, no such solution belongs to $C^2(\rr^{d_1+d_2})$.\qed 

\subsection{Proof of \thmref{prop:wasserstein}}
\proofstep{Step 1. Moments and an invariant measure} The coefficients of \eqref{eq:Wbad} are globally Lipschitz in $y$, so the equation has a unique global strong solution $Y^{x,y}$. For $Q=1$ and $q\geq2$, we have $V_q'(y)=q(1+y^2)^{q/2-1}y$ and $V_q''(y)=q(1+y^2)^{q/2-1}+q(q-2)(1+y^2)^{q/2-2}y^2$. Since $\half\sg^2=\tanh^2y$, we have
\bed
\begin{split}
\CL^xV_q(y)&=q(1+y^2)^{q/2-1}y(-y+\tanh x)+q(1+y^2)^{q/2-1}\tanh^2 y\\
&\quad+q(q-2)(1+y^2)^{q/2-2}y^2\tanh^2 y.
\end{split}
\eed
Using $|\tanh x|\leq1$, $\tanh^2y\leq1$, $y^2\leq1+y^2$ and $|y|\leq\half y^2+\half$, we obtain $\CL^xV_q(y)\leq q(1+y^2)^{q/2-1}(-\half y^2+q)=-\frac q2V_q(y)+q(q+\half)(1+y^2)^{q/2-1}$. By Young's inequality, $q(q+\half)(1+y^2)^{q/2-1}\leq\frac q4V_q(y)+C_q$, and hence $\CL^xV_q\leq-\frac q4V_q+C_q$. Applying It\^o's formula to $e^{qt/4}V_q(Y_t^{x,y})$ up to the exit time of $\{|y|<N\}$ and letting $N\to\infty$ by Fatou's lemma, as in Step 2 of the proof of \lemref{lem:mom-Y}, we obtain $\EE V_q(Y_t^{x,y})\leq e^{-qt/4}V_q(y)+4C_q/q$ for all $t\geq0$ and $x,y\in\rr$. By the Krylov--Bogoliubov theorem, \eqref{eq:Wbad} has an invariant probability measure $\mu^x$, and $\mu^x(V_q)\leq4C_q/q$ for every $q\geq2$ and $x\in\rr$.

\proofstep{Step 2. Convergence to equilibrium} Let $Y=Y^{x,y}$ and $Y'=Y^{x,y'}$ be driven by the same Brownian motion. Define $D_t:=\sqrt2(\tanh Y_t-\tanh Y_t')/(Y_t-Y_t')$ if $Y_t\ne Y_t'$, and $D_t:=0$ otherwise. Then, $|D_t|\leq\sqrt2$, since $\tanh$ is $1$-Lipschitz, and $d(Y_t-Y_t')=-(Y_t-Y_t')dt+D_t(Y_t-Y_t')dW_t$. Solving this linear equation, we have
\bed
Y_t-Y_t'=(y-y')e^{-t}\exp\bigg(\int_0^tD_s\,dW_s-\half\int_0^tD_s^2ds\bigg).
\eed
The last factor is positive and has expectation one by Novikov's condition. Thus, $\EE|Y_t-Y_t'|=e^{-t}|y-y'|$, and $Y_t\geq Y_t'$ for all $t\geq0$ if $y\geq y'$. Now let $Y_0'$ be random with law $\mu^x$ and independent of the Brownian motion. Then, $Y_t'$ has law $\mu^x$, and $\CW_1(P_t^x(y,\cdot),\mu^x)\leq\EE|Y_t-Y_t'|=e^{-t}\EE|y-Y_0'|\leq Ce^{-t}(1+|y|)$ by Step 1.

For a bounded Lipschitz function $\phi$ with Lipschitz constant $L$, we obtain $|P_t^x\phi(y)-\mu^x(\phi)|\leq L\CW_1(P_t^x(y,\cdot),\mu^x)\to0$ as $t\to\infty$. If $\nu$ is an invariant probability measure, then $\nu(\phi)=\nu(P_t^x\phi)\to\mu^x(\phi)$ by dominated convergence, since $|P_t^x\phi|\leq\|\phi\|_\infty$. Bounded Lipschitz functions determine probability measures, so $\nu=\mu^x$.

For $p>1$, we have $\frac1p=\frac1{2p-1}+\frac{2p-2}{(2p-1)2p}$. Hence, H\"older's inequality yields $\|Y_t-Y_t'\|_p\leq\|Y_t-Y_t'\|_1^{1/(2p-1)}\|Y_t-Y_t'\|_{2p}^{(2p-2)/(2p-1)}$. Since $\|Y_t-Y_t'\|_1\leq Ce^{-t}(1+|y|)$ and, by Step 1, $\|Y_t-Y_t'\|_{2p}\leq\|Y_t\|_{2p}+\|Y_t'\|_{2p}\leq C_p(1+|y|)$, we obtain $\CW_p(P_t^x(y,\cdot),\mu^x)\leq\|Y_t-Y_t'\|_p\leq C_p(1+|y|)e^{-t/(2p-1)}$. This proves \eqref{eq:Wbadmix}.

Let $x,x'\in\rr$. Since $|b(x,y)-b(x',y)|=|\tanh x-\tanh x'|\leq|x-x'|$ and the coefficients are Lipschitz in $y$, the Burkholder--Davis--Gundy (BDG) inequality and Gronwall's inequality yield $\EE\sup_{s\leq t}|Y_s^{x,0}-Y_s^{x',0}|^2\leq C_t|x-x'|^2$. Hence, for every $t>0$, \eqref{eq:Wbadmix} with $p=1$ yields $\CW_1(\mu^x,\mu^{x'})\leq \CW_1(\mu^x,P_t^x(0,\cdot))+\CW_1(P_t^x(0,\cdot),P_t^{x'}(0,\cdot))+\CW_1(P_t^{x'}(0,\cdot),\mu^{x'})\leq2C_1e^{-t}+C_t^{1/2}|x-x'|$. Choosing first $t$ large and then $x'$ close to $x$, we obtain $\CW_1(\mu^x,\mu^{x'})\to0$ as $x'\to x$. Thus, $x\mapsto\mu^x$ is weakly continuous.

\proofstep{Step 3. A lower bound for $\bar h$} For $x=0$, the solution starting at $0$ is $Y_t^{0,0}=0$, so $\dl_0$ is invariant, and $\mu^0=\dl_0$ by uniqueness. Thus, $\bar h(0)=h(0)=0$. Let $x>0$. The equations for $Y^{x,0}$ and $Y^{0,0}$ have the same diffusion coefficient, both coefficients are globally Lipschitz, and $b(x,y)=b(0,y)+\tanh x\geq b(0,y)$. By the comparison theorem for one-dimensional SDEs, $Y_t^{x,0}\geq Y_t^{0,0}=0$ almost surely for all $t\geq0$. Since $P_t^x(0,\cdot)$ converges weakly to $\mu^x$ by Step 2, and $[0,\infty)$ is closed, $\mu^x([0,\infty))\geq\limsup_{t\to\infty}\PP(Y_t^{x,0}\geq0)=1$. Let $\wdt Y$ be the solution of \eqref{eq:Wbad} with $\wdt Y_0$ distributed according to $\mu^x$ and independent of the Brownian motion. Then, $\wdt Y_t$ has law $\mu^x$, and since $\wdt Y_0\geq0$, Step 2 yields $\wdt Y_t\geq Y_t^{x,0}\geq0$. Since $h(y)=y^2/(1+y^2)$ is nondecreasing on $[0,\infty)$, we have $h(\wdt Y_t)\geq h(Y_t^{x,0})$, and hence
\beq{eq:Wbadmon}
\bar h(x)=\EE h(\wdt Y_t)\geq\EE h(Y_t^{x,0}),\qquad t\geq0,\quad x>0.
\eeq

\proofstep{Step 4. The first variation in $x$ at $x=0$} Since $Y_t^{0,0}=0$, the difference quotient is $\Dl_xY_t:=Y_t^{x,0}/x$ for $x\ne0$. Dividing \eqref{eq:Wbad} by $x$, we have $d\Dl_xY_t=(x^{-1}\tanh x-\Dl_xY_t)dt+\sqrt2x^{-1}\tanh(x\Dl_xY_t)dW_t$ with $\Dl_xY_0=0$. As $x\to0$, we have $x^{-1}\tanh x\to1$ and $x^{-1}\tanh(xz)\to z$. Let $\zeta$ be the solution of $d\zeta_t=(1-\zeta_t)dt+\sqrt2\zeta_tdW_t$ with $\zeta_0=0$. Since this equation is linear, $\sup_{t\leq T}\EE|\zeta_t|^q<\infty$ for all $q\geq1$ and $T>0$. Since $|\tanh u-u|\leq C|u|^3$ for $u\in\rr$, we have $|x^{-1}\tanh x-1|\leq Cx^2$. Moreover, $z\mapsto x^{-1}\tanh(xz)$ is $1$-Lipschitz, so $|x^{-1}\tanh(x\Dl_xY_t)-\zeta_t|\leq|\Dl_xY_t-\zeta_t|+|x^{-1}\tanh(x\zeta_t)-\zeta_t|\leq|\Dl_xY_t-\zeta_t|+Cx^2|\zeta_t|^3$. Applying the BDG inequality to the difference of the two equations, we obtain, for $0\leq t\leq T$,
\bed
\EE\sup_{s\leq t}|\Dl_xY_s-\zeta_s|^2\leq C_T\int_0^t\EE\sup_{r\leq s}|\Dl_xY_r-\zeta_r|^2ds+C_Tx^4\int_0^t(1+\EE|\zeta_s|^6)ds,
\eed
and Gronwall's inequality yields $\EE\sup_{s\leq T}|\Dl_xY_s-\zeta_s|^2\leq C_Tx^4$. Hence, $\EE|(\Dl_xY_t)^2-\zeta_t^2|\leq\|\Dl_xY_t-\zeta_t\|_2\|\Dl_xY_t+\zeta_t\|_2\to0$ as $x\to0$ for every $t\geq0$. The random variables $x^{-2}h(Y_t^{x,0})=(\Dl_xY_t)^2/(1+x^2(\Dl_xY_t)^2)$ converge to $\zeta_t^2$ in probability, and they are uniformly integrable, since they are dominated by $(\Dl_xY_t)^2$, which converges in $L^1$. Therefore,
\beq{eq:WbadU}
\lim_{x\to0}x^{-2}\EE h(Y_t^{x,0})=\EE\zeta_t^2.
\eeq
By It\^o's formula, $d\zeta_t^2=2\zeta_td\zeta_t+2\zeta_t^2dt=2\zeta_tdt+2\sqrt2\zeta_t^2dW_t$. Taking expectations, we obtain $\frac{d}{dt}\EE\zeta_t=1-\EE\zeta_t$ and $\frac{d}{dt}\EE\zeta_t^2=2\EE\zeta_t$, and hence $\EE\zeta_t=1-e^{-t}$ and $\EE\zeta_t^2=2(t-1+e^{-t})$.

\proofstep{Step 5. Conclusion} By \eqref{eq:Wbadmon} and \eqref{eq:WbadU}, we have $\liminf_{x\downarrow0}\bar h(x)/x^2\geq2(t-1+e^{-t})$ for every $t>0$. Letting $t\to\infty$, we obtain $\bar h(x)/x^2\to\infty$ as $x\downarrow0$. Since $b(-x,-y)=-b(x,y)$ and $\sg(-y)=-\sg(y)$, the process $-Y^{x,y}$ solves \eqref{eq:Wbad} with $(-x,-y)$ in place of $(x,y)$ and the same Brownian motion. Thus, the image of $\mu^x$ under $y\mapsto-y$ is invariant for \eqref{eq:Wbad} with $-x$ in place of $x$, and it equals $\mu^{-x}$ by uniqueness. As $h$ is even, $\bar h(-x)=\bar h(x)$, and \eqref{eq:Wbadlimit} follows. If $\bar h$ were twice differentiable at $0$, Taylor's formula with the Peano remainder would yield $(\bar h(x)+\bar h(-x)-2\bar h(0))/x^2\to\bar h''(0)$ as $x\to0$. Since this quotient equals $2\bar h(x)/x^2\to\infty$, the function $\bar h$ is not twice differentiable at $0$.

Finally, suppose that $u\in C^2(\rr^2)$ solves $\CL_0u=h-\bar h(x)$. At $y=0$, we have $\sg(0)=0$, $b(x,0)=\tanh x$ and $h(0)=0$, so the equation reads $\tanh x\,\partial_yu(x,0)=-\bar h(x)$. For $x\ne0$, we obtain $\partial_yu(x,0)=-\bar h(x)/\tanh x$, which is odd in $x$. By continuity and oddness, $\partial_yu(0,0)=0$. Since $u\in C^2$, we have $\partial_yu(x,0)=x\partial_{xy}^2u(0,0)+o(|x|)$ as $x\to0$. Since $\tanh x=x+O(x^3)$, we obtain $\bar h(x)=-\tanh x\,\partial_yu(x,0)=-x^2\partial_{xy}^2u(0,0)+o(x^2)$, which contradicts \eqref{eq:Wbadlimit}.\qed

\begin{rem}
In \eqref{eq:Wbadmix}, convergence to equilibrium holds for every $q\geq1$, but exponential contraction in $\CW_q$ holds only for $1\leq q<2$. For $Y=Y^{x,y}$, $Y'=Y^{x,y'}$ and $D_t$ as in Step 2 of the proof of \thmref{prop:wasserstein}, we have, for $q\geq 1$,
\bed
|Y_t-Y_t'|^q=|y-y'|^q\exp\Big(-qt+\frac{q(q-1)}2\int_0^tD_s^2ds\Big)\exp\Big(q\int_0^tD_s\,dW_s-\frac{q^2}2\int_0^tD_s^2ds\Big).
\eed
For $1\leq q<2$, since the last factor has expectation one by Novikov's condition and $D_s^2\leq2$, we have $\CW_q(P_t^x(y,\cdot),P_t^x(y',\cdot))\leq\|Y_t-Y_t'\|_q\leq e^{-(2-q)t}|y-y'|$. For $q\geq 2$, let $x=0$ and $y\ne0$. Then, $\wdt\Dl_t:=Y_t^{0,y}/y$ solves $d\wdt\Dl_t=-\wdt\Dl_tdt+\sqrt2y^{-1}\tanh(y\wdt\Dl_t)dW_t$ with $\wdt\Dl_0=1$. Let $\wdt\zeta$ be the solution of $d\wdt\zeta_t=-\wdt\zeta_tdt+\sqrt2\wdt\zeta_tdW_t$ with $\wdt\zeta_0=1$. The argument of Step 4 with $x$ replaced by $y$ yields $\EE\sup_{s\leq t}|\wdt\Dl_s-\wdt\zeta_s|^2\leq C_ty^4$. By It\^o's formula, $d\wdt\zeta_t^2=2\sqrt2\wdt\zeta_t^2dW_t$, so $\EE\wdt\zeta_t^2=1$. Since $P_t^0(0,\cdot)=\dl_0$, we have $\CW_2(P_t^0(y,\cdot),\dl_0)=\|Y_t^{0,y}\|_2=|y|\|\wdt\Dl_t\|_2$, and hence $\CW_2(P_t^0(y,\cdot),\dl_0)/|y|\to1$ as $y\to0$. Since $\CW_q\geq \CW_2$ for $q\geq2$, the bound $\CW_q(P_t^0(y,\cdot),P_t^0(0,\cdot))\leq Ce^{-\kappa t}|y|$ cannot hold for all $t\geq0$ and $y\in\rr$ with some $\kappa>0$. The first variation in $x$ satisfies $\EE\zeta_t^2\to\infty$ as $t\to\infty$ by Step 4. For $H=0$ and $F(x,y)=h(y)$, the averaged drift $\bar F_\Phi=\bar h$ fails to be twice differentiable at $0$.
\end{rem} 

\section{Controllable diffusions without synchronous contraction}\label{sec:harris}
Without \eqref{eq:contraction}, the derivatives of $Y_t^{x,y}$ may grow exponentially in $t$. We split the integral in \eqref{uh} into unit intervals so that only flow derivatives up to time one are needed. For a measurable function $\phi$ on $\rr^{d_2}$ of polynomial growth, let $T_x\phi:=P_1^x\phi-(P_1^x\phi)(0)$, and let $\wdt h^x:=\int_0^1P_s^xh^xds$. Since $P_t^x1=1$, induction yields $T_x^n\phi=P_n^x\phi-(P_n^x\phi)(0)$ for $n\geq1$. Under the exponential estimate \eqref{eq:gap} proved below, $\wdt u_h(x,y):=u_h(x,y)-u_h(x,0)$ satisfies
\beq{eq:resolvent}
\begin{split}
\wdt u_h^x&=-\int_0^\infty\big(P_t^xh^x-(P_t^xh^x)(0)\big)dt=-\sum_{n=0}^\infty T_x^n\big(\wdt h^x-\wdt h^x(0)\big),\\
\bar h(x)&=\wdt h^x(0)-(P_1^x\wdt u_h^x)(0).
\end{split}
\eeq
Indeed, by the semigroup property, $\int_n^{n+1}\big(P_t^xh^x-(P_t^xh^x)(0)\big)dt=T_x^n\big(\wdt h^x-\wdt h^x(0)\big)$ for $n\geq0$. Integrating $(I-T_x)\wdt u_h^x=-\wdt h^x+\wdt h^x(0)$ against $\mu^x$ yields the second identity, since $\mu^x(P_1^x\wdt u_h^x)=\mu^x(\wdt u_h^x)$ and $\mu^x(\wdt h^x)=\bar h(x)$.

Following Hairer and Mattingly \cite{HM11}, we combine a Lyapunov estimate with an overlap bound to prove exponential convergence (Steps 1--4). The change of measure in \eqref{eq:girsanov} yields both the overlap bound and the $C^2$ regularity of $P_1^x$ in operator norm (Step 5). Steps 6--8 use these estimates to differentiate $(I-T_x)^{-1}$ and recover $u_h$ and $\bar h$ from \eqref{eq:resolvent}.

Fix $R>0$ and $k>m_0$. Throughout this section, all constants are uniform over $|x|\leq R+1$, and $Q$ is the matrix in \eqref{eq:matchedlyap}. Let $\mathbb B_k$ denote the Banach space of Borel functions $\phi$ on $\rr^{d_2}$ with
\beq{eq:Bk}
\|\phi\|_{\mathbb B_k}:=\sup_{y\in\rr^{d_2}}\frac{|\phi(y)|}{(1+|y|)^k}<\infty,
\eeq
and let $\mathbb B_k^0:=\{\phi\in\mathbb B_k:\phi(0)=0\}$. The generator of \eqref{eq:kalman} is $\CL^x\phi(y)=(Ay+Bf(x,y))\cdot\nabla_y\phi(y)+\half BB^\top:\partial_y^2\phi(y)$.

\begin{proof}[Proof of \thmref{thm:harris}]
\proofstep{Step 1. A Lyapunov function} Since $\nabla_yV_2(y)=2Qy$ and $\partial_y^2V_2=2Q$, we have $\CL^xV_2(y)=2y^\top Q(Ay+Bf(x,y))+\Tr(QBB^\top)$. Let $\lambda:=\kappa_{R+1}/\Lambda_+$. Since $y^\top Qy\leq\Lambda_+|y|^2$, applying \eqref{eq:matchedlyap} with $R+1$ in place of $R$ yields
\bed
\CL^xV_2\leq-\kappa_{R+1}|y|^2+C_{R+1}+\Tr(QBB^\top)\leq-\lambda V_2+\lambda+C_{R+1}+\Tr(QBB^\top).
\eed
Since $V_k=V_2^{k/2}$, the chain rule yields $\CL^xV_k=\frac k2V_2^{k/2-1}\CL^xV_2+\frac{k(k-2)}8V_2^{k/2-2}|B^\top\nabla_yV_2|^2$.
We have $|B^\top\nabla_yV_2|^2=4|B^\top Qy|^2\leq CV_2$, and the second term is nonpositive when $k<2$. Thus, $\CL^xV_k\leq-\frac{k\lambda}2V_k+CV_2^{k/2-1}$. Since $V_2\geq1$, we have $V_2^{k/2-1}\leq1$ when $k\leq2$, while Young's inequality yields $CV_2^{k/2-1}\leq\frac{k\lambda}4V_k+C'$ when $k>2$. Hence, there is a constant $C_V>0$ such that $\CL^xV_k\leq-\kappa_0V_k+\kappa_0C_V$ with $\kappa_0:=k\lambda/4$. Since $f(x,\cdot)$ is globally Lipschitz uniformly in $|x|\leq R+1$, equation \eqref{eq:kalman} admits a unique global strong solution $Y^{x,y}$. Arguing as in Step 2 of the proof of \lemref{lem:mom-Y} with $V_k$ in place of $V_q$, we obtain the moment bounds \eqref{mom-unif} for every $q\geq2$ and
\beq{eq:VkPt}
P_t^xV_k\leq e^{-\kappa_0t}V_k+C_V,\qquad t\geq0.
\eeq
Moreover, since $\Lambda_-|y|^2\leq y^\top Qy\leq\Lambda_+|y|^2$, there is a constant $c_V\in(0,1]$ such that
\beq{eq:Vkcomp}
c_V(1+|y|)^k\leq V_k(y)\leq c_V^{-1}(1+|y|)^k,\qquad y\in\rr^{d_2}.
\eeq
By the Krylov--Bogoliubov theorem and \eqref{eq:VkPt}, equation \eqref{eq:kalman} has an invariant probability measure $\mu^x$ with $\mu^x(V_k)\leq C_V$.

\proofstep{Step 2. A control argument and a change of measure} Define the controllability Gramian $\Pi:=\int_0^1e^{A(1-s)}BB^\top e^{A^\top(1-s)}ds$.
This matrix is positive definite. Indeed, $y^\top\Pi y=\int_0^1|B^\top e^{A^\top(1-s)}y|^2ds$, so $y^\top\Pi y=0$ implies $y^\top e^{At}B=0$ for $0\leq t\leq1$. Differentiating $j$ times at $t=0$ yields $y^\top A^jB=0$ for all $j\geq0$, and $y=0$ follows since $[B,AB,\ldots,A^{d_2-1}B]$ has full row rank. For $v\in\rr^{d_2}$ and $0\leq s,t\leq1$, define
\beq{eq:control}
\psi_s^v:=-B^\top e^{A^\top(1-s)}\Pi^{-1}e^Av,\qquad \xi_t^v:=e^{At}v+\int_0^te^{A(t-s)}B\psi_s^vds.
\eeq
Then, $\xi^v$ solves $\dot\xi_t^v=A\xi_t^v+B\psi_t^v$ with $\xi_0^v=v$, and $\xi_1^v=e^Av-\Pi\Pi^{-1}e^Av=0$ by the definition of $\Pi$. Moreover, $\psi^v$ and $\xi^v$ are linear in $v$, and $\sup_{t\leq1}(|\xi_t^v|+|\psi_t^v|)\leq C|v|$.

Now fix $(x,y)$ with $|x|\leq R$, let $Y=Y^{x,y}$, and let $u\in\rr^{d_1}$ with $|u|\leq1$ and $v\in\rr^{d_2}$. The process $\wdh Y_t:=Y_t+\xi_t^v$ starts at $y+v$. Since $dY_t=(AY_t+Bf(x,Y_t))dt+BdW_t$, we have
\beq{eq:shifted}
d\wdh Y_t=\big(A\wdh Y_t+Bf(x+u,\wdh Y_t)\big)dt+B\big(dW_t+\zeta_t^{u,v}dt\big),\qquad \zeta_t^{u,v}:=\psi_t^v+f(x,Y_t)-f(x+u,Y_t+\xi_t^v).
\eeq
Since $\nabla f$ is bounded on $\{|x|\leq R+1\}\times\rr^{d_2}$, there is a constant $C_\zeta$ such that $|\zeta_t^{u,v}|\leq|\psi_t^v|+\|\nabla f\|_{\infty,R+1}(|u|+|\xi_t^v|)\leq C_\zeta(|u|+|v|)$ for $0\leq t\leq1$. Define
\beq{eq:density}
\CE_{u,v}:=\exp\Big(-\int_0^1\zeta_s^{u,v}\cdot dW_s-\half\int_0^1|\zeta_s^{u,v}|^2ds\Big).
\eeq
Since $\zeta^{u,v}$ is bounded, Novikov's condition yields $\EE \CE_{u,v}=1$. Let $d\QQ=\CE_{u,v}\,d\PP$. By Girsanov's theorem, $W_t^\QQ:=W_t+\int_0^t\zeta_s^{u,v}ds$ is a Brownian motion under $\QQ$. By \eqref{eq:shifted}, $\wdh Y$ solves \eqref{eq:kalman} with $x+u$ in place of $x$, initial value $y+v$ and Brownian motion $W^\QQ$. Pathwise uniqueness identifies its time-one law as $P_1^{x+u}(y+v,\cdot)$. Since $\xi_1^v=0$, we have $\wdh Y_1=Y_1$. Hence, for every $\phi\in\mathbb B_k$, we have
\beq{eq:girsanov}
P_1^{x+u}\phi(y+v)=\EE^\QQ\phi(\wdh Y_1)=\EE\big[\CE_{u,v}\phi(Y_1^{x,y})\big].
\eeq
In \eqref{eq:girsanov}, only the density $\CE_{u,v}$ depends on $(u,v)$, so no derivative of $\phi$ is needed.

\proofstep{Step 3. Overlap of the transition probabilities} We take $u=0$ in Step 2. We write
\bed
\CE_{0,v}^{-1}=\exp\Big(\int_0^1\zeta_s^{0,v}\cdot dW_s-\half\int_0^1|\zeta_s^{0,v}|^2ds\Big)\exp\Big(\int_0^1|\zeta_s^{0,v}|^2ds\Big).
\eed
The first factor has expectation one by Novikov's condition, and the second factor is bounded by $\exp(C_\zeta^2|v|^2)$. Thus, $\EE \CE_{0,v}^{-1}\leq\exp(C_\zeta^2|v|^2)$. For a Borel set $E\subset\rr^{d_2}$, the Cauchy--Schwarz inequality and \eqref{eq:girsanov} with $u=0$ and $\phi=\indi_E$ yield
\bed
P_1^x(y,E)^2=\Big(\EE\big[\CE_{0,v}^{1/2}\indi_{\{Y_1\in E\}}\CE_{0,v}^{-1/2}\big]\Big)^2\leq\EE\big[\CE_{0,v}\indi_{\{Y_1\in E\}}\big]\EE \CE_{0,v}^{-1}\leq P_1^x(y+v,E)\exp(C_\zeta^2|v|^2).
\eed
Let $N>0$. If $|y|,|y+v|\leq N$, then $|v|\leq2N$, and hence
\beq{eq:minor}
P_1^x(y+v,E)\geq\kappa_NP_1^x(y,E)^2,\qquad\kappa_N:=\exp(-4C_\zeta^2N^2).
\eeq
Now let $|y|,|y'|\leq N$ and $s:=P_1^x(y,E)$. By \eqref{eq:minor} with $v=y'-y$, we have
\bed
P_1^x(y,E^c)+P_1^x(y',E)\geq1-s+\kappa_Ns^2\geq\rho_N,\qquad\rho_N:=\kappa_N/4,
\eed
where we used $\kappa_N\leq1$, $1-s\geq1/2\geq\rho_N$ for $s\leq1/2$ and $\kappa_Ns^2\geq\rho_N$ for $s>1/2$. Since $P_1^x(y,E)-P_1^x(y',E)=1-P_1^x(y,E^c)-P_1^x(y',E)$, and the same bound holds with $y$ and $y'$ interchanged, we obtain
\beq{eq:overlap}
\sup_E\big|P_1^x(y,E)-P_1^x(y',E)\big|\leq1-\rho_N,\qquad |y|,|y'|\leq N.
\eeq
By the coupling characterization of the total variation distance, \eqref{eq:overlap} implies that there exists a coupling $(Y,Y')$ of $P_1^x(y,\cdot)$ and $P_1^x(y',\cdot)$ with $\PP(Y\ne Y')\leq1-\rho_N$.

\proofstep{Step 4. Exponential convergence in $\mathbb B_k$} Fix $N_0>4C_V/(1-e^{-\kappa_0})$, let $N:=(N_0/c_V)^{1/k}$, let $\rho_N$ be the constant of Step 3 for this $N$, and let $\dl:=\rho_N/(2C_V)$. Define
\bed
d_\dl(y,y'):=\indi_{\{y\ne y'\}}\big(2+\dl V_k(y)+\dl V_k(y')\big),\qquad[\phi]_\dl:=\sup_{y\ne y'}\frac{|\phi(y)-\phi(y')|}{d_\dl(y,y')}.
\eed
Let $y\ne y'$ and $S:=V_k(y)+V_k(y')$, so that $d_\dl(y,y')=2+\dl S$. For every coupling $(Y,Y')$ of $P_1^x(y,\cdot)$ and $P_1^x(y',\cdot)$, \eqref{eq:VkPt} with $t=1$ yields
\beq{eq:coupbound}
\EE d_\dl(Y,Y')\leq2\PP(Y\ne Y')+\dl\big(P_1^xV_k(y)+P_1^xV_k(y')\big)\leq2\PP(Y\ne Y')+\dl\big(e^{-\kappa_0}S+2C_V\big).
\eeq

If $S>N_0$, then $2C_V<\half(1-e^{-\kappa_0})S$ by the choice of $N_0$. Thus, \eqref{eq:coupbound} with $\PP(Y\ne Y')\leq1$ yields, for every coupling,
\bed
\EE d_\dl(Y,Y')\leq2+\dl\frac{1+e^{-\kappa_0}}2S=\frac{4+\dl(1+e^{-\kappa_0})S}{4+2\dl S}\,d_\dl(y,y')\leq\frac{4+\dl(1+e^{-\kappa_0})N_0}{4+2\dl N_0}\,d_\dl(y,y').
\eed
Here, the last inequality holds since the derivative of $S\mapsto(4+\dl(1+e^{-\kappa_0})S)/(4+2\dl S)$ equals $4\dl(e^{-\kappa_0}-1)/(4+2\dl S)^2<0$.

If $S\leq N_0$, then $V_k(y),V_k(y')\leq N_0$, and \eqref{eq:Vkcomp} yields $|y|,|y'|\leq N$. We choose the coupling of Step 3 with $\PP(Y\ne Y')\leq1-\rho_N$. Since $e^{-\kappa_0}S\leq S$ and $2\dl C_V=\rho_N$, \eqref{eq:coupbound} yields
\bed
\EE d_\dl(Y,Y')\leq2(1-\rho_N)+\dl S+\rho_N=\Big(1-\frac{\rho_N}{2+\dl S}\Big)d_\dl(y,y')\leq\Big(1-\frac{\rho_N}{2+\dl N_0}\Big)d_\dl(y,y').
\eed
In both cases, there exists a coupling $(Y,Y')$ of $P_1^x(y,\cdot)$ and $P_1^x(y',\cdot)$ with
\bed
\EE d_\dl(Y,Y')\leq e^{-\kappa}d_\dl(y,y'),\qquad e^{-\kappa}:=\max\Big\{\frac{4+\dl(1+e^{-\kappa_0})N_0}{4+2\dl N_0},\,1-\frac{\rho_N}{2+\dl N_0}\Big\}<1.
\eed
Consequently, for every $\phi$ with $[\phi]_\dl<\infty$, we have
\bed
|P_1^x\phi(y)-P_1^x\phi(y')|=\big|\EE[\phi(Y)-\phi(Y')]\big|\leq[\phi]_\dl\,\EE d_\dl(Y,Y')\leq e^{-\kappa}[\phi]_\dl\,d_\dl(y,y'),
\eed
that is, $[P_1^x\phi]_\dl\leq e^{-\kappa}[\phi]_\dl$. By the semigroup property, $[P_n^x\phi]_\dl\leq e^{-\kappa n}[\phi]_\dl$ for $n\in\mathbb N_0$.

Now let $\phi\in\mathbb B_k$. By \eqref{eq:Bk} and \eqref{eq:Vkcomp}, we have $|\phi(y)-\phi(y')|\leq\|\phi\|_{\mathbb B_k}((1+|y|)^k+(1+|y'|)^k)\leq C\|\phi\|_{\mathbb B_k}d_\dl(y,y')$, so that $[\phi]_\dl\leq C\|\phi\|_{\mathbb B_k}$. Since $\mu^x$ is invariant, we have $\mu^x(\phi)=\int P_n^x\phi(y')\mu^x(dy')$, and hence
\bed
\begin{split}
|P_n^x\phi(y)-\mu^x(\phi)|&\leq\int|P_n^x\phi(y)-P_n^x\phi(y')|\mu^x(dy')\leq e^{-\kappa n}[\phi]_\dl\big(2+\dl V_k(y)+\dl\mu^x(V_k)\big)\\
&\leq Ce^{-\kappa n}\|\phi\|_{\mathbb B_k}(1+|y|)^k.
\end{split}
\eed
For $t=n+s$ with $n\in\mathbb N_0$ and $0\leq s<1$, we have $P_t^x\phi-\mu^x(\phi)=P_n^x(P_s^x\phi)-\mu^x(P_s^x\phi)$, and \eqref{mom-unif} yields $\|P_s^x\phi\|_{\mathbb B_k}\leq C\|\phi\|_{\mathbb B_k}$. Hence,
\beq{eq:gap}
\|P_t^x\phi-\mu^x(\phi)\|_{\mathbb B_k}\leq Ce^{-\kappa t}\|\phi\|_{\mathbb B_k},\qquad t\geq0,\ \phi\in\mathbb B_k.
\eeq
For any invariant probability measure $\nu$ and bounded Borel $\phi$, we have $\nu(\phi)=\nu(P_t^x\phi)\to\mu^x(\phi)$ as $t\to\infty$ by \eqref{eq:gap}, $|P_t^x\phi|\leq\|\phi\|_\infty$ and dominated convergence. Thus, $\nu=\mu^x$. For each $k>0$, Step 1 provides an invariant probability measure with finite $k$th moment. By uniqueness, this measure is $\mu^x$ for every $k>0$.

\proofstep{Step 5. Derivatives of $P_1^x\phi$ in $x$ and $y$} We now take $|u|+|v|\leq1$ in Step 2. Here, $\partial_i$ and $\partial_{ij}$ act on $(u,v)$. By linearity of $\psi^v$ and $\xi^v$ in \eqref{eq:control}, $\partial_i(u,\xi_t^v)$ is bounded and independent of $(u,v)$. By the chain rule, we have
\bed
\begin{split}
\partial_i\zeta_t^{u,v}&=\partial_i\psi_t^v-\nabla f(x+u,Y_t+\xi_t^v)\big[\partial_i(u,\xi_t^v)\big],\\
\partial_{ij}\zeta_t^{u,v}&=-\nabla^2f(x+u,Y_t+\xi_t^v)\big[\partial_i(u,\xi_t^v),\partial_j(u,\xi_t^v)\big].
\end{split}
\eed
By \assmref{as:kalman}, $\nabla^2f$ is uniformly continuous on $\{|x|\leq R+1\}\times\rr^{d_2}$. Let $\omega_f$ denote its modulus of continuity there. Since $\nabla f$ and $\nabla^2f$ are bounded there, we have, for $|u|+|v|\leq1$ and $|u'|+|v'|\leq1$,
\beq{eq:zetader}
\begin{split}
&|\zeta_t^{u,v}|\leq C(|u|+|v|),\qquad|\partial_i\zeta_t^{u,v}|+|\partial_{ij}\zeta_t^{u,v}|\leq C,\\
&|\partial_i\zeta_t^{u',v'}-\partial_i\zeta_t^{u,v}|\leq C(|u'-u|+|v'-v|),\\
& |\partial_{ij}\zeta_t^{u',v'}-\partial_{ij}\zeta_t^{u,v}|\leq C\omega_f\big(C(|u'-u|+|v'-v|)\big),
\end{split}
\eeq
everywhere on $\Omega$, uniformly in $(x,y)$ and $t\in[0,1]$.

For $q\geq1$ and $\tau\ne0$, the BDG inequality yields
\bed
\EE\Big|\int_0^1\Big(\frac{\zeta_s^{(u,v)+\tau e_i}-\zeta_s^{u,v}}\tau-\partial_i\zeta_s^{u,v}\Big)\cdot dW_s\Big|^q\leq C_q\EE\Big(\int_0^1\Big|\frac{\zeta_s^{(u,v)+\tau e_i}-\zeta_s^{u,v}}\tau-\partial_i\zeta_s^{u,v}\Big|^2ds\Big)^{q/2},
\eed
which tends to zero as $\tau\to0$ by \eqref{eq:zetader} and dominated convergence. The same estimates apply to difference quotients of $\partial_i\zeta^{u,v}$ and increments of $\partial_{ij}\zeta^{u,v}$. Thus, $\log \CE_{u,v}$ in \eqref{eq:density} is twice continuously differentiable in $L^q(\Omega)$, with
\beq{eq:Nder}
\begin{split}
\partial_i\log \CE_{u,v}&=-\int_0^1\partial_i\zeta_s^{u,v}\cdot dW_s-\int_0^1\zeta_s^{u,v}\cdot\partial_i\zeta_s^{u,v}ds,\\
\partial_{ij}\log \CE_{u,v}&=-\int_0^1\partial_{ij}\zeta_s^{u,v}\cdot dW_s-\int_0^1\big(\partial_i\zeta_s^{u,v}\cdot\partial_j\zeta_s^{u,v}+\zeta_s^{u,v}\cdot\partial_{ij}\zeta_s^{u,v}\big)ds.
\end{split}
\eeq
Let $M_t:=\int_0^t\zeta_s^{u,v}\cdot dW_s$. Since $|\zeta^{u,v}|\leq C$, we have
\bed
\EE e^{\pm qM_1}\leq\EE\Big[\exp\Big(\pm qM_1-\frac{q^2}2\int_0^1|\zeta_s^{u,v}|^2ds\Big)\Big]e^{q^2C^2/2}=e^{q^2C^2/2}.
\eed Since $|\log \CE_{u,v}|\leq|M_1|+C^2/2$, \eqref{eq:zetader}, \eqref{eq:Nder} and the BDG inequality yield, for every $q\geq1$,
\bed
\EE\exp(q|\log \CE_{u,v}|)+\EE|\partial_i\log \CE_{u,v}|^q+\EE|\partial_{ij}\log \CE_{u,v}|^q\leq C_q,
\eed
uniformly in $(x,y)$ and $|u|+|v|\leq1$. By the chain rule and H\"older's inequality, $\CE_{u,v}=\exp(\log \CE_{u,v})$ is twice continuously differentiable in $L^q(\Omega)$, with
\bed
\partial_i\CE_{u,v}=\CE_{u,v}\partial_i\log \CE_{u,v},\qquad
\partial_{ij}\CE_{u,v}=\CE_{u,v}\big(\partial_i\log \CE_{u,v}\,\partial_j\log \CE_{u,v}+\partial_{ij}\log \CE_{u,v}\big).
\eed
Since $\zeta^{0,0}=0$ and $\CE_{0,0}=1$, we have
\bed
\begin{split}
\partial_i\CE_{0,0}&=-\int_0^1\partial_i\zeta_s^{0,0}\cdot dW_s,\\
\partial_{ij}\CE_{0,0}&=\Big(\int_0^1\partial_i\zeta_s^{0,0}\cdot dW_s\Big)\Big(\int_0^1\partial_j\zeta_s^{0,0}\cdot dW_s\Big)-\int_0^1\partial_{ij}\zeta_s^{0,0}\cdot dW_s-\int_0^1\partial_i\zeta_s^{0,0}\cdot\partial_j\zeta_s^{0,0}ds.
\end{split}
\eed
By \eqref{eq:zetader}, \eqref{eq:Nder} and H\"older's inequality, we have, for every $q\geq1$,
\beq{eq:Rcont}
\begin{split}
\|\partial_i\CE_{u,v}\|_q+\|\partial_{ij}\CE_{u,v}\|_q&\leq C_q,\\
\|\partial_{ij}\CE_{u,v}-\partial_{ij}\CE_{0,0}\|_q&\leq C_q\big(\omega_f(C(|u|+|v|))+|u|+|v|\big),
\end{split}
\eeq
uniformly in $(x,y)$.

Let $\phi\in\mathbb B_k$. By \eqref{mom-unif}, $\|\phi(Y_1^{x,y})\|_2\leq C\|\phi\|_{\mathbb B_k}(1+|y|)^k$. For $\tau\ne0$, let $(u',v'):=(u,v)+\tau e_i$. By \eqref{eq:girsanov} and H\"older's inequality, we have
\bed
\begin{split}
&\big|P_1^{x+u'}\phi(y+v')-P_1^{x+u}\phi(y+v)-\tau\EE[\partial_i\CE_{u,v}\phi(Y_1^{x,y})]\big|\\
&\; \leq\big\|\CE_{u',v'}-\CE_{u,v}-\tau\partial_i\CE_{u,v}\big\|_2\,\|\phi(Y_1^{x,y})\|_2=o(\tau)\qquad\text{as }\tau\to0,
\end{split}
\eed
and the same $L^2$ estimate for the difference quotient of $\partial_j\CE_{u,v}$ yields the second derivative. Hence, $(u,v)\mapsto P_1^{x+u}\phi(y+v)$ is $C^2$ for $|u|+|v|<1$, with
\bed
\partial_i\big(P_1^{x+u}\phi(y+v)\big)=\EE[\partial_i\CE_{u,v}\phi(Y_1^{x,y})],\qquad
\partial_{ij}\big(P_1^{x+u}\phi(y+v)\big)=\EE[\partial_{ij}\CE_{u,v}\phi(Y_1^{x,y})].
\eed
Since $(x,y)$ is arbitrary, $(x,y)\mapsto P_1^x\phi(y)$ belongs to $C^2$, and its derivatives at $(x,y)$ are given by the last display at $(u,v)=(0,0)$. By \eqref{eq:Rcont}, we have $|\nabla^j(P_1^x\phi)(y)|\leq C\|\phi\|_{\mathbb B_k}(1+|y|)^k$ for $j=0,1,2$.

For $v=0$ and $|u|\leq1$, Taylor's formula in $L^2(\Omega)$ yields
\bed
\CE_{u,0}-1-\sum_iu_i\partial_i\CE_{0,0}-\half\sum_{i,j}u_iu_j\partial_{ij}\CE_{0,0}=\sum_{i,j}u_iu_j\int_0^1(1-\tau)\big(\partial_{ij}\CE_{\tau u,0}-\partial_{ij}\CE_{0,0}\big)d\tau,
\eed
where $i,j$ run over the $u$-coordinates. By \eqref{eq:Rcont} with $q=2$, the $L^2(\Omega)$-norm of this difference is bounded by $C|u|^2(\omega_f(C|u|)+|u|)$. For $\partial_i\CE_{u,0}$ the first-order remainder is $\sum_j u_j\int_0^1(\partial_{ij}\CE_{\tau u,0}-\partial_{ij}\CE_{0,0})d\tau$. For $\partial_{ij}\CE_{u,0}$ we apply \eqref{eq:Rcont} directly. Multiplying by $\phi(Y_1^{x,y})$, taking expectations and dividing by $(1+|y|)^k$, we obtain, for $|u|\leq1$,
\begin{align*}
&\Big\|P_1^{x+u}\phi-P_1^x\phi-\sum_iu_i\partial_{x_i}P_1^x\phi-\half\sum_{i,j}u_iu_j\partial_{x_ix_j}P_1^x\phi\Big\|_{\mathbb B_k}\leq C\|\phi\|_{\mathbb B_k}|u|^2\big(\omega_f(C|u|)+|u|\big),\\
&\Big\|\partial_{x_i}P_1^{x+u}\phi-\partial_{x_i}P_1^x\phi-\sum_ju_j\partial_{x_ix_j}P_1^x\phi\Big\|_{\mathbb B_k}\leq C\|\phi\|_{\mathbb B_k}|u|\big(\omega_f(C|u|)+|u|\big),\\
&\big\|\partial_{x_ix_j}P_1^{x+u}\phi-\partial_{x_ix_j}P_1^x\phi\big\|_{\mathbb B_k}\leq C\|\phi\|_{\mathbb B_k}\big(\omega_f(C|u|)+|u|\big).
\end{align*}
Thus, $x\mapsto P_1^x$ is twice continuously differentiable in the operator norm on $\mathbb B_k$, and its derivatives are the operators $\phi\mapsto\partial_{x_i}P_1^x\phi$ and $\phi\mapsto\partial_{x_ix_j}P_1^x\phi$.

\proofstep{Step 6. The resolvent and the invariant measure} By the definition preceding \eqref{eq:resolvent}, $T_x$ maps $\mathbb B_k$ into $\mathbb B_k^0$. Since $|\psi(0)|\leq\|\psi\|_{\mathbb B_k}$ for every $\psi\in\mathbb B_k$, the formula for $T_x^n$ and \eqref{eq:gap} yield, for $\phi\in\mathbb B_k^0$,
\bed
\|T_x^n\phi\|_{\mathbb B_k}\leq\|P_n^x\phi-\mu^x(\phi)\|_{\mathbb B_k}+|(P_n^x\phi)(0)-\mu^x(\phi)|\leq2Ce^{-\kappa n}\|\phi\|_{\mathbb B_k}.
\eed
Consequently, $\CS_x:=\sum_{n\geq0}T_x^n$ converges in the operator norm on $\mathbb B_k^0$, $\|\CS_x\|\leq C$, and $\CS_x=(I-T_x)^{-1}$. Since $\phi\mapsto\phi(0)$ is a bounded linear functional on $\mathbb B_k$, Step 5 implies that $x\mapsto T_x$ is twice continuously differentiable in the operator norm on $\mathbb B_k^0$, with $\partial_iT_x\phi=\partial_{x_i}P_1^x\phi-(\partial_{x_i}P_1^x\phi)(0)$ and the analogous formula for $\partial_{ij}T_x$. We have the resolvent identity $\CS_{x+u}-\CS_x=\CS_{x+u}((I-T_x)-(I-T_{x+u}))\CS_x=\CS_{x+u}(T_{x+u}-T_x)\CS_x$.
Since $\|\CS_{x+u}\|\leq C$, this identity yields $\|\CS_{x+u}-\CS_x\|\leq C\|T_{x+u}-T_x\|\to0$ as $u\to0$. Inserting this back into the identity and using Step 5, we obtain that $x\mapsto\CS_x$ is twice continuously differentiable in the operator norm, with
\begin{align*}
\partial_i\CS_x&=\CS_x(\partial_i T_x)\CS_x,\\
\partial_{ij}\CS_x&=\CS_x(\partial_{ij} T_x)\CS_x+\CS_x(\partial_i T_x)\CS_x(\partial_jT_x)\CS_x+\CS_x(\partial_j T_x)\CS_x(\partial_iT_x)\CS_x.
\end{align*}
For $\phi\in\mathbb B_k$, let $\wdt\phi:=\CS_x(\phi-\phi(0))\in\mathbb B_k^0$. Then, $(I-T_x)\wdt\phi=\phi-\phi(0)$, that is, $\wdt\phi-P_1^x\wdt\phi+(P_1^x\wdt\phi)(0)=\phi-\phi(0)$. Since $\mu^x$ has finite moments of every order, we may integrate this identity against $\mu^x$. Using the invariance $\mu^x(P_1^x\wdt\phi)=\mu^x(\wdt\phi)$, we obtain
\beq{eq:muformula}
\mu^x(\phi)=\phi(0)+\big(P_1^x\CS_x(\phi-\phi(0))\big)(0).
\eeq
Since evaluation at $0$ is bounded and $P_1^x$ and $\CS_x$ are $C^2$ in operator norm, \eqref{eq:muformula} implies that $x\mapsto\mu^x$ is $C^2$ in the dual of $\mathbb B_k$.

\proofstep{Step 7. Regularity of $\wdt h$} We write $\wdt h(x,y):=\wdt h^x(y)$. Fix $(x,y)$ and let $Y=Y^{x,y}$. The process $Z_t:=Y_t-BW_t$ solves the ordinary differential equation $\dot Z_t=A(Z_t+BW_t)+Bf(x,Z_t+BW_t)$ with $Z_0=y$
for every $\omega\in\Omega$. Its right-hand side is continuous in $t$, and as a function of $(x,Z_t)$, it is $C^2$ with bounded first and second derivatives. By the differentiability of solutions of ordinary differential equations with respect to parameters and initial values, $(x,y)\mapsto Y_t^{x,y}=Z_t+BW_t$ is $C^2$ for every $\omega$, and for $1\leq i,j\leq d_1+d_2$, the derivatives solve
\bed
\begin{split}
\frac{d}{dt}\partial_i Y_t&=(A+B\partial_yf)\partial_i Y_t+B\partial_xf\,\partial_i x,\qquad\partial_i Y_0=\partial_i y,\\
\frac{d}{dt}\partial_{ij} Y_t&=(A+B\partial_yf)\partial_{ij} Y_t+B\nabla^2f\big[\partial_i(x,Y_t),\partial_j(x,Y_t)\big],\qquad\partial_{ij} Y_0=0,
\end{split}
\eed
where $f$ and its derivatives are evaluated at $(x,Y_t)$. This is \eqref{eq:var} with $b(x,y)=Ay+Bf(x,y)$ and the constant diffusion coefficient $B$. Since the coefficients are bounded, Gronwall's inequality yields $\sup_{t\leq1}(|\partial_i Y_t|+|\partial_{ij} Y_t|)\leq C$ everywhere on $\Omega$. Since $P_s^xh^x(y)=\EE h(x,Y_s^{x,y})$, the chain rule and dominated convergence yield \eqref{eq:chain} for $0\leq s\leq1$. By $|\nabla^jh(x,y)|\leq C(1+|y|)^{m_0}$ and \eqref{mom-unif}, we obtain $|\nabla^j(P_s^xh^x)(y)|\leq C(1+|y|)^{m_0}$ for $j=0,1,2$ and $0\leq s\leq1$,
and these derivatives are continuous in $(x,y)$ by dominated convergence. Integrating in $s\in[0,1]$, we conclude that $\wdt h\in C^2(\rr^{d_1+d_2})$ with $|\nabla^j\wdt h(x,y)|\leq C(1+|y|)^{m_0}$ for $j\leq2$.

Let $g$ be a continuous function on $\rr^{d_1}\times\rr^{d_2}$ with $|g(x,y)|\leq C(1+|y|)^{m_0}$ for $|x|\leq R+1$. For $N>0$ and $|x|,|x'|\leq R+1$, we have $\|g(x',\cdot)-g(x,\cdot)\|_{\mathbb B_k}\leq\sup_{|y|\leq N}|g(x',y)-g(x,y)|+2C(1+N)^{m_0-k}$.
For fixed $N$, the first term tends to zero as $x'\to x$ by uniform continuity on compact sets. The second tends to zero as $N\to\infty$ since $k>m_0$. Thus, $x\mapsto g(x,\cdot)$ is continuous in $\mathbb B_k$ for $g=\wdt h,\partial_{x_i}\wdt h,\partial_{x_ix_j}\wdt h$. By Taylor's formula in $x$, we have
\bed
\wdt h^{x+u}-\wdt h^x-\sum_iu_i\partial_{x_i}\wdt h^x=\sum_iu_i\int_0^1\big(\partial_{x_i}\wdt h^{x+\tau u}-\partial_{x_i}\wdt h^x\big)d\tau,
\eed
whose $\mathbb B_k$-norm is bounded by $|u|\sup_{\tau\in[0,1]}\sum_i\|\partial_{x_i}\wdt h^{x+\tau u}-\partial_{x_i}\wdt h^x\|_{\mathbb B_k}=o(|u|)$ as $u\to0$. The same argument applies to $\partial_{x_i}\wdt h^x$. Hence, $x\mapsto\wdt h^x$ is $C^2$ as a map into $\mathbb B_k$, with derivatives $\partial_{x_i}\wdt h^x$ and $\partial_{x_ix_j}\wdt h^x$.

\proofstep{Step 8. Regularity of $u_h$ and $\bar h$} By \eqref{eq:gap} with $\phi=h^x\in\mathbb B_k$, the integral in \eqref{uh} converges in $\mathbb B_k$. By \eqref{eq:resolvent} and Step 6, we have $\wdt u_h^x=-\CS_x(\wdt h^x-\wdt h^x(0))$. By Steps 6 and 7, $x\mapsto\wdt u_h^x$ is $C^2$ as a map into $\mathbb B_k^0$. Moreover, $(I-T_x)\wdt u_h^x=-(\wdt h^x-\wdt h^x(0))$, that is,
\beq{eq:utilde}
\wdt u_h(x,y)=P_1^x\wdt u_h^x(y)-(P_1^x\wdt u_h^x)(0)-\wdt h(x,y)+\wdt h(x,0).
\eeq
By Step 7, $\wdt h$ is jointly $C^2$ in $(x,y)$. For the first term, \eqref{eq:girsanov} with $\phi=\wdt u_h^{x+u}$ yields $P_1^{x+u}\wdt u_h^{x+u}(y+v)=\EE[\CE_{u,v}\wdt u_h^{x+u}(Y_1^{x,y})]$. Both factors depend on $u$, so the product rule yields
\bed
\partial_i\big(P_1^{x+u}\wdt u_h^{x+u}(y+v)\big)=\EE\big[\partial_i\CE_{u,v}\,\wdt u_h^{x+u}(Y_1^{x,y})\big]+\EE\big[\CE_{u,v}\,(\partial_{x_i}\wdt u_h^{x+u})(Y_1^{x,y})\big]
\eed
when $i$ refers to a coordinate of $u$, where $\partial_{x_i}\wdt u_h^{x+u}\in\mathbb B_k$ is the derivative of $x\mapsto\wdt u_h^x$ at $x+u$. Each term is bounded by $\|G\|_2\,C\|\psi\|_{\mathbb B_k}(1+|y|)^k$ with $G\in\{\CE_{u,v},\partial_i\CE_{u,v}\}$ and $\psi\in\{\wdt u_h^{x+u},\partial_{x_i}\wdt u_h^{x+u}\}$, and the second derivatives are treated in the same way. By \eqref{eq:Rcont} and the continuity of the derivatives of $x\mapsto\wdt u_h^x$ in $\mathbb B_k$, we conclude that $(x,y)\mapsto P_1^x\wdt u_h^x(y)$ belongs to $C^2$ with $|\nabla^j(P_1^x\wdt u_h^x)(y)|\leq C(1+|y|)^k$ for $j\leq2$. By \eqref{eq:utilde}, $\wdt u_h$ is jointly $C^2$ in $(x,y)$ and satisfies $|\nabla^j\wdt u_h(x,y)|\leq C(1+|y|)^k$ for $j\leq2$.

By the second identity in \eqref{eq:resolvent}, $\bar h(x)=\wdt h^x(0)-(P_1^x\wdt u_h^x)(0)$, so $\bar h\in C^2$. Since $u_h=\wdt u_h+u_h(x,0)$ and $\mu^x(u_h^x)=0$, we have $u_h(x,0)=-\mu^x(\wdt u_h^x)$, that is, $u_h(x,y)=\wdt u_h(x,y)-\mu^x(\wdt u_h^x)$.
By Step 6 and the $\mathbb B_k$-regularity of $\wdt u_h^x$ proved above, both factors in the dual pairing $\mu^x(\wdt u_h^x)$ are $C^2$ in $x$. The product rule yields $u_h\in C^2(\rr^{d_1+d_2})$ and \eqref{eq:harrisbound}.

Since the integral in \eqref{uh} converges in $\mathbb B_k$, the semigroup property yields \eqref{eq:poissonidentity}, as in Step 2 of the proof of \thmref{thm:Poisson}. Since $|\nabla^ju_h|\leq C(1+|y|)^k$ for $j\leq2$ and the drift of \eqref{eq:kalman} grows at most linearly in $y$, we have $|\CL_0u_h|\leq C(1+|y|)^{k+1}$ and $|\partial_yu_h\,B|\leq C(1+|y|)^k$. Applying It\^o's formula to $u_h(x,Y_t^{x,y})$ up to $\tau_N:=\inf\{t\geq0:|Y_t^{x,y}|\geq N\}$ and letting $N\to\infty$ by dominated convergence (the linear growth of the drift and Gronwall's inequality imply $\EE\sup_{s\leq t}(1+|Y_s^{x,y}|)^{k+1}<\infty$),  we obtain $P_t^xu_h^x(y)-u_h(x,y)=\int_0^tP_s^x(\CL^xu_h^x)(y)ds$. Comparing with \eqref{eq:poissonidentity}, dividing by $t$ and letting $t\downarrow0$, we obtain $\CL^xu_h^x=h^x-\bar h(x)$ pointwise. 

Finally, let $u$ be another classical solution to \eqref{Poi} with $\mu^x(u^x)=0$ and $|u(x,y)|\leq C(1+|y|)^{k'}$ for some $k'>0$. As in Step 3 of the proof of \thmref{thm:Poisson}, It\^o's formula yields $P_t^x(u^x-u_h^x)=u^x-u_h^x$. Since Steps 1--4 hold for every exponent in place of $k$, \eqref{eq:gap} holds in $\mathbb B_{\max\{k,k'\}}$. Thus, $P_t^x(u^x-u_h^x)(y)\to\mu^x(u^x-u_h^x)=0$ as $t\to\infty$, and $u=u_h$.
\end{proof} 

\section{Diffusion approximation}\label{sec:diffusion}
\subsection{The two classes of frozen equations}\label{sec:general}
In Sections \ref{sec:diffusion} and \ref{sec:clt}, we treat the following two cases in a unified framework:
\begin{itemize}
\item[(I)] Assumptions \ref{as:dini} and \ref{ass:slow} hold.
\item[(II)] The frozen equation is \eqref{eq:kalman} under \assmref{as:kalman}. The coefficients $F,H,G,c$ are locally Lipschitz and satisfy \eqref{eq:slowgrowth} for some $m\geq1$, and the solution of \eqref{fast-slow} does not explode for all sufficiently small $\e$. Moreover, $\mu^x(H^x)=0$ for every $x$, and $H\in C^2$ satisfies $|\nabla^jH(x,y)|\leq C_R(1+|y|)^{m_0}$ for $j=0,1,2$ and some $0\leq m_0<m-1$. In this case, we set $\theta:=0$ and fix $p>4m$, so that \eqref{eq:moment} holds.
\end{itemize}
For the diffusion approximation, both cases reduce to the following properties of the frozen equation.
\begin{lem}\label{lem:P12}
Suppose that (I) or (II) holds.
\begin{itemize}
\item[(i)] The coefficients $b,\sg_1,\sg_2$ are locally Lipschitz. For every $x$, equation \eqref{frozen} admits a unique global strong solution for every $y$ and a unique invariant probability measure $\mu^x$, and the map $x\mapsto\mu^x$ is weakly continuous. Let $Q$ be the matrix in \eqref{eq:contraction} in case (I) and the matrix in \eqref{eq:matchedlyap} in case (II). For every $R>0$, we have
\beq{eq:lyap}
\begin{alignedat}{2}
\CL^xV_p(y)&\leq-\kappa_R V_p(y)+C_R, &\qquad |\sg^\top(x,y)\nabla_y V_p(y)|&\leq C_R V_p(y),\\
|\sg(x,y)|&\leq C_R (1+|y|), & \sup_{|x|\leq R}\mu^x((1+|y|)^p)&<\infty,
\end{alignedat}
\eeq
for all $|x|\leq R$ and $y\in\rr^{d_2}$, where $\kappa_R>0$.
\item[(ii)] The function $\Phi:=-u_H$ belongs to $C^2$, solves $\CL_0\Phi=-H$, and satisfies \eqref{Phi-est} with exponents $m$ and $\theta$.
\end{itemize}
In case (I), if $b(x,0)$ and $\sg(x,0)$ are bounded and the constants $C_R$ in \eqref{eq:coefgrowth} are independent of $R$, then the constants in \eqref{eq:lyap} are also independent of $R$.
\end{lem}
\begin{proof}
In case (I), existence, uniqueness and weak continuity follow from \lemref{lem:mom-Y} and \corollaryref{cor:x-lip}. For \eqref{eq:lyap}, we use \eqref{Lyap} with $q=p$, \eqref{mom-mu} and $\|\sg(x,y)\|\leq K_R^*+\mu_0|y|$. Since $\nabla_yV_p(y)=p(1+y^\top Qy)^{p/2-1}Qy$ and $Q$ is positive definite, we have $|\sg^\top\nabla_yV_p|\leq p|Q|(K_R^*+\mu_0|y|)|y|(1+y^\top Qy)^{p/2-1}\leq C_RV_p$. The constants in \eqref{Lyap} and \eqref{mom-mu} depend on $R$ only through $K_R^*$ and the constants $C_R$ in \eqref{eq:coefgrowth}. By \eqref{eq:moment}, we have $p>4m+4\theta\geq m+2\theta+2\theta_*$. Since $\mu^x(H^x)=0$, \thmref{thm:Poisson} implies (ii).

In case (II), Step 1 of the proof of \thmref{thm:harris} with $k=p$ yields the global strong solution, the first estimate in \eqref{eq:lyap} and $\mu^x(V_p)\leq C_V$. Steps 4 and 6 establish uniqueness of $\mu^x$ and weak continuity of $x\mapsto\mu^x$, respectively. Since $\sg=B$ is constant, we have $|B^\top\nabla_yV_p(y)|\leq p|B||Q||y|(1+y^\top Qy)^{p/2-1}\leq CV_p(y)$. By \thmref{thm:harris} with $k=m-1>m_0$, $u_H$ satisfies \eqref{Phi-est} with $\theta=0$ and exponent $m$. Since $\mu^x(H^x)=0$, the function $\Phi=-u_H$ solves $\CL_0\Phi=-H$.
\end{proof}
\begin{prop}\label{prop:convgen}
In case (II), suppose that $\al_\e/\ga_\e\to\ell_1$ and $\al_\e^2/(\beta_\e\ga_\e)\to\ell_2$ as $\e\to0$, and assume that the martingale problem for $\bar{\CL}$ is well-posed. Then, the conclusions of \thmref{thm:conv} hold.
\end{prop}
In both cases, we first take the constants in \eqref{eq:lyap}, \eqref{eq:slowgrowth} and \eqref{Phi-est} independent of $R$. We remove this restriction by localization. In this section and \secref{sec:clt}, $\sup_\e$ denotes the supremum over $0<\e\leq\e_0$ for sufficiently small $\e_0>0$. For a truncated system, $\e_0$ may depend on the truncation radius.

\subsection{Moment estimates and the fast occupation measures}
\begin{lem}\label{lem:apriori}
Suppose that the constants in \eqref{eq:lyap} and \eqref{eq:slowgrowth} do not depend on $R$ and that $\al_\e^2/\beta_\e\to0$ as $\e\to0$. Then, for all sufficiently small $\e$, the solution of \eqref{fast-slow} is global, and for every $T>0$,
\beq{eq:prelimitmom}
\sup_{t\leq T}\EE (1+|Y_t^\e|)^p\leq C_T,
\qquad \EE\sup_{t\leq T}(1+|Y_t^\e|)^q\leq C_T\al_\e^{-2q/p},\quad 0<q\leq p.
\eeq
\end{lem}
\begin{proof}
Since $V_p$ depends only on $y$, \eqref{CL-e} yields $\CL^\e V_p=\al_\e^{-2}\CL^xV_p+\beta_\e^{-1}\CL_cV_p$ with $\CL_cV_p=c\cdot\nabla_yV_p$. By \eqref{eq:slowgrowth}, we have $|\CL_cV_p|\leq C(1+|y|)p|Q||y|(1+y^\top Qy)^{p/2-1}\leq C_0V_p$. Let $\kappa>0$ and $C$ be the constants in \eqref{eq:lyap}. Since $\al_\e^2/\beta_\e\to0$, we have $C_0\al_\e^2/\beta_\e\leq\kappa/2$ for sufficiently small $\e$, and hence $\CL^\e V_p\leq\al_\e^{-2}(-\kappa V_p+C+C_0\al_\e^2\beta_\e^{-1}V_p)\leq\al_\e^{-2}(-\kappa V_p/2+C)$. Define $\tau_N:=\inf\{t\geq0:|Y_t^\e|\geq N\}$ and $\tau_R^\e:=\inf\{t\geq0:|X_t^\e|\geq R\}$, so that the local solution of \eqref{fast-slow} is defined up to $\lim_{N,R\to\infty}\tau_N\wedge\tau_R^\e$. By It\^o's formula and $\CL^\e V_p\leq C\al_\e^{-2}$, we obtain
\bed
\EE V_p(Y_{T\wedge\tau_N\wedge\tau_R^\e}^\e)\leq V_p(y_0)+CT\al_\e^{-2}.
\eed
Since $V_p(y)\geq C^{-1}N^p$ whenever $|y|=N$, it follows that $\PP(\tau_N\leq T\wedge\tau_R^\e)\leq C_{T,\e}N^{-p}$. For $t\leq\tau_N$, \eqref{eq:slowgrowth} implies $|F|+\ga_\e^{-1}|H|+|G|\leq C(1+N)^m(1+\ga_\e^{-1})$ evaluated at $(X_t^\e,Y_t^\e)$. Thus, by the BDG inequality,
\bed
\EE\sup_{t\leq T\wedge\tau_N\wedge\tau_R^\e}|X_t^\e-x_0|^2\leq C_{N,T,\e},
\eed
which yields $\PP(\tau_R^\e\leq T\wedge\tau_N)\leq C_{N,T,\e}(R-|x_0|)^{-2}$ for $R>|x_0|$. Thus, we have
\bed
\PP(\tau_N\wedge\tau_R^\e\leq T)\leq C_{T,\e}N^{-p}+C_{N,T,\e}(R-|x_0|)^{-2}.
\eed
Letting $R\to\infty$ and then $N\to\infty$ shows that the solution is global. Let $\lambda_\e:=\kappa/(2\al_\e^2)$. By It\^o's formula, $e^{\lambda_\e t}V_p(Y_t^\e)-V_p(y_0)-\int_0^te^{\lambda_\e s}(\lambda_\e V_p+\CL^\e V_p)(X_s^\e,Y_s^\e)ds$ is a local martingale, and $\lambda_\e V_p+\CL^\e V_p\leq C\al_\e^{-2}$. Stopping at $\tau_N$, taking expectations and letting $N\to\infty$ by Fatou's lemma, we obtain $e^{\lambda_\e t}\EE V_p(Y_t^\e)\leq V_p(y_0)+C\al_\e^{-2}\int_0^te^{\lambda_\e s}ds\leq V_p(y_0)+(2C/\kappa)e^{\lambda_\e t}$. Thus,  $\EE V_p(Y_t^\e)\leq e^{-\kappa t/(2\al_\e^2)}V_p(y_0)+2C/\kappa$, which gives the first bound in \eqref{eq:prelimitmom}.

For the second bound, let $t_j=(j\al_\e^2)\wedge T$. For $t_j\leq t\leq t_{j+1}$, It\^o's formula, $\CL^\e V_p\leq C\al_\e^{-2}$ and $t-t_j\leq\al_\e^2$ yield
\bed
V_p(Y_t^\e)\leq V_p(Y_{t_j}^\e)+C+\al_\e^{-1}\int_{t_j}^t\partial_yV_p(Y_s^\e)\sg(X_s^\e,Y_s^\e)dW_s.
\eed
Since $|\partial_yV_p\,\sg|\leq CV_p$, the BDG and Young inequalities yield
\begin{align*}
&\EE\sup_{t_j\leq t\leq t_{j+1}}\Big|\al_\e^{-1}\int_{t_j}^t\partial_yV_p(Y_s^\e)\sg(X_s^\e,Y_s^\e)dW_s\Big|\leq C\EE\Big(\al_\e^{-2}\int_{t_j}^{t_{j+1}}V_p(Y_s^\e)^2ds\Big)^{1/2}\\
& \leq \half\EE\sup_{t_j\leq t\leq t_{j+1}}V_p(Y_t^\e)+C\al_\e^{-2}\int_{t_j}^{t_{j+1}}\EE V_p(Y_s^\e)ds.
\end{align*}
Here, the second inequality follows from Young's inequality $Cab\leq\half a^2+\frac{C^2}2b^2$ and
\bed
\Big(\al_\e^{-2}\int_{t_j}^{t_{j+1}}V_p(Y_s^\e)^2ds\Big)^{1/2}\leq\Big(\sup_{t_j\leq t\leq t_{j+1}}V_p(Y_t^\e)\Big)^{1/2}\Big(\al_\e^{-2}\int_{t_j}^{t_{j+1}}V_p(Y_s^\e)ds\Big)^{1/2}.
\eed 
Let $\tau_{N,j}:=\inf\{t\geq t_j:|Y_t^\e|\geq N\}$. By the first bound in \eqref{eq:prelimitmom} at $t_j$, we have 
\bea\ad
\EE\sup_{t_j\leq t\leq t_{j+1}}V_p(Y_{t\wedge\tau_{N,j}}^\e)<\infty.
\eea 
In the stopped It\^o estimate, we take the expected supremum and absorb half of this quantity. Since $t_{j+1}-t_j\leq\al_\e^2$, we obtain
\bed
\half\EE\sup_{t_j\leq t\leq t_{j+1}}V_p(Y_{t\wedge\tau_{N,j}}^\e)\leq\EE V_p(Y_{t_j}^\e)+C+C\al_\e^{-2}\int_{t_j}^{t_{j+1}}\EE V_p(Y_s^\e)ds\leq C_T.
\eed
By Fatou's lemma as $N\to\infty$, we have $\EE\sup_{t_j\leq t\leq t_{j+1}}V_p(Y_t^\e)\leq C_T$. Summing over at most $T\al_\e^{-2}+1$ intervals with $t_j<T$, we obtain $\EE\sup_{t\leq T}V_p(Y_t^\e)\leq C_T(1+\al_\e^{-2})$. Since $C^{-1}(1+|y|)^p\leq V_p(y)\leq C(1+|y|)^p$, Jensen's inequality yields $\EE\sup_{t\leq T}(1+|Y_t^\e|)^q\leq(\EE\sup_{t\leq T}(1+|Y_t^\e|)^p)^{q/p}\leq C_T(1+\al_\e^{-2})^{q/p}\leq C_T\al_\e^{-2q/p}$ for $\al_\e\leq1$.
\end{proof}

\begin{lem}\label{lem:invariance}
In both cases (I) and (II), let $x\in\rr^{d_1}$, and let $\nu$ be a probability measure on $\rr^{d_2}$ such that $\int\CL^x\phi\,d\nu=0$ for every $\phi\in C_c^\infty(\rr^{d_2})$. Then, $\nu=\mu^x$.
\end{lem}
\begin{proof}
We apply Echeverr\'ia's invariance criterion \cite[p.~2]{Ech82} on the domain $\CD=C_c^2(\rr^{d_2})+\rr$. Let $g\in C_c^2$ and choose $g_j\in C_c^\infty$ supported in a common ball $\{|y|\leq N_0\}$ such that $\|g_j-g\|_{C^2}\to0$ as $j\to\infty$. Since $b(x,\cdot)$ and $a(x,\cdot)$ are locally bounded, $\|\CL^xg_j-\CL^xg\|_\infty\leq C_{x,N_0}\|g_j-g\|_{C^2}\to0$. Together with $\CL^x1=0$, this yields $\int\CL^xg\,d\nu=0$ for all $g\in\CD$. Moreover, $\CD$ is dense in the space of continuous functions having a finite limit at infinity, and $\CL^xg$ is continuous with compact support for every $g\in\CD$. For $g_1,\ldots,g_n\in\CD$ and a convex $\psi\in C^2(\rr^n)$, we have $\psi(g_1,\ldots,g_n)\in\CD$ since it is constant outside a compact set. By the chain rule,
\bea\!\!\!
\ad\CL^x\psi(g_1,\ldots,g_n)-\sum_{i=1}^n\partial_i\psi(g_1,\ldots,g_n)\CL^xg_i\!=\!\half\sum_{i,j=1}^n\partial_{ij}\psi(g_1,\ldots,g_n)(\partial_y g_i)a(\partial_y g_j)^\top\geq0.
\eea
Furthermore, at any minimum point of $g\in\CD$, we have $\partial_yg=0$ and $\partial_y^2g\geq0$, so $\CL^xg\geq0$.

Echeverr\'ia's criterion requires well-posedness on right-continuous paths. Let $\wdt Y$ be a right-continuous solution to the martingale problem for $(\CL^x,\CD)$ starting from a deterministic point. Let $g\in C_c^2$, $s\geq0$ and $c:=g(\wdt Y_s)$. For $j=2,4$, the function $(g-c)^j$ is a polynomial in $g$ with bounded $\CF_s$-measurable coefficients, and we have $\CL^x(g-c)^2=2(g-c)\CL^xg+|\sg^\top\nabla_yg|^2$ and $\CL^x(g-c)^4=4(g-c)^3\CL^xg+6(g-c)^2|\sg^\top\nabla_yg|^2$. Since $g^i\in\CD$ for $i\leq4$, the martingale property yields, for $t\geq s$,
\begin{align*}
\EE(g(\wdt Y_t)-g(\wdt Y_s))^2
&=\EE\int_s^t\big[2(g(\wdt Y_r)-g(\wdt Y_s))\CL^xg(\wdt Y_r)+|\sg^\top\nabla_y g(\wdt Y_r)|^2\big]dr
\leq C_g(t-s),\\
\EE(g(\wdt Y_t)-g(\wdt Y_s))^4
&=\EE\int_s^t\big[4(g(\wdt Y_r)-g(\wdt Y_s))^3 \CL^xg(\wdt Y_r)\\
&\qquad+6(g(\wdt Y_r)-g(\wdt Y_s))^2|\sg^\top\nabla_y g(\wdt Y_r)|^2\big]dr
\leq C_g(t-s)^2,
\end{align*}
where $\CL^xg$ and $\sg^\top\nabla_yg$ are bounded because $g$ is compactly supported and the coefficients are locally bounded. In the second estimate, we used $|g(\wdt Y_r)-c|^3\leq2\|g\|_\infty(g(\wdt Y_r)-c)^2$, so the integrand has expectation at most $C_g\EE(g(\wdt Y_r)-c)^2\leq C_g(r-s)$ by the first estimate. By Kolmogorov's continuity theorem, $g(\wdt Y)$ has a continuous modification. The two agree almost surely at all rational times, hence everywhere by right continuity. For each integer $N\geq1$, let $\chi_N\in C_c^\infty$ equal one on $\{|y|\leq N\}$, and take $g=\chi_N$ and $g(y)=y_j\chi_N(y)$ for $1\leq j\leq d_2$. Almost surely, all these processes are continuous. For any $t\geq0$, choosing $N>|\wdt Y_t|$ ensures that $\chi_N(\wdt Y_r)$ is bounded away from zero for $r$ near $t$, whence
\bed
(\wdt Y_r)_j=\frac{(\wdt Y_r)_j\chi_N(\wdt Y_r)}{\chi_N(\wdt Y_r)}\to(\wdt Y_t)_j\quad\text{as }r\to t.
\eed
Thus, $\wdt Y$ has continuous sample paths. On this space, the martingale problem is equivalent to the weak formulation of the frozen SDE by \cite[Theorem 1.1]{Kur11}. Local Lipschitz continuity gives pathwise uniqueness up to exit times from balls, and \lemref{lem:P12} guarantees a global strong solution. Uniqueness in law therefore follows from \cite{YW71}. Conversely, the strong solution solves the martingale problem for $(\CL^x,\CD)$ by It\^o's formula. By Echeverr\'ia's criterion, $\nu$ is invariant, so $\nu=\mu^x$ by \lemref{lem:P12}.
\end{proof}

To identify the limiting covariance, we need to average products of derivatives of $\Phi$ without differentiating them.
\begin{lem}\label{lem:occupation}
Under the hypotheses of \lemref{lem:apriori}, let $\xi^\e$ be a continuous process taking values in a Euclidean space such that $(X^\e,\xi^\e)$ is tight in the space of continuous paths on $[0,T]$. Let $h(\xi,x,y)$ be continuous with $|h(\xi,x,y)|\leq C(1+|y|)^q$ for all $\xi,x,y$ and some $0\leq q<p$, and set $\bar h(\xi,x)=\mu^x(h(\xi,x,\cdot))$. Then, as $\e\to0$,
\beq{eq:averaging}
\EE\sup_{t\leq T}\Big|\int_0^t\big(h(\xi_s^\e,X_s^\e,Y_s^\e)-\bar h(\xi_s^\e,X_s^\e)\big)ds\Big|\to0.
\eeq
\end{lem}
\begin{proof}
By \eqref{eq:lyap}, we have $|\bar h(\xi,x)|\leq C\sup_x\mu^x((1+|y|)^q)<\infty$. For $R>0$, let $\psi_R\in C_c(\rr^{d_2})$ satisfy $0\leq\psi_R\leq1$ and $\psi_R=1$ on $\{|y|\leq R\}$, and let $h_R(\xi,x,y):=h(\xi,x,y)\psi_R(y)$. By \eqref{eq:lyap}, we have $|\mu^x(h(\xi,x,\cdot)-h_R(\xi,x,\cdot))|\leq C\int_{|y|>R}(1+|y|)^q\mu^x(dy)\leq C(1+R)^{q-p}$ for all $(\xi,x)$. If $(\xi_n,x_n)\to(\xi,x)$, then
\bea
\ad|\mu^{x_n}(h_R(\xi_n,x_n,\cdot))-\mu^x(h_R(\xi,x,\cdot))|
\\ 
\aad \leq\sup_y|h_R(\xi_n,x_n,y)-h_R(\xi,x,y)|+|\mu^{x_n}(h_R(\xi,x,\cdot))-\mu^x(h_R(\xi,x,\cdot))|.
\eea
The first term tends to zero by the uniform continuity of $h$ on compact sets, and the second by the weak continuity of $x\mapsto\mu^x$. Letting $n\to\infty$ and then $R\to\infty$, we see that $\bar h$ is continuous. Define the occupation measure $\nu^\e(ds,dy)=ds\,\dl_{Y_s^\e}(dy)$ on $[0,T]\times\rr^{d_2}$. Its time marginal is Lebesgue measure, and $\EE\int (1+|y|)^pd\nu^\e\leq C_T$ by \eqref{eq:prelimitmom}. By Prokhorov's theorem, the sets $\{\nu:\int (1+|y|)^pd\nu\leq N\}$ of measures with total mass $T$ are weakly compact for every $N>0$, and $\PP(\int(1+|y|)^pd\nu^\e>N)\leq C_T/N$ by Markov's inequality. Hence, the family $(X^\e,\xi^\e,\nu^\e)$ is tight.

For $\phi\in C_c^\infty(\rr^{d_2})$, It\^o's formula gives
\bea\disp 
\int_0^t \CL^{X_s^\e}\phi(Y_s^\e)ds\ad=\al_\e^2(\phi(Y_t^\e)-\phi(y_0))-\frac{\al_\e^2}{\beta_\e}\int_0^t \CL_c\phi(X_s^\e,Y_s^\e)ds\\
\ad\quad-\al_\e\int_0^t \partial_y\phi(Y_s^\e)\sg(X_s^\e,Y_s^\e)dW_s.
\eea
By the compact support of $\phi$, \eqref{eq:lyap} and \eqref{eq:slowgrowth}, the integrands on the right are bounded. Thus, by the BDG inequality, $\EE\sup_{t\leq T}|\int_0^t \CL^{X_s^\e}\phi(Y_s^\e)ds|^2\leq C_T(\al_\e^4+\al_\e^4/\beta_\e^2+\al_\e^2)\to0$ as $\e\to0$. Along a weakly convergent subsequence, Skorokhod's representation theorem allows us to assume that $(X^\e,\xi^\e)\to(X,\xi)$ uniformly and $\nu^\e\to\nu$ weakly almost surely. The paths $X^\e$ and $X$ then lie in a common compact set. On its product with the support of $\phi$, the function $(x,y)\mapsto\CL^x\phi(y)$ is uniformly continuous. Thus, $\sup_{s\leq T}\sup_y|\CL^{X_s^\e}\phi(y)-\CL^{X_s}\phi(y)|\to0$ as $\e\to0$. Since $\nu$ has time marginal $ds$, the bounded function $(s,y)\mapsto\indi_{\{s\leq t\}}\CL^{X_s}\phi(y)$ is continuous $\nu$-almost everywhere. Hence, $\int_{[0,t]\times\rr^{d_2}}\CL^{X_s^\e}\phi(y)\nu^\e(ds,dy)\to\int_{[0,t]\times\rr^{d_2}}\CL^{X_s}\phi(y)\nu(ds,dy)$ almost surely. The integral on the left has the law of $\int_0^t\CL^{X_s^\e}\phi(Y_s^\e)ds$ on the original space, so it converges to zero in probability. Thus, the limiting integral vanishes almost surely.

Let $\nu(ds,dy)=ds\,\nu_s(dy)$ be the disintegration of $\nu$, and let $\CD_0\subset C_c^\infty(\rr^{d_2})$ be a countable set such that each $\phi\in C_c^\infty(\rr^{d_2})$ admits approximations $\phi_j\in\CD_0$ supported in a common ball with $\|\phi_j-\phi\|_{C^2}\to0$ as $j\to\infty$. On a single event of full probability, $\int_0^t\int\CL^{X_s}\phi(y)\nu_s(dy)ds=0$ for all $\phi\in\CD_0$ and rational $t\in[0,T]$, hence for all $t$ by continuity. Thus, $\int\CL^{X_s}\phi(y)\nu_s(dy)=0$ outside a null set $N_\phi$ of times. For $s\notin\bigcup_{\phi\in\CD_0}N_\phi$, uniform convergence of $\CL^{X_s}\phi_j$ to $\CL^{X_s}\phi$ yields
\beqa{eq:infinitesimal}
\int \CL^{X_s}\phi(y)\nu_s(dy)=0\quad\text{for every }\phi\in C_c^\infty(\rr^{d_2}),\quad\text{for a.e. }s.
\eeqa
By \eqref{eq:infinitesimal} and \lemref{lem:invariance}, we have $\nu_s=\mu^{X_s}$ for almost every $s$.

If $h$ is bounded, continuous and compactly supported in $y$, then $h(\xi_s^\e,X_s^\e,y)\to h(\xi_s,X_s,y)$ uniformly in $(s,y)\in[0,T]\times\rr^{d_2}$ almost surely as $\e\to0$. By weak convergence of $\nu^\e$ and $\nu_s=\mu^{X_s}$ for a.e.~$s$, we obtain $\int_{[0,t]\times\rr^{d_2}}h(\xi_s^\e,X_s^\e,y)\nu^\e(ds,dy)\to\int_0^t\int h(\xi_s,X_s,y)\nu_s(dy)ds=\int_0^t\bar h(\xi_s,X_s)ds$ for each $t\leq T$. The convergence is uniform in $t$ since the integrals are $\|h\|_\infty$-Lipschitz. By continuity of $\bar h$ and uniform convergence of $(X^\e,\xi^\e)$, the integrals $\int_0^t\bar h(\xi_s^\e,X_s^\e)ds$ have the same uniform limit. For general $h$, we apply this to $h_R$. We have $|h-h_R|\leq C(1+|y|)^q\indi_{\{|y|>R\}}$ and $|\bar h-\bar h_R|\leq C\mu^x((1+|y|)^q\indi_{\{|y|>R\}})$, where $\bar h_R(\xi,x):=\mu^x(h_R(\xi,x,\cdot))$. On the original probability space, \eqref{eq:prelimitmom} and \eqref{eq:lyap} yield
\bed
\EE\int_0^T (1+|Y_s^\e|)^q\indi_{\{|Y_s^\e|>R\}}ds+\EE\int_0^T\mu^{X_s^\e}((1+|y|)^q\indi_{\{|y|>R\}})ds\leq C_T(1+R)^{q-p}.
\eed
Let $S^\e:=\sup_{t\leq T}|\int_0^t(h(\xi_s^\e,X_s^\e,Y_s^\e)-\bar h(\xi_s^\e,X_s^\e))ds|$. Since $q<p$, the tail estimate and Markov's inequality yield $S^\e\to0$ in probability along this subsequence by letting $\e\to0$ and then $R\to\infty$. Every sequence admits such a subsequence, and $S^\e$ is a measurable function of $(X^\e,\xi^\e,\nu^\e)$, whose joint law the representation preserves. Hence, $S^\e\to0$ in probability as $\e\to0$. We have $S^\e\leq C\int_0^T(1+|Y_s^\e|)^qds+CT$. For $q>0$, Jensen's inequality and \eqref{eq:prelimitmom} imply a uniform $L^{p/q}$ bound with $p/q>1$. For $q=0$, $S^\e$ is bounded. Thus, \eqref{eq:averaging} follows by uniform integrability. 
\end{proof}

\begin{lem}\label{lem:unique}
In case (I) or (II), fix $x$. Let $v\in C^2(\rr^{d_2})$ satisfy $\CL^xv=0$ and $|v(y)|\leq C(1+|y|)^k$ for all $y$ and some $0\leq k<p$. Then, $v$ is constant.
\end{lem}
\begin{proof}
Let $Y=Y^{x,y}$. By \eqref{eq:lyap}, as in \eqref{mom-unif} with $q=p$, we have $\sup_{t\geq0}\EE(1+|Y_t|)^p\leq C(1+|y|)^p$ and $\EE\sup_{t\leq T}(1+|Y_t|)^p<\infty$ for every $T>0$. Let $\tau_N:=\inf\{t\geq0:|Y_t|\geq N\}$. Since $\CL^xv=0$, by It\^o's formula, we have $\EE v(Y_{t\wedge\tau_N})=v(y)$. Since $|v(Y_{t\wedge\tau_N})|\leq C\sup_{s\leq t}(1+|Y_s|)^k$ with $k<p$, dominated convergence as $N\to\infty$ yields $P_t^xv=v$ for all $t\geq0$. Define $\pi_T=T^{-1}\int_0^TP_t^x(y,\cdot)dt$, so that $\pi_T(v)=v(y)$ and $\sup_{T\geq1}\pi_T((1+|\cdot|)^p)<\infty$. In particular, $(\pi_T)_{T\geq1}$ is tight. For any $f\in C_b(\rr^{d_2})$ and $s>0$, we have $\pi_T(P_s^xf)-\pi_T(f)=T^{-1}(\int_T^{T+s}-\int_0^s)P_t^xf(y)dt$, and hence $|\pi_T(P_s^xf)-\pi_T(f)|\leq2s\|f\|_\infty/T$. Since $b(x,\cdot)$ and $\sg(x,\cdot)$ are locally Lipschitz and the solutions do not explode, $y\mapsto Y_s^{x,y}$ is continuous in probability, so $P_s^xf$ is bounded and continuous. If $\pi_{T_n}\Rightarrow\pi$ for some $T_n\to\infty$, then $\pi(P_s^xf)=\lim_n\pi_{T_n}(P_s^xf)=\lim_n\pi_{T_n}(f)=\pi(f)$. By \lemref{lem:P12}, every such limit equals $\mu^x$. Hence, $\pi_T\Rightarrow\mu^x$ as $T\to\infty$. Since $k<p$, uniform integrability yields $v(y)=\lim_{T\to\infty}\pi_T(v)=\mu^x(v)$ for every $y$.
\end{proof}

\subsection{Proofs of \thmref{thm:conv} and \propref{prop:convgen}}
By \lemref{lem:P12}, $\Phi\in C^2$ and $\CL_0\Phi=-H$, so \eqref{eq:corrected} holds in both cases. 
 Let $\zeta^\e=(\wdt X^\e,W^1,W^2)$, and let $\wdh F_\e(x,y)$ and $\wdh G_\e(x,y)$ denote its drift and diffusion coefficient, respectively.

\proofstep{Step 1. Tightness} The ratios $\al_\e/\ga_\e$ and $\al_\e^2/(\beta_\e\ga_\e)$ are bounded, while $\al_\e^2/\ga_\e\to0$ as $\e\to0$. By \eqref{Xdec-id} and \eqref{Phi-est}, we have $|\wdt X_t^\e-X_t^\e|\leq C\al_\e^2\ga_\e^{-1}(1+|Y_t^\e|)^m$. Since $\al_\e^2/\ga_\e\leq C\al_\e$ and $2m/p<1$, the second bound in \eqref{eq:prelimitmom} with $q=m$ yields
\beq{clt-corr-L2}
\EE\sup_{t\leq T}|\wdt X_t^\e-X_t^\e|\leq C_T\al_\e(1+\al_\e^{-2m/p})\to0,\quad \text{ as } \e \to 0.
\eeq
By \eqref{eq:slowgrowth}, \eqref{Phi-est} and $|\sg|\leq C(1+|y|)$ from \eqref{eq:lyap}, we have $|\CL_c\Phi|+|\partial_y\Phi\,\sg_1|+|\partial_y\Phi\,\sg_2|\leq C(1+|y|)^m$, $|\CL_{xy}\Phi|+|\CL_H\Phi|\leq C(1+|y|)^{2m+2\theta}$, $|\CL_F\Phi|\leq C(1+|y|)^{3m+4\theta}$ and $|\partial_x\Phi G|\leq C(1+|y|)^{2m+2\theta}$. Hence, the drift in \eqref{eq:corrected} is bounded by $C(1+|y|)^{3m+4\theta}$, and the diffusion coefficients are bounded by $C(1+|y|)^{2m+2\theta}$. 

By \eqref{eq:moment}, we may choose $q>1$ and $r>2$ such that $q(3m+4\theta)\leq p$ and $r(2m+2\theta)\leq p$. Define $U_t^\e:=\int_0^t\wdh F_\e dv$ and $M_t^\e:=\int_0^t\wdh G_\e dW_v$, where $\wdh F_\e$ and $\wdh G_\e$ are evaluated at $(X_v^\e,Y_v^\e)$. By Jensen's inequality and the BDG inequality, for $0\leq s\leq t\leq T$,
\bea
\EE|U_t^\e-U_s^\e|^{q}&\leq |t-s|^{q-1}\int_s^t\EE|\wdh F_\e|^{q}dv\leq C_T|t-s|^{q},\\
\EE|M_t^\e-M_s^\e|^{r} &\leq C_r\EE\big(\int_s^t|\wdh G_\e|^2dv\big)^{r/2}\leq C_r|t-s|^{r/2-1}\int_s^t\EE|\wdh G_\e|^rdv\leq C_T|t-s|^{r/2}.
\eea
By Kolmogorov's tightness criterion, the family $\wdt X^\e$ is tight, and hence $(X^\e,\wdt X^\e,W^1,W^2)$ is tight by \eqref{clt-corr-L2}.

\proofstep{Step 2. Identification of the limits} Since $\al_\e/\ga_\e\to\ell_1$, $\al_\e^2/(\beta_\e\ga_\e)\to\ell_2$ and $\al_\e^2/\ga_\e\to0$ as $\e\to0$, the limiting coefficients in \eqref{eq:limcoef} yield
\bed
\wdh F_0(x,y)=\begin{pmatrix}F_\Phi\\0\\0\end{pmatrix},\qquad
\wdh G_0(x,y)=\begin{pmatrix}G_1&G_2\\ I_{n_1}&0\\0&I_{n_2}\end{pmatrix}.
\eed
Let $\Dl_\e:=|\al_\e/\ga_\e-\ell_1|+|\al_\e^2/(\beta_\e\ga_\e)-\ell_2|+|\al_\e^2/\ga_\e^2-\ell_1^2|+\al_\e^2/\ga_\e$. The first component of $\wdh F_\e-\wdh F_0$ is $(\al_\e^2/(\beta_\e\ga_\e)-\ell_2)\CL_c\Phi+(\al_\e/\ga_\e-\ell_1)\CL_{xy}\Phi+(\al_\e^2/\ga_\e^2-\ell_1^2)\CL_H\Phi+\al_\e^2\ga_\e^{-1}\CL_F\Phi$, and the first block row of $\wdh G_\e-\wdh G_0$ is $((\al_\e/\ga_\e-\ell_1)\partial_y\Phi\,\sg_1+\al_\e^2\ga_\e^{-1}\partial_x\Phi\,G,(\al_\e/\ga_\e-\ell_1)\partial_y\Phi\,\sg_2)$. The other entries vanish. Hence, the bounds in Step 1 yield
\bed
|\wdh F_\e-\wdh F_0|\leq C\Dl_\e (1+|y|)^{3m+4\theta},\quad |\wdh G_\e-\wdh G_0|\leq C\Dl_\e (1+|y|)^{2m+2\theta}.
\eed
Since $\Dl_\e\to0$ as $\e\to0$ and $3m+4\theta<p$, $4m+4\theta<p$, estimate \eqref{eq:prelimitmom} implies
\beq{eq:coeffconv}
\EE\int_0^T|\wdh F_\e-\wdh F_0|ds+\EE\int_0^T|\wdh G_\e-\wdh G_0|^2ds\to0,
\quad \sup_{0<\e\leq\e_0}\EE\int_0^T(|\wdh G_\e|^2+|\wdh G_0|^2)ds<\infty,
\eeq
where here and below the coefficients are evaluated at $(X_s^\e,Y_s^\e)$. Using $|\wdh G_\e\wdh G_\e^\top-\wdh G_0\wdh G_0^\top|\leq(|\wdh G_\e|+|\wdh G_0|)|\wdh G_\e-\wdh G_0|$, we also obtain $\EE\int_0^T|\wdh G_\e\wdh G_\e^\top-\wdh G_0\wdh G_0^\top|ds\to0$.

For $f\in C_c^\infty(\rr^{d_1+n_0})$, define $h_f(\zeta,x,y):=\nabla f(\zeta)\cdot\wdh F_0(x,y)+\half\nabla^2f(\zeta):(\wdh G_0\wdh G_0^\top)(x,y)$. Then, $h_f$ is continuous and satisfies $|h_f|\leq C_f(1+|y|)^{2m+2\theta}$ with $2m+2\theta<p$. We define
\begin{align*}
\CM_t^{\e,f}&:=\int_0^t\nabla f(\zeta_s^\e)^\top\wdh G_\e\,dW_s,\\
\CR_t^{\e,f}&:=\int_0^t\Big[\nabla f(\zeta_s^\e)\cdot(\wdh F_\e-\wdh F_0)+\half\nabla^2f(\zeta_s^\e):(\wdh G_\e\wdh G_\e^\top-\wdh G_0\wdh G_0^\top)\Big]ds.
\end{align*}
By It\^o's formula for $f(\zeta_t^\e)$, we have
\beqa{eq:Mf}
f(\zeta_t^\e)-f(\zeta_0^\e)=\int_0^t h_f(\zeta_s^\e,X_s^\e,Y_s^\e)ds+\CM_t^{\e,f}+\CR_t^{\e,f}.
\eeqa
By \eqref{eq:coeffconv}, the process $\CM^{\e,f}$ is a square-integrable martingale, and
\bed
\EE\sup_{t\leq T}|\CR_t^{\e,f}|\leq C_f\EE\int_0^T\big(|\wdh F_\e-\wdh F_0|+|\wdh G_\e\wdh G_\e^\top-\wdh G_0\wdh G_0^\top|\big)ds\to0\quad\text{as }\e\to0.
\eed
By \lemref{lem:occupation} with $\xi^\e=\zeta^\e$, we may replace $h_f(\zeta_s^\e,X_s^\e,Y_s^\e)$ by $\mu^{X_s^\e}(h_f(\zeta_s^\e,X_s^\e,\cdot))$. The first block row of $\wdh G_0\wdh G_0^\top$ is $(G_1G_1^\top+G_2G_2^\top,G_1,G_2)$, and the other blocks are $G_1^\top$, $G_2^\top$, $I_{n_1}$, $I_{n_2}$ and $0$. Thus, $h_f(\zeta,x,y)=F_\Phi\cdot\nabla_xf+\half(G_1G_1^\top+G_2G_2^\top):\partial_x^2f+\sum_{i=1}^2(G_i:\partial_{xw_i}^2f+\half\Tr\partial_{w_i}^2f)$, where $f$ and its derivatives are evaluated at $\zeta$ and $F_\Phi,G_1,G_2$ at $(x,y)$. By \eqref{eq:effective} and \eqref{eq:jointgen}, for $\zeta=(x,w_1,w_2)$, we have $\mu^x(h_f(\zeta,x,\cdot))=\CA f(\zeta)$, and the function $(\zeta,x)\mapsto\mu^x(h_f(\zeta,x,\cdot))$ is bounded and continuous. By \eqref{clt-corr-L2}, tightness, and uniform continuity on compact sets, replacing $X_s^\e$ by $\wdt X_s^\e$ alters the integral over $[0,t]$ by a remainder vanishing in $L^1$. Consequently,
\beq{eq:MPapprox}
f(\zeta_t^\e)-f(\zeta_0^\e)=\int_0^t\CA f(\zeta_s^\e)ds+\int_0^t\nabla f(\zeta_s^\e)^\top\wdh G_\e(X_s^\e,Y_s^\e)dW_s+\wdt{\CR}_t^{\e,f},
\eeq
where $\EE\sup_{t\leq T}|\wdt{\CR}_t^{\e,f}|\to0$ as $\e\to0$.

By Step 1 on each $[0,n]$, $n\geq1$, we can extract from any sequence $\e\to0$ a diagonal subsequence along which $\zeta^\e$ converges in law on $C([0,\infty);\rr^{d_1+n_0})$. Let $0\leq t_1<\cdots<t_n\leq s<t$, and let $\psi$ be bounded and continuous. 
Multiplying the increment in \eqref{eq:MPapprox} by $\psi(\zeta_{t_1}^\e,\ldots,\zeta_{t_n}^\e)$ and taking expectations, we eliminate the stochastic integral by the martingale property. Since $f$, $\CA f$ and $\psi$ are bounded and continuous, the functional in the expectation below is bounded and continuous on path space. Thus, along any subsequence with $\zeta^\e\Rightarrow\zeta$, we have
\bea
&\EE\Big[\Big(f(\zeta_t)-f(\zeta_s)-\int_s^t\CA f(\zeta_r)dr\Big)\psi(\zeta_{t_1},\ldots,\zeta_{t_n})\Big]\\
&\disp =\lim_{\e\to0}\EE\big[(\wdt{\CR}_t^{\e,f}-\wdt{\CR}_s^{\e,f})\psi(\zeta_{t_1}^\e,\ldots,\zeta_{t_n}^\e)\big]=0,
\eea
where the last equality follows from $\EE\sup_{t\leq T}|\wdt{\CR}_t^{\e,f}|\to0$ and the boundedness of $\psi$.

By a monotone class argument, $f(\zeta_t)-f(\zeta_0)-\int_0^t\CA f(\zeta_r)dr$ is a martingale with respect to the filtration generated by $\zeta$, so every subsequential limit solves the martingale problem for $\CA$ with initial condition $(x_0,0,0)$. The diffusion matrix of $\CA$ factors as the product of
\beq{eq:factor}
\begin{pmatrix}\bar G_1(x)&\bar G_2(x)&D(x)^{1/2}\\I_{n_1}&0&0\\0&I_{n_2}&0\end{pmatrix}
\eeq
with its transpose. For the diffusion operators here and below, local boundedness of the coefficients allows us to extend the martingale identities from $C_c^\infty$ to $C_c^2$ by approximation in $C^2$ on a common compact support, as in the proof of \lemref{lem:invariance}. Since the drift and the matrix in \eqref{eq:factor} are continuous and locally bounded, the martingale problem on continuous paths is equivalent to the weak formulation of the SDE with diffusion coefficient \eqref{eq:factor} by \cite[Theorem 1.1]{Kur11}. Thus, every solution has the form \eqref{eq:diffusion}, where $(W^1,W^2)$ are its last $n_0$ coordinates. Moreover, $(W^1,W^2,\wdt W)$ is a standard Brownian motion, so $\wdt W$ is independent of $(W^1,W^2)$.

To establish uniqueness in law, set $\bar\sg(x)=(\bar G_1(x),\bar G_2(x),D(x)^{1/2})$ so that $\bar\sg\bar\sg^\top=\bar a_\Phi$. By \eqref{eq:factor}, every solution to the martingale problem for $\CA$ satisfies $d\bar X_t=\bar F_\Phi(\bar X_t)dt+\bar\sg(\bar X_t)d\bar W_t$ with $\bar W=(W^1,W^2,\wdt W)$. Since the martingale problem for $\bar{\CL}$ is well-posed, the law of $\bar X$ is uniquely determined. Cherny's theorem \cite[Theorem 3.1]{Che02} applies to this SDE (which has deterministic initial data, locally bounded Borel coefficients, and a driving Brownian motion of dimension $n_0+d_1$), ensuring uniqueness in law for $(\bar X,\bar W)$ and hence for $(\bar X,W^1,W^2)$ in \eqref{eq:jointconv}. Conversely, by \cite[Theorem 1.1]{Kur11}, a global solution to the martingale problem for $\bar{\CL}$ yields a weak solution to the SDE with diffusion coefficient $\bar\sg$, and thus a solution to the martingale problem for $\CA$. By translation, the same holds for arbitrary deterministic initial values of the Brownian coordinates. Consequently, all subsequential limits share the same law.

\proofstep{Step 3. Localization in the slow variable} For $R>|x_0|$, let $\chi_R\in C^2(\rr^{d_1};\rr^{d_1})$ be bounded with bounded first and second derivatives and satisfy $\chi_R(x)=x$ for $|x|\leq R+1$. For $g=b,\sg_1,\sg_2,F,H,G,c$, define $g_R(x,y):=g(\chi_R(x),y)$, and let $(X^{\e,R},Y^{\e,R})$ denote the solution of \eqref{fast-slow} with these truncated coefficients. Then, its frozen generator is $\CL_R^x=\CL^{\chi_R(x)}$, its invariant measure is $\mu_R^x=\mu^{\chi_R(x)}$, and $\Phi_R(x,y):=\Phi(\chi_R(x),y)$ satisfies $\CL_R^x\Phi_R^x=-H_R^x$ and $\mu_R^x(H_R^x)=0$.
By the chain rule, $\Phi_R$ satisfies \eqref{Phi-est} with constants independent of $x$, while \eqref{eq:lyap} and \eqref{eq:slowgrowth} hold with constants depending on $R$. Hence, Steps 1 and 2 imply that every subsequential limit $\zeta^R$ of $(X^{\e,R},W)$ solves the martingale problem for the generator $\CA_R$ defined via \eqref{eq:effective} and \eqref{eq:jointgen} with $g_R$ in place of $g$.

Let $\tau_R^\e:=\inf\{t\geq0:|X_t^\e|\geq R\}$. By pathwise uniqueness for \eqref{fast-slow}, we have $(X_t^{\e,R},Y_t^{\e,R})=(X_t^\e,Y_t^\e)$ for all $t\leq\tau_R^\e$. For any continuous path $\omega=(\omega^1,\omega^2)$ in $\rr^{d_1}\times\rr^{n_0}$, define $\tau_R(\omega):=\inf\{t\geq0:|\omega_t^1|\geq R\}$. By the hypothesis on $\bar{\CL}$ and Step 2, the martingale problem for $\CA$ is well-posed. Denote its solution by $\zeta$. Since $\chi_R(x)=x$ for $|x|\leq R+1$, we have $\CA_Rf=\CA f$ on $\{|x|<R\}\times\rr^{n_0}$ for every $f\in C_c^\infty(\rr^{d_1+n_0})$. The graphs of $\CA$ and $\CA_R$ on $C_c^\infty$ lie in $C_c\times C_c$, which is separable in the uniform norm. A countable dense subset of each graph therefore gives the approximation in \cite[Hypothesis 17]{Pri15}. By \cite[Theorem 19]{Pri15}, the martingale problem for $\CA$ is well-posed for every initial distribution. By \cite[Corollary 24]{Pri15}, the stopped processes $\zeta^R_{\cdot\wedge\tau_R(\zeta^R)}$ and $\zeta_{\cdot\wedge\tau_R(\zeta)}$ have identical laws.

Denote by $\bar X$ and $\bar X^R$ the first $d_1$ coordinates of $\zeta$ and $\zeta^R$, respectively. Since $X^\e=X^{\e,R}$ on $[0,T]$ when $\sup_{t\leq T}|X_t^{\e,R}|<R$, for every bounded continuous functional $\phi$ on path space, we have
\bed
|\EE\phi(X^\e,W)-\EE\phi(X^{\e,R},W)|\leq2\|\phi\|_\infty\PP\Big(\sup_{t\leq T}|X_t^{\e,R}|\geq R\Big).
\eed
Fix $R$ and choose $\e_n\to0$ realizing the limit superior of $|\EE\phi(X^\e,W)-\EE\phi(\zeta)|$. By Step 1, along a further subsequence, $(X^{\e_n,R},W)\Rightarrow\zeta^R$. Equality of the stopped laws implies
\begin{align*}
\PP\Big(\sup_{t\leq T}|\bar X_t^R|\geq R \Big)&=\PP\Big(\sup_{t\leq T}|\bar X_t|\geq R\Big),\\
\EE\big(\phi(\zeta^R)\indi_{\{\sup_{t\leq T}|\bar X_t^R|<R\}}\big)&=\EE\big(\phi(\zeta)\indi_{\{\sup_{t\leq T}|\bar X_t|<R\}}\big).
\end{align*}
Along this subsequence, $\EE\phi(X^{\e_n,R},W)\to\EE\phi(\zeta^R)$, and the two identities imply $|\EE\phi(\zeta^R)-\EE\phi(\zeta)|\leq2\|\phi\|_\infty\PP(\sup_{t\leq T}|\bar X_t|\geq R)$. Since $\{x\in C([0,T];\rr^{d_1}):\sup_{t\leq T}|x_t|\geq R\}$ is closed, the portmanteau theorem yields $\limsup_{n\to\infty}\PP(\sup_{t\leq T}|X_t^{\e_n,R}|\geq R)\leq\PP(\sup_{t\leq T}|\bar X_t^R|\geq R)=\PP(\sup_{t\leq T}|\bar X_t|\geq R)$. Thus, by the triangle inequality,
\bed
\limsup_{\e\to0}|\EE\phi(X^\e,W)-\EE\phi(\zeta)|\leq4\|\phi\|_\infty\PP\Big(\sup_{t\leq T}|\bar X_t|\geq R\Big).
\eed
By continuity and nonexplosion of $\bar X$, the right-hand side tends to zero as $R\to\infty$. This proves \eqref{eq:jointconv}.

The two systems agree up to $\tau_R^\e$. For every $\dl>0$, we apply Markov's inequality and \eqref{clt-corr-L2} to the truncated system to obtain
\bed
\PP\Big(\sup_{t\leq T}|\wdt X_t^\e-X_t^\e|>\dl\Big)
\leq\PP(\tau_R^\e\leq T)+\frac{C_{T,R}}{\dl}\al_\e(1+\al_\e^{-2m/p}).
\eed
By \eqref{eq:jointconv} and the portmanteau theorem, $\limsup_{\e\to0}\PP(\tau_R^\e\leq T)\leq\PP(\sup_{t\leq T}|\bar X_t|\geq R)$. Since $2m<p$, we obtain $\sup_{t\leq T}|\wdt X_t^\e-X_t^\e|\to0$ in probability by letting $\e\to0$ and then $R\to\infty$. \qed

\section{Normal deviations}\label{sec:clt}
We use cases (I) and (II) of \secref{sec:general} and the scaling regimes and notation of \secref{sec:pertmain}. Throughout, $G(x,y)=G(x)\in C^1$. As in \secref{sec:diffusion}, we first take the constants in \eqref{eq:lyap}, \eqref{eq:slowgrowth} and \eqref{Phi-est} independent of $R$. We also assume that $\nabla G$ and $\nabla\bar F_\Phi$ are bounded and uniformly continuous. A smooth truncation in $x$ ensures these properties for $C^1$ coefficients. In case (b), we take $R$ large enough that $H_R\not\equiv0$, so the truncation preserves the choice of $\eta_\e$ in \eqref{eta-choice}.
\subsection{A common argument for the fluctuation limits}\label{sec:commonclt}
For the common argument, let $\bar X$ solve \eqref{eq:averaged} and allow any $\eta_\e>0$ tending to zero as $\e\to0$. We use $Z^\e$ from \eqref{Z-def} and define
\beq{eq:ACdef}
\Ga_t^\e:=\frac{G(X_t^\e)-G(\bar X_t)}{\eta_\e}.
\eeq
Let $m_1=\max\{2m+2\theta,m+4\theta\}$. By \eqref{eq:moment}, there exists $r\in(2,4]$ such that $rm_1\leq p$.
\begin{lem}\label{lem:commonclt}
Suppose that the hypotheses of \lemref{lem:apriori} and \eqref{eq:moment} hold, and that $\bar F_\Phi$ and $G$ are bounded $C^1$ functions with bounded, uniformly continuous first derivatives. Let $\CB^\e,S_1^\e,S_2^\e$ be continuous functions of $(x,y)$ that converge locally uniformly to $\CB^*,S_1^*,S_2^*$ as $\e\to0$ and satisfy
\beq{eq:commonbound}
|\CB^\e(x,y)|\leq C(1+|y|)^{m_1},\qquad |S_i^\e(x,y)|\leq C(1+|y|)^{m+2\theta},\quad i=1,2.
\eeq
Fix $T>0$, and let $\wdt Z^\e$ be a continuous adapted process with $\wdt Z_0^\e=0$ satisfying 
\beq{eq:commonclt}
d\wdt Z_t^\e=\Big[\frac{\bar F_\Phi(X_t^\e)-\bar F_\Phi(\bar X_t)}{\eta_\e}+\CB^\e\Big]dt+\big[\Ga_t^\e+S_1^\e\big]dW_t^1+S_2^\e dW_t^2,
\eeq
where $\CB^\e,S_1^\e,S_2^\e$ are evaluated at $(X_t^\e,Y_t^\e)$. Suppose that, as $\e\to0$,
\beq{eq:commonclose}
\EE\sup_{t\leq T}|\wdt Z_t^\e-Z_t^\e|^2\to0,\qquad \sup_\e\sup_{0\leq t\leq T}\EE|\wdt Z_t^\e-Z_t^\e|^r<\infty.
\eeq
Then, \eqref{eq:cltconv} holds on $[0,T]$, where $Z$ solves \eqref{clt-lim} with
\beq{eq:commonavg}
\CB(x)=\overline{\CB^*}(x),\quad S_i(x)=\overline{S_i^*}(x),\;i=1,2,\quad
\Sg_\perp(x)=\sum_{i=1}^2\big[\overline{S_i^*(S_i^*)^\top}(x)-S_i(x)S_i(x)^\top\big].
\eeq
\end{lem}
\begin{proof}
\proofstep{Step 1. Tightness and linearization} Since $\bar F_\Phi$ and $G$ are Lipschitz continuous, we have $
|\bar F_\Phi(X_t^\e)-\bar F_\Phi(\bar X_t)|/\eta_\e+|\Ga_t^\e|\leq C|Z_t^\e|$. 
By \eqref{eq:commonclt} and \eqref{eq:commonbound}, we obtain
\bed
\EE|\wdt Z_t^\e|^r \leq C_T\int_0^t\EE(|Z_s^\e|^r+(1+|Y_s^\e|)^{rm_1})ds,\qquad \EE|Z_t^\e|^r \leq C_T+C_T\int_0^t\EE|Z_s^\e|^rds,
\eed
where the first estimate uses Jensen's inequality $\EE|\int_0^tu_sds|^r\leq t^{r-1}\int_0^t\EE|u_s|^rds$ and the BDG inequality $\EE|\int_0^tk_sdW_s|^r\leq C_rt^{r/2-1}\int_0^t\EE|k_s|^rds$. For the second, we use $\EE|Z_t^\e|^r\leq2^{r-1}\EE|\wdt Z_t^\e|^r+2^{r-1}\EE|\wdt Z_t^\e-Z_t^\e|^r$, $rm_1\leq p$, \eqref{eq:commonclose} and \eqref{eq:prelimitmom}. For fixed $\e$, these moments are finite by \eqref{fast-slow} and \eqref{eq:prelimitmom}. By Gronwall's inequality, we have $\sup_\e\sup_{0\leq t\leq T}\EE|Z_t^\e|^r\leq C_T$. For exponent two, the BDG inequality yields
\bed
\EE\sup_{s\leq t}|\wdt Z_s^\e|^2\leq C_T+C_T\int_0^t\EE\sup_{v\leq s}|Z_v^\e|^2ds,
\eed
which combined with \eqref{eq:commonclose} and Gronwall's inequality implies $\EE\sup_{t\leq T}|Z_t^\e|^2\leq C_T$. Repeating the same estimates on $[s,t]$ gives $\EE|\wdt Z_t^\e-\wdt Z_s^\e|^r\leq C_T(|t-s|^r+|t-s|^{r/2})$, and hence both $\wdt Z^\e$ and $Z^\e$ are tight. In particular,
\beq{eq:strongrate}
\EE\sup_{t\leq T}|X_t^\e-\bar X_t|^2\leq C_T\eta_\e^2.
\eeq
Let $\omega_0$ be a bounded modulus of continuity for $\nabla\bar F_\Phi$ and $\nabla G$. By the mean value theorem,
\bed
\Big|\frac{\bar F_\Phi(X_t^\e)-\bar F_\Phi(\bar X_t)}{\eta_\e}-\nabla\bar F_\Phi(\bar X_t)Z_t^\e\Big|+|\Ga_t^\e-\nabla G(\bar X_t)Z_t^\e|\leq |Z_t^\e|\omega_0(\eta_\e |Z_t^\e|).
\eed
For $N>1$, we split at $|Z_t^\e|=N$ and use $\EE|Z_t^\e|^2\indi_{\{|Z_t^\e|>N\}}\leq N^{2-r}\EE|Z_t^\e|^r$. Thus,
\bed
\EE\int_0^T |Z_t^\e|^2\omega_0(\eta_\e|Z_t^\e|)^2dt\leq C_T\omega_0(\eta_\e N)^2+C_T\|\omega_0\|_\infty^2 N^{2-r}.
\eed
Letting first $\e\to0$ and then $N\to\infty$, we obtain convergence to zero. By \eqref{eq:commonclose}, we may replace $Z_t^\e$ by $\wdt Z_t^\e$ in the linear terms. Hence, by the Cauchy--Schwarz inequality, as $\e\to0$,
\beq{lin-err}
\EE\int_0^T\Big|\frac{\bar F_\Phi(X_t^\e)-\bar F_\Phi(\bar X_t)}{\eta_\e}-\nabla\bar F_\Phi(\bar X_t)\wdt Z_t^\e\Big|dt \to0,\quad 
\EE\int_0^T|\Ga_t^\e-\nabla G(\bar X_t)\wdt Z_t^\e|^2dt\to0.
\eeq

Let $(g^\e,g,q)$ denote any of the triples $(\CB^\e,\CB^*,1)$, $(S_1^\e,S_1^*,2)$, or $(S_2^\e,S_2^*,2)$. By \eqref{eq:commonbound}, for every $R>0$,
\begin{align*}&
\EE\int_0^T|g^\e(X_s^\e,Y_s^\e)-g(X_s^\e,Y_s^\e)|^qds
\\
& \leq T\sup_{|x|,|y|\leq R}|g^\e(x,y)-g(x,y)|^q+C_T(1+R)^{qm_1-p} +C_T\PP\big(\sup_{s\leq T}|X_s^\e|>R\big)^{1-qm_1/p},
\end{align*}
where the first term covers $|X_s^\e|,|Y_s^\e|\leq R$. On $\{|Y_s^\e|>R\}$, we have $|g^\e-g|^q\leq C(1+|Y_s^\e|)^{qm_1}\leq C(1+R)^{qm_1-p}(1+|Y_s^\e|)^p$. For $A:=\{\sup_{s\leq T}|X_s^\e|>R\}$, H\"older's inequality and \eqref{eq:prelimitmom} yield $\EE[(1+|Y_s^\e|)^{qm_1}\indi_A]\leq(\EE(1+|Y_s^\e|)^p)^{qm_1/p}\PP(A)^{1-qm_1/p}\leq C_T\PP(A)^{1-qm_1/p}$. By \eqref{eq:strongrate}, $\PP(A)\leq\PP(\sup_{s\leq T}|\bar X_s|>R-1)+C_T\eta_\e^2$. Since $2m_1<p$, local uniform convergence and tightness of $\bar X$ allow us to let $\e\to0$ and then $R\to\infty$. Thus, at $(X_s^\e,Y_s^\e)$, $\CB^\e-\CB^*\to0$ in $L^1(\Omega\times[0,T])$ and $S_i^\e-S_i^*\to0$ in $L^2(\Omega\times[0,T])$ for $i=1,2$.

\proofstep{Step 2. The martingale problem} Let $\zeta^\e:=(\bar X,\wdt Z^\e,W^1,W^2)$ with coordinates $\zeta=(\bar x,z,w_1,w_2)$. By Step 1 and \eqref{eq:strongrate}, $(\zeta^\e,X^\e)$ is tight. By \eqref{lin-err} and Step 1, the errors in replacing the drift and diffusion of $\zeta^\e$ by the following functions at $(\zeta_t^\e,X_t^\e,Y_t^\e)$ tend to zero in $L^1(\Omega\times[0,T])$ and $L^2(\Omega\times[0,T])$, respectively, as $\e\to0$.
\bed
\wdh F_*(\zeta,x,y)=\begin{pmatrix}\bar F_\Phi(\bar x)\\\nabla\bar F_\Phi(\bar x)z+\CB^*(x,y)\\0\\0\end{pmatrix},
\quad \wdh G_*(\zeta,x,y)=\begin{pmatrix}G(\bar x)&0\\\nabla G(\bar x)z+S_1^*(x,y)&S_2^*(x,y)\\I_{n_1}&0\\0&I_{n_2}\end{pmatrix}.
\eed
By Step 1 and \eqref{eq:prelimitmom}, both diffusion coefficients are uniformly bounded in $L^2(\Omega\times[0,T])$. Thus, by Cauchy--Schwarz as in \eqref{eq:coeffconv}, the error in the covariance tends to zero in $L^1(\Omega\times[0,T])$ as $\e\to0$. For $f\in C_c^\infty(\rr^{2d_1+n_0})$, define
\bed
h_f(\zeta,x,y)=\nabla f(\zeta)\cdot\wdh F_*(\zeta,x,y)+\half\nabla^2f(\zeta):(\wdh G_*\wdh G_*^\top)(\zeta,x,y).
\eed
Since the derivatives of $f$ are compactly supported, $h_f$ is continuous and satisfies $|h_f|\leq C_f(1+|y|)^{2m_1}$. Consequently, \lemref{lem:occupation} applies with $\xi^\e=\zeta^\e$, and $\bar h_f(\zeta,x)=\mu^x(h_f(\zeta,x,\cdot))$ is bounded and uniformly continuous on compact sets. By \eqref{eq:strongrate}, for every $\dl>0$ we have $\PP(\sup_{t\leq T}|X_t^\e-\bar X_t|>\dl)\leq C_T\eta_\e^2/\dl^2$. Combining this with the tightness of $\zeta^\e$ gives
\bed
\EE\int_0^T|\bar h_f(\zeta_t^\e,X_t^\e)-\bar h_f(\zeta_t^\e,\bar X_t)|\,dt\to0.
\eed
By \eqref{eq:commonavg}, the $\mu^{\bar x}$-average of $\wdh F_*$ is $(\bar F_\Phi(\bar x),\nabla\bar F_\Phi(\bar x)z+\CB(\bar x),0,0)^\top$,
while the $\mu^{\bar x}$-average of $\wdh G_*\wdh G_*^\top$ factors as the product of
\beq{eq:factorclt}
\begin{pmatrix}
G(\bar x)&0&0\\
\nabla G(\bar x)z+S_1(\bar x)&S_2(\bar x)&\Sg_\perp(\bar x)^{1/2}\\
I_{n_1}&0&0\\0&I_{n_2}&0
\end{pmatrix}
\eeq
and its transpose. Indeed, the $(z,z)$-block of this product is $(\nabla G z+S_1)(\nabla G z+S_1)^\top+S_2S_2^\top+\Sg_\perp$, which equals $\mu^{\bar x}\big[((\nabla Gz+S_1^*)(\nabla Gz+S_1^*)^\top+S_2^*(S_2^*)^\top)^{\bar x}\big]$ by \eqref{eq:commonavg}, and the cross-variations with $w_1$ and $w_2$ match the first and second columns of \eqref{eq:factorclt}.

By It\^o's formula, the convergences established above, and the argument in \eqref{eq:Mf}--\eqref{eq:MPapprox} (which applies because the generator maps $C_c^\infty$ into bounded functions), every subsequential limit of $\zeta^\e$ solves the martingale problem associated with these coefficients. The averaged coefficients are continuous by the weak continuity of $x\mapsto\mu^x$ and the uniform moment bounds. Applying \cite[Theorem 1.1]{Kur11} to the continuous, locally bounded matrix \eqref{eq:factorclt}, we see that the martingale problem is equivalent to the coupled SDE system consisting of \eqref{eq:averaged}, \eqref{clt-lim}, and the Brownian coordinates. Equation \eqref{eq:averaged} admits a pathwise unique strong solution. Given $\bar X$ and the driving Brownian motions, \eqref{clt-lim} is a linear SDE for $Z$ with bounded, adapted coefficients (as the constants are uniform in $x$). Let $Z^{(0)}:=0$, and let $Z^{(n+1)}$ solve \eqref{clt-lim} with $Z$ replaced by $Z^{(n)}$ in the two linear terms. Since $\nabla\bar F_\Phi$ and $\nabla G$ are bounded, the BDG inequality yields $\EE\sup_{s\leq t}|Z_s^{(n+1)}-Z_s^{(n)}|^2\leq C_T\int_0^t\EE\sup_{v\leq s}|Z_v^{(n)}-Z_v^{(n-1)}|^2ds$ for $n\geq1$ and $t\leq T$. Since $\EE\sup_{s\leq T}|Z_s^{(1)}|^2\leq C_T$, induction on $n$ yields $\EE\sup_{s\leq t}|Z_s^{(n+1)}-Z_s^{(n)}|^2\leq C_T(C_Tt)^n/n!$.
Since $\sum_n(C_T(C_TT)^n/n!)^{1/2}<\infty$, the sequence $Z^{(n)}$ converges in $L^2(\Omega;C([0,T]))$. Moreover, the difference of any two solutions driven by the same Brownian motions solves the homogeneous linear equation and vanishes by the same estimate and Gronwall's inequality. Since the coupled system includes the Brownian coordinates, existence and pathwise uniqueness imply uniqueness in law for $(\bar X,Z,W^1,W^2)$ by \cite{YW71}. By \eqref{eq:commonclose}, every subsequential limit of $(\bar X,Z^\e,W)$ shares this law.

\end{proof}

\subsection{The second Poisson equation}\label{sec:classical}
\begin{prop}\label{prop:cltclassical}
Assume case (I) or case (II), and let $G(x,y)=G(x)\in C^1$. Suppose that the source $F+\ell_2\CL_c\Phi$ belongs to $\CH_m^\dini$ in case (I), and that it belongs to $C^2$ with $|\nabla^j(F+\ell_2\CL_c\Phi)(x,y)|\leq C_R(1+|y|)^{m_0}$ for $j=0,1,2$ in case (II). Suppose further that case (a) or case (b) holds, $\lambda_{i,\e}\to\lambda_i$ as $\e\to0$ for $i=0,1,2$, and the solution of \eqref{eq:averaged} does not explode. Let $\Xi:=-u_{F+\ell_2\CL_c\Phi}$, which solves \eqref{eq:secondPoisson},
and let $\Theta:=\Xi$ in case (a) and $\Theta:=\Phi$ in case (b). Then, \eqref{eq:cltconv} holds for every $T>0$, where $Z$ solves \eqref{clt-lim} with $S_i$ and $\Sg_\perp$ given by \eqref{eq:cltcoeff} and
\beq{eq:classicalB}
\CB(x)=\mu^x\big[(\lambda_0\CL_c\Phi+\lambda_1\CL_{xy}\Theta+\lambda_2\CL_c\Xi)^x\big].
\eeq
\end{prop}
\begin{proof}
By \thmref{thm:Poisson} in case (I) and \thmref{thm:harris} in case (II), we have $\bar F_\Phi\in C^2$, and $\Xi$ solves \eqref{eq:secondPoisson} in $C^2$ with \eqref{Phi-est} for $m$ and $\theta$. Under the uniform bounds at the start of \secref{sec:clt}, $\bar F_\Phi$ and $G$ are bounded with bounded, uniformly continuous first derivatives. Define
\beq{eq:Zcorrect}
\wdt Z_t^\e=Z_t^\e+\eta_\e^{-1}\big[\frac{\al_\e^2}{\ga_\e}(\Phi(X_t^\e,Y_t^\e)-\Phi(x_0,y_0))+\al_\e^2(\Xi(X_t^\e,Y_t^\e)-\Xi(x_0,y_0))\big],
\eeq
where the first term inside the brackets vanishes when $H=0$. If $H\not\equiv0$, then $\eta_\e\geq\al_\e/\ga_\e$, so $\al_\e^2/(\ga_\e\eta_\e)\leq\al_\e$ and $\al_\e^2/\eta_\e\leq\al_\e\ga_\e$. If $H=0$, then $\eta_\e\geq\al_\e$ and $\al_\e^2/\eta_\e\leq\al_\e$. By \eqref{eq:Zcorrect} and \eqref{Phi-est}, we therefore have $|\wdt Z_t^\e-Z_t^\e|\leq C\al_\e(1+|Y_t^\e|)^m$, and \eqref{eq:prelimitmom} with $q=2m$ yields
\beq{eq:Zclose}
\EE\sup_{t\leq T}|\wdt Z_t^\e-Z_t^\e|^2\leq C_T\al_\e^2(1+\al_\e^{-4m/p})\to0,
\qquad \sup_{t\leq T}\EE|\wdt Z_t^\e-Z_t^\e|^r\leq C_T\al_\e^r
\eeq
for every $r\geq2$ satisfying $rm\leq p$.

\proofstep{Step 1. The equation for $\wdt Z^\e$} Since $\Phi,\Xi\in C^2$, $\CL_0\Phi=-H$ and \eqref{eq:secondPoisson} holds, \eqref{eq:devdecomp} applies in both cases. By \eqref{eq:Zcorrect}, its left-hand side equals $\eta_\e d\wdt Z_t^\e$. Let $\Ga_t^\e$ be as in \eqref{eq:ACdef}. When $H=0$, let
$\CR_0^\e:=\eta_\e^{-1}r_0^\e$, $\CR_1^\e:=\eta_\e^{-1}r_1^\e$ and $\CR_2^\e:=0$. When $H\not\equiv0$, let $\CR_0^\e:=\eta_\e^{-1}(r_0^\e+\al_\e\CL_{xy}\Xi)$, $\CR_1^\e:=\eta_\e^{-1}(r_1^\e+\al_\e\partial_y\Xi\,\sg_1)$ and $\CR_2^\e:=\eta_\e^{-1}\al_\e\partial_y\Xi\,\sg_2$. Dividing \eqref{eq:devdecomp} by $\eta_\e$, we obtain in both cases
\beq{Zdec}
\begin{split}
d\wdt Z_t^\e&=\Big[\frac{\bar F_\Phi(X_t^\e)-\bar F_\Phi(\bar X_t)}{\eta_\e}+\lambda_{0,\e}\CL_c\Phi+\lambda_{1,\e}\CL_{xy}\Theta+\lambda_{2,\e}\CL_c\Xi+\CR_0^\e\Big]dt\\
&\quad+\big[\Ga_t^\e+\lambda_{1,\e}\partial_y\Theta\,\sg_1+\CR_1^\e\big]dW_t^1
+\big[\lambda_{1,\e}\partial_y\Theta\,\sg_2+\CR_2^\e\big]dW_t^2,
\end{split}
\eeq
where $\Phi,\Theta,\Xi$ and their derivatives are evaluated at $(X_t^\e,Y_t^\e)$. 
For the rest of this section, let $\dl_\e:=\al_\e$ in case (a) and $\dl_\e:=\al_\e/\ga_\e+\al_\e+\ga_\e$ in case (b). Since $G=G(x)$ is bounded in this step, \eqref{eq:slowgrowth}, \eqref{Phi-est}, and (when $H\not\equiv0$) the bound $\al_\e/\eta_\e\leq\ga_\e$ imply
\beq{eq:Rbound}
|\CR_0^\e(x,y)|\leq C\dl_\e (1+|y|)^{m_1},\qquad |\CR_1^\e|+|\CR_2^\e|\leq C\dl_\e (1+|y|)^{m+2\theta},
\eeq
where $\dl_\e\to0$ as $\e\to0$ and $|\lambda_{i,\e}|\leq1$.

Equation \eqref{Zdec} has the form \eqref{eq:commonclt} with
\begin{align*}
\CB^\e&=\lambda_{0,\e}\CL_c\Phi+\lambda_{1,\e}\CL_{xy}\Theta+\lambda_{2,\e}\CL_c\Xi+\CR_0^\e,\quad 
S_i^\e=\lambda_{1,\e}\partial_y\Theta\,\sg_i+\CR_i^\e,\qquad i=1,2.
\end{align*}
By \eqref{eq:Rbound} and \eqref{Phi-est}, these coefficients satisfy \eqref{eq:commonbound} and converge locally uniformly as $\e\to0$ to $\CB^*=\lambda_0\CL_c\Phi+\lambda_1\CL_{xy}\Theta+\lambda_2\CL_c\Xi$ and $S_i^*=\lambda_1\partial_y\Theta\,\sg_i$.
For the exponent $r$ in \lemref{lem:commonclt}, we have $rm\leq rm_1\leq p$, so \eqref{eq:Zclose} implies \eqref{eq:commonclose}. Because \eqref{eq:commonavg} matches \eqref{eq:cltcoeff} and \eqref{eq:classicalB}, \lemref{lem:commonclt} yields \eqref{eq:cltconv} whenever the constants are uniform in $x$.

\proofstep{Step 2. Localization} We use $\chi_R$ from Step 3 of the proof of \thmref{thm:conv}, chosen constant outside a larger ball. Since $\CL_{c_R}\Phi_R=(\CL_c\Phi)(\chi_R(x),y)$, the source in \eqref{eq:secondPoisson} is composed with $\chi_R$ in $x$. Thus, $\Xi_R(x,y)=\Xi(\chi_R(x),y)$ and $\bar F_{\Phi,R}=\bar F_\Phi\circ\chi_R$. The derivatives of $G_R$ and $\bar F_{\Phi,R}$ are continuous and compactly supported, hence bounded and uniformly continuous. Thus, \lemref{lem:commonclt} applies. Construct $(\bar X^R,Z^R)$ with the same Brownian motions $W^1,W^2,\wdt W$ for all $R$. The coefficients agree on $\{|x|<R\}$, so pathwise uniqueness implies $(\bar X^R,Z^R)=(\bar X,Z)$ up to the exit time of $\bar X$ from this ball. Letting $R\to\infty$ and using nonexplosion of $\bar X$, we obtain the unique global solution $Z$ of \eqref{clt-lim}.

Let $R>|x_0|+1$, $\Omega_R:=\{\sup_{t\leq T}|\bar X_t|<R-1\}$ and $Z^{\e,R}:=(X^{\e,R}-\bar X^R)/\eta_\e$. On $\Omega_R$, $(\bar X^R,Z^R)=(\bar X,Z)$ on $[0,T]$. We have $X_t^{\e,R}=X_t^\e$ for $t\leq\tau_R^\e:=\inf\{s\geq0:|X_s^\e|\geq R\}$. On $\Omega_R\cap\{\tau_R^\e<T\}$, $|X_{\tau_R^\e}^{\e,R}|=R$ and $|\bar X_{\tau_R^\e}^R|<R-1$, so $\eta_\e|Z_{\tau_R^\e}^{\e,R}|\geq1$. On $\Omega_R\cap\{\tau_R^\e\geq T\}$, $(\bar X,Z^\e)=(\bar X^R,Z^{\e,R})$ on $[0,T]$. Thus, for every bounded continuous functional $\phi$ on path space,
\begin{align*}&
|\EE\phi(\bar X,Z^\e,W)-\EE\phi(\bar X,Z,W)|\\
& \leq |\EE\phi(\bar X^R,Z^{\e,R},W)-\EE\phi(\bar X^R,Z^R,W)|+2\|\phi\|_\infty\big(2\PP(\Omega_R^c)+\PP(\eta_\e\sup_{t\leq T}|Z_t^{\e,R}|\geq1)\big).
\end{align*}
For fixed $R$, the first term tends to zero as $\e\to0$ by Step 1, and the last probability does so by tightness of $Z^{\e,R}$ and $\eta_\e\to0$. Letting $R\to\infty$ and using nonexplosion of $\bar X$, we obtain \eqref{eq:cltconv}.
\end{proof}

\subsection{The perturbed frozen generator}\label{sec:proofresponse}
The perturbed generator \eqref{eq:pertgen} allows us to work with $M_h$ and $\Phi_h^z$ in \eqref{eq:pertavg} without solving \eqref{eq:secondPoisson}.
\begin{lem}\label{lem:P3}
Suppose that one of the following two conditions holds:
\begin{enumerate}
\item Case (I) and \assmref{as:c} hold, and $F\in\CH_m^\dini$.
\item Case (II) holds, and $c(x,y)=Bc_0(x,y)$, where $c_0\in C^2$, the functions $c_0,\nabla c_0,\nabla^2c_0$ are bounded on $\{|x|\leq R\}\times\rr^{d_2}$, and $\nabla^2c_0$ is uniformly continuous on $\{|x|\leq R\}\times\rr^{d_2}$ for every $R>0$. Moreover, $F\in C^2$ satisfies $|\nabla^jF(x,y)|\leq C_R(1+|y|)^{m_0}$ for $j=0,1,2$.
\end{enumerate}
Then, for every $R>0$, there exists $z_R>0$ such that $\CL^{x,z}$ admits a unique invariant probability measure $\mu^{x,z}$ for $x$ in a neighborhood of $\{|x|\leq R\}$ and $|z|\leq z_R$, with $\sup_{|x|\leq R,|z|\leq z_R}\mu^{x,z}((1+|y|)^p)<\infty$. Furthermore, $M_F$ and $M_H$ belong to $C^2$ in $(x,z)$, and the solutions $\Phi_F^z$ and $\Phi_H^z$ in \eqref{eq:pertavg} exist, with derivatives in $(x,y)$ up to order two that are continuous in $(x,y,z)$ and satisfy \eqref{Phi-est} uniformly for $|x|\leq R$ and $|z|\leq z_R$. Finally, the solution $Y^{x,z,y}$ of the frozen equation with generator $\CL^{x,z}$ and initial state $y$ does not explode, and $\EE\sup_{t\leq T}(1+|Y_t^{x,z,y}|)^p\leq C_{R,T}(1+|y|)^p$ for every $T>0$, $|x|\leq R$, and $|z|\leq z_R$.
\end{lem}
\begin{proof}
In case (1), fix $R>0$ and define
\bed
C_{R+1}^*:=\sup_{|x|\leq R+1,\,y}\|\partial_yc(x,y)\|.
\eed
By \eqref{eq:contraction}, we may choose $z_R>0$ small enough that
\bed
\mu_1+4z_R\Lambda_+C_{R+1}^*<-(d_2+p-2)\mu_0^2\Lambda_+.
\eed
Let $\phi_R\in C_c^\infty(\rr^{d_1})$ satisfy $0\leq\phi_R\leq1$, $\phi_R=1$ on a neighborhood of $\{|x|\leq R\}$, and $\phi_R(x)=0$ for $|x|\geq R+1$, and let $\rho_R\in C^\infty(\rr)$ have bounded derivatives with $\rho_R(z)=z$ for $|z|\leq z_R$ and $|\rho_R|\leq2z_R$. Then, $|\phi_R(x)x|\leq R+1$. Defining
\bed
\wdh b(x,z,y):=b(\phi_R(x)x,y)+\rho_R(z)c(\phi_R(x)x,y),\qquad \wdh\sg(x,z,y):=\sg(\phi_R(x)x,y),
\eed
we have, for all $(x,z,y)$,
\bed
\Lambda_{\max}\big\{Q\partial_y\wdh b+(\partial_y\wdh b)^\top Q\big\}
\leq\mu_1+2|\rho_R(z)|\Lambda_+C_{R+1}^*\leq\mu_1+4z_R\Lambda_+C_{R+1}^*.
\eed
Since \eqref{eq:contraction} involves only derivatives in $y$, it holds for $\wdh b,\wdh\sg$ with parameter $(x,z)$ and the same $p,Q,\mu_0$. Where $\phi_R(x)x=x$ and $\rho_R(z)=z$, the additional derivatives are $\partial_z\wdh b=c$, $\partial_z\nabla_{x,y}\wdh b=\nabla_{x,y}c$ and $\partial_{zz}\wdh b=0$. These satisfy the first bound in \eqref{eq:coefgrowth} by \assmref{as:c} and \eqref{eq:slowgrowth}. By the mean value theorem,
\bed
|\nabla_{x,y}c(x,y)-\nabla_{x,y}c(x,y')|\leq C_{R+1}(1+|y|+|y'|)^\theta|y-y'|,
\eed
so \eqref{eq:coefgrowth} and \eqref{eq:hclass} hold for the parameter $(x,z)$ with modulus $\dini(r)+r$, which satisfies \eqref{eq:dini}. By the chain rule and boundedness of the derivatives of $x\mapsto\phi_R(x)x$ and $\rho_R$, these estimates extend to all $(x,z)$. Since $\wdh b=b+zc$ and $\wdh\sg=\sg$ for $x$ in a neighborhood of $\{|x|\leq R\}$ and $|z|\leq z_R$, applying \thmref{thm:Poisson} with parameter $(x,z)$ shows that $M_F,M_H\in C^2$ and that $\Phi_F^z,\Phi_H^z$ are $C^2$ in $(x,z,y)$ and satisfy \eqref{Phi-est} uniformly over this set. The final claim follows from \eqref{mom-unif}.

In case (2), the frozen equation with generator $\CL^{x,z}$ is \eqref{eq:kalman} with $f$ replaced by $f+zc_0$. Fix $R>0$. For any $z_R>0$, all $|x|\leq R$ and $|z|\leq z_R$, we have
\begin{align*}
2y^\top Q(Ay+B(f+zc_0)(x,y))&\leq-\kappa_R|y|^2+C_R+2|z|\|QB\|\|c_0\|_{\infty,R}|y|\\
&\leq-\half\kappa_R|y|^2+C_R+2z_R^2\|QB\|^2\|c_0\|_{\infty,R}^2/\kappa_R.
\end{align*}
On compact $(x,z)$-sets, the first two derivatives of $f+zc_0$ in $(x,z,y)$ are bounded, and the second derivatives are uniformly continuous. Indeed, the derivatives involving $z$ are $c_0$, $\nabla c_0$ or zero. Since $(A,B)$ is independent of $z$, \thmref{thm:harris} with parameter $(x,z)$ yields \eqref{eq:pertavg}, \eqref{eq:harrisbound} for $k>m_0\geq0$, and joint continuity of the derivatives in $(x,z,y)$. Taking $k=m-1$ yields \eqref{Phi-est} with $\theta=0$, and the moment estimates hold for all $p$.
\end{proof}
By \lemref{lem:unique} and centering, $\Phi_H^0=\Phi$ and $\Phi_F^0=\Upsilon$. Thus, $\Theta=\Phi_F^0$ when $H=0$ and $\Theta=\Phi_H^0$ otherwise.
\begin{prop}\label{prop:cltpert}
Suppose that one of the two cases of \lemref{lem:P3} holds, and let $G(x,y)=G(x)\in C^1$. Assume that case (a) or case (b) holds, that $\lambda_{i,\e}\to\lambda_i$ as $\e\to0$ for $i=0,1,2$, and that the solution of \eqref{eq:averaged} does not explode. Then, \eqref{eq:cltconv} holds for every $T>0$, where $Z$ solves \eqref{clt-lim} with $S_i$ and $\Sg_\perp$ given by \eqref{eq:cltcoeff} and
\beq{eq:responseB}
\CB(x)=\lambda_0\partial_zM_H(x,0)+\lambda_1\overline{\CL_{xy}\Theta}(x)+\lambda_2\big(\partial_zM_F(x,0)+\tfrac{\ell_2}{2}\partial_z^2M_H(x,0)\big).
\eeq
If the hypotheses of \propref{prop:cltclassical} also hold, then \eqref{eq:classicalB} and \eqref{eq:responseB} define the same function $\CB$.
\end{prop}
\begin{proof}
For $h=F,H$, the equation $\CL_0\Phi_h^0=-(h-M_h(x,0))$ implies
\beq{eq:exactresponse}
M_h(x,z)-M_h(x,0)=z\mu^{x,z}[(\CL_c\Phi_h^0)^x].
\eeq
Indeed, since $\CL^{x,z}=\CL^x+z\CL_c$ by \eqref{eq:pertgen}, we have $\CL^{x,z}\Phi_h^0=-(h-M_h(x,0))+z\CL_c\Phi_h^0$. By \eqref{eq:slowgrowth} and \eqref{Phi-est}, $|\CL_c\Phi_h^0|\leq|c||\partial_y\Phi_h^0|\leq C_R(1+|y|)^m$,
so $|\CL^{x,z}\Phi_h^0|\leq C_R(1+|y|)^m$. Let $Y$ be the stationary solution of the frozen equation with generator $\CL^{x,z}$ and $Y_0\sim\mu^{x,z}$, and let $\tau_N:=\inf\{t\geq0:|Y_t|\geq N\}$. By It\^o's formula, $\EE\Phi_h^0(x,Y_{t\wedge\tau_N})-\EE\Phi_h^0(x,Y_0)=\EE\int_0^{t\wedge\tau_N}\CL^{x,z}\Phi_h^0(x,Y_s)ds$.
Since $|\Phi_h^0|+|\CL^{x,z}\Phi_h^0|\leq C_R(1+|y|)^m$ and $m<p$, \lemref{lem:P3} permits dominated convergence as $N\to\infty$. By stationarity, $0=t\mu^{x,z}(\CL^{x,z}\Phi_h^0(x,\cdot))=t[-(M_h(x,z)-M_h(x,0))+z\mu^{x,z}[(\CL_c\Phi_h^0)^x]]$, proving \eqref{eq:exactresponse}.

For $(x_n,z_n)\to(x,0)$, the uniform moment estimate in \lemref{lem:P3} implies tightness of $(\mu^{x_n,z_n})$. For $\phi\in C_c^\infty(\rr^{d_2})$, we have $\int\CL^{x_n,z_n}\phi\,d\mu^{x_n,z_n}=0$ and $\CL^{x_n,z_n}\phi\to\CL^x\phi$ uniformly as $n\to\infty$. Thus, every weak limit $\nu$ satisfies $\int\CL^x\phi\,d\nu=0$, so $\nu=\mu^x$ by \lemref{lem:invariance}. Since $\CL_c\Phi_h^0$ is continuous with $|\CL_c\Phi_h^0|\leq C_R(1+|y|)^m$ and $m<p$, uniform integrability yields $\mu^{x_n,z_n}[(\CL_c\Phi_h^0)^{x_n}]\to\overline{\CL_c\Phi_h^0}(x)$ as $n\to\infty$. Dividing \eqref{eq:exactresponse} by $z$ and letting $z\to0$, we obtain
\beq{eq:firstresponse}
\partial_zM_h(x,0)=\overline{\CL_c\Phi_h^0}(x),\qquad h=F,H.
\eeq
In particular, $M_H(x,0)=0$ and $\partial_zM_H(x,0)=\overline{\CL_c\Phi}(x)$, so $\bar F_\Phi(x)=M_F(x,0)+\ell_2\partial_zM_H(x,0)$ belongs to $C^1$ since $M_F,M_H\in C^2$.

Under the additional hypotheses of \propref{prop:cltclassical}, the functions $\Phi$ and $\Theta$ in both propositions have the same $y$-derivatives by \lemref{lem:unique}. If $H\not\equiv0$, the argument for \eqref{eq:exactresponse} applied to $\Xi$ yields, for $z\ne0$,
\begin{align*}
z\mu^{x,z}[(\CL_c\Xi)^x]&=\mu^{x,z}[(F+\ell_2 \CL_c\Phi)^x]-\bar F_\Phi(x)\\
&=M_F(x,z)-M_F(x,0)+\ell_2\Big(\frac{M_H(x,z)}{z}-\partial_zM_H(x,0)\Big),
\end{align*}
where we used $\bar F_\Phi(x)=M_F(x,0)+\ell_2\partial_zM_H(x,0)$ and $\mu^{x,z}[(\CL_c\Phi)^x]=M_H(x,z)/z$ by \eqref{eq:exactresponse} with $h=H$. Since $M_H(x,0)=0$ and $M_H\in C^2$, Taylor's formula yields $(M_H(x,z)-z\partial_zM_H(x,0))/z^2\to\half\partial_z^2M_H(x,0)$ as $z\to0$. Moreover, $\mu^{x,z}[(\CL_c\Xi)^x]\to\overline{\CL_c\Xi}(x)$ as $z\to0$ by the same uniform integrability argument. Dividing by $z$ and letting $z\to0$, we obtain
\beq{eq:equivresponse}
\overline{\CL_c\Xi}(x)=\partial_z M_F(x,0)+\tfrac{\ell_2}{2}\partial_z^2M_H(x,0).
\eeq
If $H=0$, then $\Xi-\Phi_F^0$ depends only on $x$ by \lemref{lem:unique}, and \eqref{eq:firstresponse} for $h=F$ yields $\overline{\CL_c\Xi}(x)=\partial_zM_F(x,0)$. Hence, \eqref{eq:responseB} agrees with \eqref{eq:classicalB} whenever both propositions apply.

\proofstep{Step 1. Taylor expansion of the averaged drift} As in \secref{sec:pertmain}, let $z_\e:=\al_\e^2/\beta_\e\to0$ and $M_\e(x)=M_F(x,z_\e)+\ga_\e^{-1}M_H(x,z_\e)$, where the second term vanishes if $H=0$ and $z_\e/\ga_\e=\al_\e^2/(\beta_\e\ga_\e)\to\ell_2$ if $H\not\equiv0$. We define
\begin{align*}
\Dl_F(x,z)&:=\int_0^1(\partial_z M_F(x,sz)-\partial_z M_F(x,0))ds,\\
\Dl_H(x,z)&:=\int_0^1(1-s)(\partial_z^2 M_H(x,sz)-\partial_z^2 M_H(x,0))ds.
\end{align*}
By Taylor's formula with integral remainder, we have
\begin{align*}
M_F(x,z_\e)&=M_F(x,0)+z_\e\partial_zM_F(x,0)+z_\e \Dl_F(x,z_\e),\\
M_H(x,z_\e)&=z_\e\partial_zM_H(x,0)+\half z_\e^2\partial_z^2M_H(x,0)+z_\e^2\Dl_H(x,z_\e).
\end{align*}
Both $\Dl_F(x,z_\e)$ and $\Dl_H(x,z_\e)$ converge to zero as $\e\to0$, uniformly for $x$ in compact sets. When $H\not\equiv0$, we define
\bed
\Dl_\e^*:=\lambda_{2,\e}\bigg(\Dl_F(\cdot,z_\e)+\half\Big(\frac{\al_\e^2}{\beta_\e\ga_\e}-\ell_2\Big)\partial_z^2M_H(\cdot,0)+\frac{\al_\e^2}{\beta_\e\ga_\e}\Dl_H(\cdot,z_\e)\bigg).
\eed
Then, since $\bar F_\Phi=M_F(\cdot,0)+\ell_2\partial_zM_H(\cdot,0)$, $\lambda_{0,\e}=\eta_\e^{-1}(z_\e/\ga_\e-\ell_2)$ and $\lambda_{2,\e}=z_\e/\eta_\e$, the two expansions yield 
\beq{eq:respexpand}
\eta_\e^{-1}(M_\e-\bar F_\Phi)
=\lambda_{0,\e}\partial_zM_H(\cdot,0)+\lambda_{2,\e}\big(\partial_zM_F(\cdot,0)+\tfrac{\ell_2}{2}\partial_z^2M_H(\cdot,0)\big)+\Dl_\e^*.
\eeq
When $H=0$, \eqref{eq:respexpand} holds with $M_H=0$ and $\Dl_\e^*:=\lambda_{2,\e}\Dl_F(\cdot,z_\e)$. Since $|\lambda_{i,\e}|\leq1$, we have $\Dl_\e^*\to0$ uniformly on compact sets as $\e\to0$.

\proofstep{Step 2. The equation for $\wdt Z^\e$} Fix $R>|x_0|+1$. For the truncation $\chi_R$ in Step 3 of the proof of \thmref{thm:conv}, choose $R'$ with $|\chi_R(x)|\leq R'$ for all $x$. For $|z|\leq z_{R'}$, the truncated generator and sources are $\CL^{\chi_R(x),z}$ and $h(\chi_R(x),y)$, $h=F,H$. Thus, the corresponding functions in \eqref{eq:pertavg} are $M_h(\chi_R(x),z)$ and $\Phi_h^z(\chi_R(x),y)$. For this fixed $R$, $z_\e\leq z_{R'}$ for all sufficiently small $\e$. Hence, the estimates of \lemref{lem:P3} are uniform in $x$ for the truncated system, and $\Dl_\e^*\to0$ uniformly in $x$ as $\e\to0$. We suppress the truncation index in the following calculation. Define
\beq{eq:Zpert}
\wdt Z_t^\e=Z_t^\e+\eta_\e^{-1}\Big[\frac{\al_\e^2}{\ga_\e}(\Phi_\e(X_t^\e,Y_t^\e)-\Phi_\e(x_0,y_0))+\al_\e^2(\Upsilon_\e(X_t^\e,Y_t^\e)-\Upsilon_\e(x_0,y_0))\Big],
\eeq
where $\Phi_\e=0$ and $\CL_H=0$ when $H=0$. We define the remainders
\begin{align*}
\CR_0^\e:=\eta_\e^{-1}\big(\frac{\al_\e^2}{\ga_\e^2}\CL_H\Phi_\e+\frac{\al_\e^2}{\ga_\e}\CL_H\Upsilon_\e+\frac{\al_\e^2}{\ga_\e}\CL_F\Phi_\e+\al_\e^2 \CL_F\Upsilon_\e\big),\;\, \CR_1^\e:=\eta_\e^{-1}(\frac{\al_\e^2}{\ga_\e}\partial_x\Phi_\e+\al_\e^2\partial_x\Upsilon_\e)G.
\end{align*}
Dividing \eqref{eq:pertdev} by $\eta_\e$ and using \eqref{Z-def} and \eqref{eq:Zpert}, we have
\beqa{eq:pertdecomp}
d\wdt Z_t^\e\ad=\Big[\frac{\bar F_\Phi(X_t^\e)-\bar F_\Phi(\bar X_t)}{\eta_\e}+\eta_\e^{-1}(M_\e-\bar F_\Phi)(X_t^\e)+\eta_\e^{-1}\big(\frac{\al_\e}{\ga_\e}\CL_{xy}\Phi_\e+\al_\e \CL_{xy}\Upsilon_\e\big)+\CR_0^\e\Big]dt\\
\aad +\Big[\Ga_t^\e+\eta_\e^{-1}(\frac{\al_\e}{\ga_\e}\partial_y\Phi_\e+\al_\e\partial_y\Upsilon_\e)\sg_1+\CR_1^\e\Big]dW_t^1+\eta_\e^{-1}(\frac{\al_\e}{\ga_\e}\partial_y\Phi_\e+\al_\e\partial_y\Upsilon_\e)\sg_2dW_t^2,
\eeqa
where $\Ga_t^\e$ is defined in \eqref{eq:ACdef} and the functions $\Phi_\e,\Upsilon_\e$ and their derivatives are evaluated at $(X_t^\e,Y_t^\e)$.

If $H\not\equiv0$, then $\al_\e/\eta_\e\leq\ga_\e$, $\al_\e^2/(\ga_\e^2\eta_\e)\leq \al_\e/\ga_\e$, $\al_\e^2/(\ga_\e\eta_\e)\leq\al_\e$, and $\al_\e^2/\eta_\e\leq\al_\e\ga_\e$. If $H=0$, then $\al_\e^2/\eta_\e\leq\al_\e$. Since $G$ is bounded, \eqref{eq:slowgrowth} and \eqref{Phi-est} yield
\begin{align*}
&|\CL_H\Phi_h^z|+|\CL_F\Phi_h^z| \leq C\big[(1+|y|)^{2m+2\theta}+(1+|y|)^{m+4\theta}\big]\leq C(1+|y|)^{m_1},\\
&|\CL_{xy}\Phi_h^z|+|\partial_x\Phi_h^z G| \leq C(1+|y|)^{m+2\theta},\qquad |\partial_y\Phi_h^z\sg_i| \leq C(1+|y|)^m.
\end{align*}
By the definition of $\dl_\e$ in \secref{sec:classical}, the prefactors of the nonzero terms in $\CR_0^\e$ and $\CR_1^\e$ are bounded by $C\dl_\e$. Thus, we obtain $|\CR_0^\e|\leq C\dl_\e(1+|y|)^{m_1}$ and $|\CR_1^\e|\leq C\dl_\e(1+|y|)^{m+2\theta}$.
When $H\not\equiv0$, the terms $\al_\e\CL_{xy}\Upsilon_\e/\eta_\e$ and $\al_\e\partial_y\Upsilon_\e\sg_i/\eta_\e$ are bounded by $C\ga_\e(1+|y|)^{m+2\theta}$ and tend to zero locally uniformly as $\e\to0$. When $H=0$, their prefactor is $\al_\e/\eta_\e=\lambda_{1,\e}$. In \eqref{eq:Zpert}, the first term inside the brackets vanishes for $H=0$ and $\al_\e^2/(\ga_\e\eta_\e)\leq\al_\e$ otherwise. Since $\al_\e^2/\eta_\e\leq C\al_\e$ in both cases, we have $|\wdt Z_t^\e-Z_t^\e|\leq C\al_\e(1+|Y_t^\e|)^m$. Thus, \eqref{eq:prelimitmom} yields both estimates in \eqref{eq:Zclose} for $r\geq2$ with $rm\leq p$.
\proofstep{Step 3. Identification and localization} We define $\CR_2^\e:=0_{d_1\times n_2}$ and apply \lemref{lem:commonclt} to \eqref{eq:pertdecomp} with
\begin{align*}
\CB^\e&=\eta_\e^{-1}(M_\e-\bar F_\Phi)+\eta_\e^{-1}(\frac{\al_\e}{\ga_\e}\CL_{xy}\Phi_\e+\al_\e \CL_{xy}\Upsilon_\e)+\CR_0^\e,\\
S_i^\e&=\eta_\e^{-1}(\frac{\al_\e}{\ga_\e}\partial_y\Phi_\e+\al_\e\partial_y\Upsilon_\e)\sg_i+\CR_i^\e,\qquad i=1,2.
\end{align*}
By \eqref{eq:respexpand} and Step 2, \eqref{eq:commonbound} and \eqref{eq:commonclose} hold. When $H\not\equiv0$, we have $\al_\e/(\ga_\e\eta_\e)=\lambda_{1,\e}$. For $h=F,H$, \lemref{lem:P3} yields $\CL_{xy}\Phi_h^{z_\e}\to\CL_{xy}\Phi_h^0$ and $\partial_y\Phi_h^{z_\e}\,\sg_i\to\partial_y\Phi_h^0\,\sg_i$ locally uniformly in $(x,y)$ as $\e\to0$.
By Step 2, $\CR_0^\e$ and $\CR_1^\e$ tend to zero locally uniformly as $\e\to0$. Thus, by \eqref{eq:respexpand}, we obtain the locally uniform limits
\bed
\CB^*=\lambda_0\partial_zM_H(x,0)+\lambda_2\big(\partial_zM_F(x,0)+\tfrac{\ell_2}{2}\partial_z^2M_H(x,0)\big)+\lambda_1\CL_{xy}\Theta,\qquad S_i^*=\lambda_1\partial_y\Theta\,\sg_i.
\eed
Thus, \lemref{lem:commonclt} yields \eqref{eq:cltconv} with $\CB$ as in \eqref{eq:responseB} and $S_i,\Sg_\perp$ as in \eqref{eq:cltcoeff} whenever the constants are uniform in $x$. Its proof also establishes \eqref{eq:strongrate} for the truncated system.

On $\{|x|<R\}$, we have $\chi_R(x)=x$ and $\nabla\chi_R(x)=I$. Hence, all limiting coefficients agree there, including $\nabla\bar F_\Phi$ and $\CL_{xy}\Theta$. By Step 2 of the proof of \propref{prop:cltclassical}, for $\Omega_R=\{\sup_{t\leq T}|\bar X_t|<R-1\}$ and any bounded continuous functional $\phi$, we have
\bed
|\EE\phi(\bar X,Z^\e,W)-\EE\phi(\bar X^R,Z^{\e,R},W)|\leq2\|\phi\|_\infty\big(\PP(\Omega_R^c)+\PP(\eta_\e\sup_{t\leq T}|Z_t^{\e,R}|\geq1)\big),
\eed
while $|\EE\phi(\bar X,Z,W)-\EE\phi(\bar X^R,Z^R,W)|\leq2\|\phi\|_\infty\PP(\Omega_R^c)$. For fixed $R$, \lemref{lem:commonclt} yields convergence of the truncated processes and tightness of $Z^{\e,R}$. Letting $\e\to0$ and then $R\to\infty$, we obtain \eqref{eq:cltconv} by nonexplosion of $\bar X$.
\end{proof}

\begin{proof}[Proof of \thmref{thm:clt}]
By hypothesis, case (I) holds and $F\in\CH_m^\dini$. If $\ell_2=0$, the source in \eqref{eq:secondPoisson} before centering is $F$, so \propref{prop:cltclassical} applies with $\Xi=-u_F=\Upsilon$, and \eqref{eq:classicalB} reduces to \eqref{eq:mainB}. If $\ell_2>0$, case (b) and \assmref{as:c} hold. Hence, case (1) of \lemref{lem:P3} and \propref{prop:cltpert} apply. By uniqueness in \thmref{thm:Poisson}, $\Phi_H^0=\Phi$ and $\Phi_F^0=\Upsilon$. Thus, by \eqref{eq:firstresponse}, $\partial_zM_H(x,0)=\overline{\CL_c\Phi}(x)$ and $\partial_zM_F(x,0)=\overline{\CL_c\Upsilon}(x)$, so \eqref{eq:responseB} coincides with \eqref{eq:mainB}.
\end{proof}

\section{Examples}\label{sec:examples}

\subsection{A cubic drift of the fast process with a singular invariant measure}
Let $d_1=1$, $d_2=2$, $n_1=n_2=1$, $k\in C_b^\infty(\rr)$, and $s_0,s_1\ne0$. Define $b(x,y):=-k(x)y-|y|^2y$, $\sg_1(x,y):=(s_1,0)^\top$, and $\sg_2(x,y):=(s_0y_1,0)^\top$.
The matrix $a=\diag(s_1^2+s_0^2y_1^2,0)$ is unbounded and has rank one. For $Q=I_2$, we have $QJ+J^\top Q=2J=-2(k(x)+|y|^2)I_2-4yy^\top\leq-2k(x)I_2$ and $|\sum_{i=1}^2w_i\partial_{y_i}\sg_2|=|s_0w_1|$. Thus, $\mu_0=|s_0|$ and $\mu_1\leq-2\inf_x k(x)$. Throughout this example, we assume that $p>22$ and $2\inf_x k(x)>ps_0^2$. Then, $\mu_1<-ps_0^2=-(d_2+p-2)\mu_0^2\Lambda_+$, as required in \eqref{eq:contraction}. The first two derivatives of $b$ grow at most quadratically in $y$, and its second derivatives satisfy \eqref{eq:coefgrowth} with $\theta=2$ and $\dini(r)=r$. Thus, \assmref{as:dini} holds and \thmref{thm:Poisson} applies to $h\in\CH_3^\dini$.

Fix $x$ and set $y=(z,0)$ with $z\in\rr$. The second component of $Y_t=Y_t^{x,y}$ solves $dY_{t,2}=-(k(x)+|Y_t|^2)Y_{t,2}dt$ with $Y_{0,2}=0$, so $Y_{t,2}\equiv0$ and the first component solves
\bed
dY_{t,1}=-\big(k(x)Y_{t,1}+Y_{t,1}^3\big)dt+s_1dW_t^1+s_0Y_{t,1}dW_t^2.
\eed
Let $a_{11}(z):=s_1^2+s_0^2z^2$ and
\bed
U_x(z):=2\int_0^z\frac{k(x)u+u^3}{a_{11}(u)}du=\frac{z^2}{s_0^2}+\Big(\frac{k(x)}{s_0^2}-\frac{s_1^2}{s_0^4}\Big)\ln\frac{a_{11}(z)}{s_1^2}.
\eed
From the scale density $e^{U_x}$ we obtain $\nu^x(dz):=e^{-U_x(z)}a_{11}(z)^{-1}dz/\int_\rr e^{-U_x(u)}a_{11}(u)^{-1}du$ for the normalized speed measure. By uniqueness, $\mu^x=\nu^x\otimes\dl_0$. Writing $\nu^x(\phi(z)):=\int_\rr\phi(z)\nu^x(dz)$, we have $\nu^x(z^j)=0$ for odd $j$ by symmetry. Every moment is a smooth bounded function of $x$. Indeed, $k$ is bounded, and each differentiation of $e^{-U_x(z)}$ in $k$ introduces a factor $-s_0^{-2}\ln(a_{11}(z)/s_1^2)$. The Gaussian factor $e^{-z^2/s_0^2}$ ensures integrability uniformly in $x$.

Let $H_1,c_1,F_1,g_0,g_1\in C_b^\infty(\rr)$ with $\inf g_1>0$, and set
\bea
\ad H:=H_1(x)(k(x)+|y|^2)y_1,\; F:=-x^3+y_1^3F_1(x),\; c:=(c_1(x),0)^\top,\; G:=g_0(x)+y_1^2g_1(x).
\eea
These coefficients satisfy \eqref{eq:slowgrowth} with $m=3$, and $H\in\CH_3^\dini$ with $\dini(r)=r$. By symmetry, $\mu^x(H^x)=0$, and $\Phi(x,y)=H_1(x)y_1$ solves $\CL_0\Phi=-H$. Since \eqref{eq:lyap} holds uniformly in $x$ by \eqref{Lyap} with $q=p$ and $c$ is bounded, $|\CL_cV_p|\leq CV_p$ and $\CL^\e V_p\leq C_\e V_p$ for every $\e>0$. On $\{|Y^\e|\leq N\}$, we have $\CL^\e(1+x^2)=2x(-x^3+F_1 y_1^3+\ga_\e^{-1}H)+|g_0+g_1y_1^2|^2\leq C_{N,\e}(1+x^2)$.
Let $\tau_N,\tau_R^\e$ be as in the proof of \lemref{lem:apriori}. Up to $T\wedge\tau_N\wedge\tau_R^\e$, It\^o's formula and Gronwall's inequality yield $\EE V_p(Y_{T\wedge\tau_N\wedge\tau_R^\e}^\e)\leq V_p(y_0)e^{C_\e T}$ and $\EE(1+|X_{T\wedge\tau_N\wedge\tau_R^\e}^\e|^2)\leq(1+x_0^2)e^{C_{N,\e}T}$. Hence, $\PP(\tau_N\wedge\tau_R^\e\leq T)\leq V_p(y_0)e^{C_\e T}N^{-p}+(1+x_0^2)e^{C_{N,\e}T}(1+R^2)^{-1}$. Letting $R\to\infty$ and then $N\to\infty$ proves nonexplosion.

Applying It\^o's formula to the stationary process gives $\mu^x(\CL^xy_1^2)=0$, so $\mu^x((k(x)+|y|^2)y_1^2)=(s_1^2+s_0^2\nu^x(z^2))/2$. Thus, the effective coefficients in \eqref{eq:effective} are
\begin{align*}
&\bar F_\Phi(x) =-x^3+\ell_2 H_1 c_1+\ell_1 s_1 H_1'\big(g_0+\nu^x(z^2)g_1\big)+\half\ell_1^2H_1H_1'\big(s_1^2+s_0^2\nu^x(z^2)\big),\\
&\bar G_1(x) =g_0+\nu^x(z^2)g_1+\ell_1H_1s_1,\, \bar G_2(x) =0,\, D(x) =\big(\nu^x(z^4)-\nu^x(z^2)^2\big)g_1^2+\ell_1^2H_1^2s_0^2\nu^x(z^2).
\end{align*}
Since $z^2$ is nonconstant under $\nu^x$, we have $\nu^x(z^4)>\nu^x(z^2)^2$ and $D(x)>0$. All terms except $-x^3$ are bounded, so $\CA(1+x^2+w_1^2+w_2^2)\leq C(1+x^2+w_1^2+w_2^2)$. Thus, the limiting system is nonexplosive and well-posed by \propref{prop:wellposed}(1). Since $m=3$, $\theta=2$, and $p>22$ satisfy \eqref{eq:moment}, \eqref{eq:jointconv} follows from \thmref{thm:conv}.

\subsection{A nonconvex kinetic Langevin environment}
Let $d_1=1$, $d_2=2$, $n_1=n_2=1$, and $y=(q,v)$. Let $b_0,b_1,\varrho,T_0>0$, and let $b_2\in C_b^\infty(\rr)$ satisfy $\inf_xb_2(x)>b_0+3b_1/2$. Define $U(x,q)=\tfrac{b_0}{2}q^2+b_1(1+q^2)^{3/4}+b_2(x)\cos q$, and choose $s_1,s_2\ne0$ with $s_1^2+s_2^2=2\varrho T_0$. The frozen equation
\beq{eq:kinetic}
dq_t=v_tdt,\qquad dv_t=-\big(\partial_qU(x,q_t)+\varrho v_t\big)dt+s_1dW_t^1+s_2dW_t^2
\eeq
takes the form \eqref{eq:kalman} with
\bed
A=\begin{pmatrix}0&1\\-b_0&-\varrho\end{pmatrix},\quad B=\begin{pmatrix}0&0\\s_1&s_2\end{pmatrix},\quad
f(x,q,v)=\frac{b_2(x)\sin q-\tfrac{3b_1}{2}q(1+q^2)^{-1/4}}{s_1^2+s_2^2}(s_1,s_2)^\top.
\eed
Since $\Tr A=-\varrho<0$ and $\det A=b_0>0$, $A$ is Hurwitz. The first columns of $B$ and $AB$ are linearly independent, so $(A,B)$ is controllable. Although $f$ is unbounded, $|f(x,q,v)|\leq C(1+|q|^{1/2})$. Its first two derivatives are bounded and $\nabla^2 f$ is uniformly continuous since $q\mapsto q(1+q^2)^{-1/4}$ has three bounded derivatives. For the solution $Q$ of $A^\top Q+QA=-I$, we have $2y^\top Q(Ay+Bf)\leq-|y|^2+C|y|(1+|y|^{1/2})\leq-\half|y|^2+C'$,
so \eqref{eq:matchedlyap} holds. At $(q,v)=(0,0)$, the Jacobian $J$ has an eigenvalue $\Lambda_0=(-\varrho+\sqrt{\varrho^2+4(b_2(x)-b_0-3b_1/2)})/2>0$. For an associated eigenvector $e$, we have $e^\top(QJ+J^\top Q)e=2\Lambda_0e^\top Qe>0$ for every positive definite $Q$. Thus, \eqref{eq:contraction} in \assmref{as:dini} fails in every such norm.

By \thmref{thm:harris}, the unique invariant measure is the Gibbs distribution
\bed
\mu^x(dq\,dv)=\frac{\exp(-(U(x,q)+\half v^2)/T_0)}{\int_{\rr^2}\exp(-(U(x,q')+\half v'^2)/T_0)\,dq'dv'}\,dq\,dv,
\eed
where the denominator is finite since $U(x,q)\geq b_0q^2/2-C$. Indeed, for $\phi\in C_c^\infty(\rr^2)$, integration by parts gives $\int \CL^x\phi\,d\mu^x=0$ because $(v,-\partial_qU)$ is divergence-free and annihilates $U+\half v^2$, while $-\varrho v\partial_v+\varrho T_0\partial_v^2$ is symmetric with respect to the Gaussian factor. The proof of \lemref{lem:invariance} uses only the frozen equation, so it applies to \eqref{eq:kinetic} and proves invariance. In particular, under $\mu^x$, $q$ and $v$ are independent, $v\sim N(0,T_0)$, and $q$ has an even density.

Let $H_1,F_0,F_1,c_1,g\in C_b^\infty(\rr)$ with $\inf_xH_1(x)>0$, and define
\beq{eq:kineticcoeff}
\begin{gathered}
H_0(x,q,v):=\varrho(v^2-T_0)+\partial_qU(x,q)+\varrho v,\\
H:=H_1(x)H_0,\qquad F:=F_0(x)+F_1(x)H_0,\qquad c:=(0,c_1(x)v)^\top,\qquad G:=g(x).
\end{gathered}
\eeq
Since $H_0$ and its first two derivatives are bounded by $C(1+|y|)^2$, \eqref{eq:kineticcoeff} satisfies the growth conditions in case (II) of \secref{sec:general} with $m_0=2$ and $m=4$. From $\CL_0(U+\half v^2)=-\varrho(v^2-T_0)$ and $\CL^xv=-\partial_qU-\varrho v$, we obtain the solution
\bed
\Phi(x,q,v)=H_1(x)\big(U(x,q)-U(x,0)+\half v^2+v\big)
\eed
to $\CL_0\Phi=-H$ with $\Phi(x,0,0)=0$. Since $\mu^x(H^x)=0$, adding a function of $x$ to $\Phi$ leaves \eqref{eq:effective} unchanged.

For the drift in \eqref{eq:effective}, we have
\bed
\bar F(x)=F_0,\quad \overline{\CL_c\Phi}(x)=H_1 c_1 T_0,\quad \overline{\CL_{xy}\Phi}(x)=g s_1 H_1',\quad \overline{\CL_H\Phi}(x)=\varrho H_1 H_1'(T_0^2+T_0).
\eed
For the last identity, $\partial_x\Phi=H_1'(U-U(x,0)+\half v^2+v)+H_1(\partial_xU-\partial_xU(x,0))$. Since $\partial_qU$ is odd and $\partial_x\Phi$ is even in $q$, we have $\overline{\partial_qU\,\partial_x\Phi}(x)=0$. By independence, $\mu^x((\varrho(v^2-T_0)+\varrho v)\phi^x)=0$ for $\phi\in\{U-U(x,0),\partial_xU-\partial_xU(x,0)\}$. The remaining Gaussian moment is $\mu^x(\half v^2\varrho(v^2-T_0)+\varrho v^2)=\varrho(T_0^2+T_0)$. Since $\partial_v\Phi=H_1(v+1)$, we obtain
\bed
\begin{split}
&\bar F_\Phi(x) =F_0+\ell_2 H_1 c_1 T_0+\ell_1 g s_1 H_1'+\ell_1^2\varrho H_1 H_1'(T_0^2+T_0),\\
&\bar G_1(x) =g+\ell_1 H_1s_1,\qquad \bar G_2(x) =\ell_1 H_1s_2,\qquad D(x) =\ell_1^2 H_1^2(s_1^2+s_2^2)T_0.
\end{split}
\eed
The effective coefficients are bounded. By Step 1 of the proof of \thmref{thm:harris}, \eqref{eq:lyap} holds uniformly in $x$, and $\al_\e^2/\beta_\e\to0$ as $\e\to0$. Thus, \lemref{lem:apriori} ensures nonexplosion of \eqref{fast-slow} for small $\e$. For $\ell_1>0$, we have $\bar a_\Phi\geq D>0$, and for $\ell_1=0$, we have $D=0$, $\bar G_1=g$, and $\bar G_2=0$. Thus, \propref{prop:wellposed}(1) and (2), respectively, ensure well-posedness, and \propref{prop:convgen} applies for all $\ell_1,\ell_2\in[0,\infty)$.

In case (b), assume further that $\lambda_{i,\e}\to\lambda_i$ as $\e\to0$ for $i=0,1,2$. Then, $\bar F_\Phi=F_0+\ell_2H_1c_1T_0$. Since $\CL^xq=v$, we have $-\CL_0((U-U(x,0)+\half v^2)/\varrho-q)=v^2-T_0+v$. Also, $\CL_c\Phi=H_1c_1(v^2+v)$. Hence, the function
\bed
\Xi(x,q,v)=F_1(x)\big(U-U(x,0)+\half v^2+v\big)+\ell_2 H_1(x)c_1(x)\big((U-U(x,0)+\half v^2)/\varrho-q\big)
\eed
solves $-\CL_0\Xi=F_1H_0+\ell_2H_1c_1(v^2-T_0+v)=F+\ell_2\CL_c\Phi-\bar F_\Phi$. The source $F+\ell_2\CL_c\Phi$ and its first two derivatives are bounded by $C(1+|y|)^2$. By \lemref{lem:unique}, $\Xi+u_{F+\ell_2\CL_c\Phi}$ depends only on $x$, so $\partial_y\Xi=-\partial_yu_{F+\ell_2\CL_c\Phi}$. Since $\bar F_\Phi$ and $g$ are bounded and smooth, \eqref{eq:averaged} is nonexplosive. By \propref{prop:cltclassical}, \eqref{eq:cltcoeff} and \eqref{eq:classicalB}, we have
\bed
\begin{split}
&\CB(x) =\lambda_0 H_1 c_1 T_0+\lambda_1 g s_1 H_1'+\lambda_2 c_1 T_0\Big(F_1+\frac{\ell_2 H_1 c_1}{\varrho}\Big),\\
&S_i(x) =\lambda_1 H_1s_i,\qquad i=1,2,\qquad \Sg_\perp(x) =\lambda_1^2 H_1^2(s_1^2+s_2^2)T_0.
\end{split}
\eed
When $c_1\ne0$ and $\lambda_0\ne0$, the deviation $\al_\e^2/(\beta_\e\ga_\e)-\ell_2$ contributes $\lambda_0H_1c_1T_0$ to the drift. If $\lambda_1>0$, then $S_1,S_2\ne0$ and $\Sg_\perp>0$, so all three Brownian motions drive $Z$.

\subsection{An example without a regular solution of the second Poisson equation}\label{sec:separation}
Fix $0<\kappa<1$ and consider case (b) of \secref{sec:pertmain} with $\ell_2>0$. Assume that $\lambda_{i,\e}\to\lambda_i$ as $\e\to0$ for $i=0,1,2$. Let $d_1=n_1=n_2=1$, $d_2=2$, $y=(q,v)$, and $s_1,s_2\ne0$ with $s_1^2+s_2^2=2$. Consider the frozen system and coefficients
\bed
\begin{gathered}
dq_t=-q_t\,dt,\qquad dv_t=-v_t\,dt+s_1dW_t^1+s_2dW_t^2,\\
H(q,v):=q+q^2+\chi(q)|q|^{2+\kappa}+v+v^2-1,\qquad c:=(1,0)^\top,\qquad F:=0,\qquad G:=g,
\end{gathered}
\eed
where $g\ne0$ is constant and $\chi\in C_c^\infty(\rr)$ is even with $\chi=1$ near zero. Since $c$ acts in the noiseless $q$-direction, a Girsanov change of measure cannot remove the drift $c/\beta_\e$. The invariant measure is $\mu^x=\dl_0\otimes\nu$ with $\nu=N(0,1)$, so $\mu^x(H)=0$. Since $J=-I_2$, $\sg$ is constant, and $q\mapsto\chi(q)|q|^{2+\kappa}$ belongs to $C^2$ with bounded, $\kappa$-H\"older continuous second derivative (equal to $(2+\kappa)(1+\kappa)|q|^\kappa$ near zero), \assmref{as:dini} holds with $Q=I_2$, $\theta=0$, $\mu_0=0$, $\dini(r)=r^\kappa$, and any $p>8$, while $H,F\in\CH_2^\dini$. Furthermore, \assmref{ass:slow} and \eqref{eq:moment} hold with $m=2$, and \assmref{as:c} holds with $\theta=0$. For every $\e$, the fast equations in \eqref{fast-slow},
\bed
dq_t^\e=(-\al_\e^{-2}q_t^\e+\beta_\e^{-1})dt,\qquad
dv_t^\e=-\al_\e^{-2}v_t^\e dt+\al_\e^{-1}(s_1dW_t^1+s_2dW_t^2),
\eed
are linear and hence global, as is $X_t^\e=x_0+\ga_\e^{-1}\int_0^tH(q_s^\e,v_s^\e)ds+gW_t^1$.

For $\CL^x=-q\partial_q-v\partial_v+\partial_v^2$, the function
\bed
\Phi(q,v)=\int_0^q \frac{r+r^2+\chi(r)|r|^{2+\kappa}}{r}\,dr+v+\half(v^2-1)
\eed
(with the integrand extended continuously at $r=0$) belongs to $C^2$, solves $\CL^x\Phi=-H$, and satisfies $\mu^x(\Phi)=0$ and \eqref{Phi-est} with $m=2$ and $\theta=0$. Near $q=0$ where $\chi=1$,
\beq{eq:sepfirst}
\Phi(q,v)=q+\half q^2+\frac{|q|^{2+\kappa}}{2+\kappa}+v+\half(v^2-1),\qquad
\CL_c\Phi=1+q+\operatorname{sgn}(q)|q|^{1+\kappa},
\eeq
so $\mu^x(\CL_c\Phi)=1$ and $\bar F_\Phi=\ell_2$. If a $C^2$ solution $\Xi$ of \eqref{eq:secondPoisson} satisfies \eqref{Phi-est}, then for fixed $x$, $\Xi_0(q):=\int\Xi(x,q,v)\nu(dv)$ belongs to $C^2$ by dominated convergence. The same polynomial bounds justify Gaussian integration by parts, so $\int(-v\partial_v\Xi+\partial_v^2\Xi)\nu(dv)=0$. By \eqref{eq:secondPoisson} and \eqref{eq:sepfirst}, for $q\ne0$ near zero, we have
$
q\Xi_0'(q)=\ell_2\big(q+\operatorname{sgn}(q)|q|^{1+\kappa}\big)$, that is, $\Xi_0'(q)=\ell_2(1+|q|^\kappa)$, 
whence $\Xi_0'(0)=\ell_2$ by continuity. But $(\Xi_0'(q)-\Xi_0'(0))/q=\ell_2|q|^\kappa/q$ diverges as $q\to0$, contradicting $\Xi_0\in C^2$. Since \eqref{eq:contraction} holds for arbitrarily large $p$, \thmref{thm:Poisson} determines every polynomially growing classical solution $\Phi$ up to a function of $x$. Hence, $\CL_c\Phi$ is independent of this choice.

For $\CL^{x,z}=\CL^x+z\partial_q$ in \eqref{eq:pertgen}, we have $dq_t=(-q_t+z)dt$ and $\mu^{x,z}=\dl_z\otimes\nu$. Thus, $M_F(x,z)=0$ and $M_H(x,z)=z+z^2+|z|^{2+\kappa}$ near zero. Since $\kappa>0$, $\partial_zM_H(x,0)=1$, $\partial_zM_F(x,0)=0$, and $\half\partial_z^2M_H(x,0)=1$.
Since $\CL_{xy}\Phi=0$ and $\partial_v\Phi=1+v$, formulas \eqref{eq:mainB} and \eqref{eq:cltcoeff} give $\CB=\lambda_0+\ell_2\lambda_2$, $S_i=\lambda_1s_i$, and $\Sg_\perp=\lambda_1^2\sum_{i=1}^2s_i^2(\nu((1+v)^2)-\nu(1+v)^2)=2\lambda_1^2$.
As $\bar X_t=x_0+\ell_2t+gW_t^1$ solves \eqref{eq:averaged}, \thmref{thm:clt} yields \eqref{eq:cltconv} with
\beq{eq:seplimit}
dZ_t=(\lambda_0+\ell_2\lambda_2)dt+\lambda_1s_1dW_t^1+\lambda_1s_2dW_t^2+\sqrt{2}\lambda_1d\wdt W_t.
\eeq
For $\ell_2=1$, $\al_\e=\e^2$, $\ga_\e=\e$, and $\beta_\e=\e^3/(1+\e)$, we have $\al_\e/\ga_\e=\e$, $\al_\e^2/(\beta_\e\ga_\e)=1+\e$, and $\al_\e^2/\beta_\e=\e(1+\e)$. By \eqref{eta-choice}, $\eta_\e=\e(1+\e)$, so $\lambda_0=\lambda_1=\lambda_2=1$. Thus, \eqref{eq:seplimit} becomes $dZ_t=2dt+s_1dW_t^1+s_2dW_t^2+\sqrt2d\wdt W_t$. At time one, the martingale part has variance $s_1^2+s_2^2+2=4$ and covariation $s_i$ with $W^i$.

\appendix

\section{Proofs of the estimates for the frozen equation}\label{app:proofs}
We use the notation of \secref{sec:poisson}.
\begin{proof}[Proof of \lemref{lem:lin}]
Let $\varphi(v):=|v|_Q^q$. For $v\ne0$, we have $\nabla\varphi(v)=q|v|_Q^{q-2}Qv$ and $\nabla^2\varphi(v)=q|v|_Q^{q-2}Q+q(q-2)|v|_Q^{q-4}Qvv^\top Q$. At $v=0$, we interpret these formulas by continuity, omitting the second term in the Hessian when $q=2$. By It\^o's formula, $d\varphi(\zeta_t)=\CG_tdt+dM_t$ for a continuous local martingale $M$ and
\bea
\CG\ad=q|\zeta|_Q^{q-2}\zeta^\top Q(\mathbf J\zeta+A)+q |\zeta|_Q^{q-2}\Tr(Q(\mathbf D+K)(\mathbf D+K)^\top)/2\\
\ad\quad+q(q-2) |\zeta|_Q^{q-4}|(\mathbf D+K)^\top Q\zeta|^2/2,
\eea
where we suppress the time argument and use the continuous extension at $\zeta=0$. By \eqref{lin-cond}, $\zeta^\top Q\mathbf J\zeta=\half\zeta^\top(Q\mathbf J+\mathbf J^\top Q)\zeta\leq\half\mu_1|\zeta|^2$, while the Cauchy--Schwarz inequality for the inner product $u^\top Qv$ gives $|\zeta^\top QA|\leq |\zeta|_Q\Lambda_+^{1/2}|A|$. Next, for $\dl\in(0,1]$, we have $(\mathbf D+K)(\mathbf D+K)^\top\leq(1+\dl)\mathbf D\mathbf D^\top+(1+\dl^{-1})KK^\top$. Since every symmetric positive semidefinite $S\in\rr^{d_2\times d_2}$ and $u\in\rr^{d_2}$ satisfy
\beq{bdd-mat}
\begin{split}
\Tr(QS)&=\Tr(Q^{1/2}SQ^{1/2})\leq d_2\Lambda_+\|S\|,\\
u^\top QSQu&=(Q^{1/2}u)^\top Q^{1/2}SQ^{1/2}(Q^{1/2}u)\leq\Lambda_+\|S\|\,u^\top Qu,
\end{split}
\eeq
taking $S=\mathbf D\mathbf D^\top$ and $S=KK^\top$ yields
\begin{alignat*}{2}
\Tr(Q\mathbf D\mathbf D^\top)&\leq d_2\Lambda_+\|\mathbf D\|^2\leq d_2\Lambda_+\mu_0^2|\zeta|^2, &\qquad |\mathbf D^\top Q\zeta|^2&\leq\Lambda_+\|\mathbf D\|^2|\zeta|_Q^2\leq\Lambda_+\mu_0^2|\zeta|^2|\zeta|_Q^2,\\
\Tr(QKK^\top)&\leq d_2\Lambda_+|K|^2, & |K^\top Q\zeta|^2&\leq\Lambda_+|K|^2|\zeta|_Q^2.
\end{alignat*}
Substituting these bounds into $\CG$ gives
\bea
\CG\ad\leq\frac q2|\zeta|_Q^{q-2}\big[\big(\mu_1+(1+\dl)(d_2+q-2)\Lambda_+\mu_0^2\big)|\zeta|^2 \\
\aad +2\Lambda_+^{1/2}|\zeta|_Q|A|+(1+\dl^{-1})(d_2+q-2)\Lambda_+|K|^2\big].
\eea
Choose $\dl\in(0,1]$ such that $\dl(d_2+q-2)\Lambda_+\mu_0^2\leq-\mu_{1,q}/2$, making the coefficient of $|\zeta|^2$ at most $\mu_{1,q}/2<0$. Using $|\zeta|^2\geq |\zeta|_Q^2/\Lambda_+$, the first term on the right-hand side is bounded by $(q\mu_{1,q}/(4\Lambda_+))|\zeta|_Q^q=-2\nu_q |\zeta|_Q^q$. By Young's inequality,
\bed
q|\zeta|_Q^{q-1}\Lambda_+^{1/2}|A|\leq\frac{\nu_q}2|\zeta|_Q^q+C|A|^q,\quad C|\zeta|_Q^{q-2}|K|^2\leq\frac{\nu_q}2|\zeta|_Q^q+C|K|^q
\eed
(where the second bound is trivial when $q=2$), whence $\CG_t\leq-\nu_q\varphi(\zeta_t)+C\big(|A_t|^q+|K_t|^q\big)$. Let $\tau_N:=\inf\{t\geq0:|\zeta_t|\geq N\text{ or }\int_0^t|K_s|^2ds\geq N\}$. Then, the stochastic integral $\int_0^{\cdot\wedge\tau_N}e^{\nu_qs}dM_s$ is a square-integrable martingale. Applying It\^o's formula to $e^{\nu_qt}\varphi(\zeta_t)$ and taking expectations gives
\bea
\EE\big[e^{\nu_q(t\wedge\tau_N)}\varphi(\zeta_{t\wedge\tau_N})\big]\leq\EE\varphi(\zeta_0)+C\int_0^te^{\nu_qs}\big(\EE|A_s|^q+\EE|K_s|^q\big)ds.
\eea
Letting $N\to\infty$ via Fatou's lemma and using $\Lambda_-^{q/2}|\zeta|^q\leq\varphi(\zeta)\leq\Lambda_+^{q/2}|\zeta|^q$ yields \eqref{lin-est}.
\end{proof}
\begin{proof}[Proof of \lemref{lem:mom-Y}]
For $q\geq2$, we have
\beq{CL-V}
\CL^xV_q(y)=\frac q2V_2(y)^{q/2-1}\Big[2y^\top Qb(x,y)+\Tr(a(x,y)Q)+(q-2)\frac{y^\top Qa(x,y)Qy}{V_2(y)}\Big].
\eeq
Fix $q\in[2,p]$ and $|x|\leq R$. By the mean value theorem and \eqref{eq:contraction}, $2y^\top Qb(x,y)=2y^\top Qb(x,0)+\int_0^1y^\top\big(QJ+J^\top Q\big)(x,sy)\,y\,ds\leq\mu_1|y|^2+2\Lambda_+K_R^*|y|$. Applying \eqref{bdd-mat} with $S=a(x,y)$ gives $\Tr(a(x,y)Q)\leq d_2\Lambda_+\|\sg(x,y)\|^2$ and
\bed
y^\top Qa(x,y)Qy\leq\Lambda_+\|\sg(x,y)\|^2\,y^\top Qy\leq\Lambda_+\|\sg(x,y)\|^2V_2(y).
\eed
By \assmref{as:dini}, $\|\sg(x,y)-\sg(x,0)\|\leq\mu_0|y|$. Thus, $\|\sg(x,y)\|^2\leq(K_R^*+\mu_0|y|)^2\leq(1+\dl)\mu_0^2|y|^2+(1+\dl^{-1})(K_R^*)^2$ for $\dl\in(0,1]$. For $\dl(d_2+q-2)\Lambda_+\mu_0^2\leq-\mu_{1,q}/2$, Young's inequality and $|y|^2\geq(V_2(y)-1)/\Lambda_+$ bound the bracket in \eqref{CL-V} by
\bed
\big(\mu_1+(1+\dl)(d_2+q-2)\Lambda_+\mu_0^2\big)|y|^2+2\Lambda_+K_R^*|y|+C\leq\frac{\mu_{1,q}}4|y|^2+C_{R,q}\leq\frac{\mu_{1,q}}{4\Lambda_+}V_2(y)+C_{R,q}'.
\eed
By \eqref{eq:mu1q}, for all $|x|\leq R$ and $y\in\rr^{d_2}$, we obtain
\beq{Lyap}
\CL^xV_q(y)\leq-\nu_qV_2(y)^{q/2}+\frac q2C_{R,q}'V_2(y)^{q/2-1}\leq-\frac{\nu_q}2V_q(y)+C_{R,q}'',
\eeq
where $C_{R,q}''$ is independent of $x$ with $|x|\leq R$.

\proofstep{Step 1. Well-posedness} Since $b(x,\cdot)\in C^1$ and $\sg(x,\cdot)$ is globally Lipschitz, \eqref{frozen} admits a unique local strong solution $Y=Y^{x,y}$ up to explosion. Let $\tau_N:=\inf\{t\geq0:|Y_t|\geq N\}$. Then, It\^o's formula and \eqref{Lyap} give $\EE V_2(Y_{t\wedge\tau_N})\leq V_2(y)+C_{R,2}''t$, whence
\bed
\PP(\tau_N\leq t)\leq\frac{V_2(y)+C_{R,2}''t}{1+\Lambda_-N^2}\to0\quad\text{as }N\to\infty,
\eed
showing that $Y$ is global.

\proofstep{Step 2. Moment estimates} Applying It\^o's formula to $e^{\nu_qt/2}V_q(Y_t)$ up to $\tau_N$ and letting $N\to\infty$ via \eqref{Lyap} and Fatou's lemma yields $\EE V_q(Y_t)\leq e^{-\nu_qt/2}V_q(y)+2C_{R,q}''/\nu_q$, which is the first bound in \eqref{mom-unif}. Moreover, \eqref{Lyap} implies $V_q(Y_t)\leq V_q(y)+C_{R,q}''t+M_t$ with $M_t:=\int_0^t\nabla V_q(Y_s)^\top\sg(x,Y_s)dW_s$, where $|\sg^\top\nabla V_q(y)|\leq qV_2^{q/2-1}\Lambda_+^{1/2}\|\sg\|V_2^{1/2}\leq CV_2(y)^{q/2}$. By the BDG inequality,
\bed
\EE\sup_{s\leq t\wedge\tau_N}|M_s|\leq C\EE\Big(\int_0^{t\wedge\tau_N}V_q(Y_s)^2ds\Big)^{1/2}\leq\frac12\EE\sup_{s\leq t\wedge\tau_N}V_q(Y_s)+C\int_0^t\EE V_q(Y_s)ds,
\eed
where the second inequality follows from Young's inequality and
\bed
\Big(\int_0^{t\wedge\tau_N}V_q(Y_s)^2ds\Big)^{1/2}\leq\Big(\sup_{s\leq t\wedge\tau_N}V_q(Y_s)\Big)^{1/2}\Big(\int_0^tV_q(Y_s)ds\Big)^{1/2}.
\eed 
Since $|Y_s|\leq|y|\vee N$ up to $\tau_N$, the stopped suprema are integrable. Taking the supremum and expectations in $V_q(Y_t)\leq V_q(y)+C_{R,q}''t+M_t$ and absorbing $\half\EE\sup_{s\leq T\wedge\tau_N}V_q(Y_s)$ yields
\bed
\EE\sup_{s\leq T\wedge\tau_N}V_q(Y_s)\leq2V_q(y)+C_T\sup_{s\leq T}\EE V_q(Y_s).
\eed
Letting $N\to\infty$ gives the second bound in \eqref{mom-unif}.

\proofstep{Step 3. Contraction} For $y,y'\in\rr^{d_2}$, the difference $\zeta_t:=Y_t^{x,y}-Y_t^{x,y'}$ satisfies $d\zeta_t=\mathbf J_t\zeta_tdt+\mathbf D_tdW_t$ with $\mathbf J_t=\int_0^1J\big(x,Y_t^{x,y'}+s\zeta_t\big)ds$ and $\mathbf D_t=\sg(x,Y_t^{x,y})-\sg(x,Y_t^{x,y'})$. Since $Q\mathbf J_t+\mathbf J_t^\top Q\leq\mu_1I$ by \eqref{eq:contraction} and $\|\mathbf D_t\|\leq\mu_0|\zeta_t|$ by \assmref{as:dini}, condition \eqref{lin-cond} holds and \eqref{eq:lindecay} yields \eqref{coup}.

\proofstep{Step 4. Invariant measure} Let $\phi$ be bounded and Lipschitz on $\rr^{d_2}$. By \eqref{coup} with $q=2$, $|P_t^x\phi(y)-P_t^x\phi(y')|\leq C[\phi]_{\rm Lip}e^{-\ga_*t}|y-y'|$. Using the Markov property $P_{t+s}^x=P_s^xP_t^x$ and \eqref{mom-unif}, we get
\bea
|P_{t+s}^x\phi(y)-P_t^x\phi(y)|\ad=\big|\EE\big[P_t^x\phi(Y_s^{x,y})-P_t^x\phi(y)\big]\big|\\
\ad\quad\leq C[\phi]_{\rm Lip}e^{-\ga_*t}\EE|Y_s^{x,y}-y|\leq C[\phi]_{\rm Lip}e^{-\ga_*t}(1+|y|).
\eea
Thus, $\mathfrak m^x(\phi):=\lim_{t\to\infty}P_t^x\phi(y)$ exists independently of $y$, and $|P_t^x\phi(y)-\mathfrak m^x(\phi)|\leq C[\phi]_{\rm Lip}e^{-\ga_*t}(1+|y|)$. By \eqref{mom-unif} and Prokhorov's theorem \cite[Theorem 5.1]{Bil99}, the laws of $Y_t^{x,0}$ are tight and $Y_{t_k}^{x,0}\Rightarrow\mu^x$ for some $t_k\to\infty$. Every such limit satisfies $\mu^x(\phi)=\mathfrak m^x(\phi)$. Since bounded Lipschitz functions determine probability measures on $\rr^{d_2}$ \cite[proof of Theorem 1.2]{Bil99}, we have $Y_t^{x,0}\Rightarrow\mu^x$ as $t\to\infty$.

Since $P_s^x\phi$ is bounded and Lipschitz,
\bed
\int P_s^x\phi\,d\mu^x=\mathfrak m^x(P_s^x\phi)=\lim_{t\to\infty}P_{t+s}^x\phi(0)=\mathfrak m^x(\phi)=\mu^x(\phi),
\eed
so $\mu^x$ is invariant. For any other invariant probability measure $\mu'$, dominated convergence gives $\mu'(\phi)=\int P_t^x\phi\,d\mu'\to\mathfrak m^x(\phi)=\mu^x(\phi)$, proving uniqueness. Finally, for $N>0$ and $|x|\leq R$, \eqref{mom-unif} with $q=p$ implies $\int(|y|\wedge N)^p\mu^x(dy)=\lim_{t\to\infty}\EE(|Y_t^{x,0}|\wedge N)^p\leq C_R$, which yields \eqref{mom-mu} by monotone convergence as $N\to\infty$. Invariance then extends to all measurable $\phi$ with $|\phi(y)|\leq C(1+|y|)^p$ by Fubini's theorem.
\end{proof}
\begin{proof}[Proof of \lemref{lem:wass}]
Since $|h(y)|\leq|h(0)|+2[h]_{p'}(1+|y|)^{p'}$, both $P_t^xh(y)$ and $\mu^x(h)$ are finite by \eqref{mom-unif} and \eqref{mom-mu}. By invariance of $\mu^x$, we have $
P_t^xh(y)-\mu^x(h)=\int_{\rr^{d_2}}\EE\big[h(Y_t^{x,y})-h(Y_t^{x,y'})\big]\mu^x(dy')$.
Let $q:=\max\{p',2\}$ and $q':=q/(q-1)$. Then, H\"older's inequality, \eqref{coup}, and \eqref{mom-unif} (noting $(p'-1)q'\leq p'\leq p$) yield
\begin{align*}
\big|\EE[h(Y_t^{x,y})-h(Y_t^{x,y'})]\big|&\leq[h]_{p'}\big\|Y_t^{x,y}-Y_t^{x,y'}\big\|_q\big\|(1+|Y_t^{x,y}|)^{p'-1}+(1+|Y_t^{x,y'}|)^{p'-1}\big\|_{q'}\\
&\leq C[h]_{p'}e^{-\ga_*t}|y-y'|\big((1+|y|)^{p'-1}+(1+|y'|)^{p'-1}\big).
\end{align*}
Integrating against $\mu^x(dy')$ and invoking \eqref{mom-mu} gives \eqref{wass}.
\end{proof}
\begin{proof}[Proof of \corollaryref{cor:x-lip}]
Subtracting the frozen equations for $x'$ and $x$, we see that $\zeta_t:=Y_t^{x',y}-Y_t^{x,y}$ solves \eqref{lin-eq} with $\zeta_0=0$, $\mathbf J_t:=\int_0^1J\big(x,Y_t^{x,y}+s\zeta_t\big)ds$, $\mathbf D_t:=\sg(x,Y_t^{x',y})-\sg(x,Y_t^{x,y})$, $A_t:=b(x',Y_t^{x',y})-b(x,Y_t^{x',y})$, and $K_t:=\sg(x',Y_t^{x',y})-\sg(x,Y_t^{x',y})$. By \eqref{eq:coefgrowth} with $j=1$ on the segment from $x$ to $x'$, $|A_t|+|K_t|\leq C|x'-x|(1+|Y_t^{x',y}|)^\theta$. Since $q\theta\leq p$, \eqref{mom-unif} gives $
\EE|A_t|^q+\EE|K_t|^q\leq C|x'-x|^q\EE(1+|Y_t^{x',y}|)^{q\theta}\leq C|x'-x|^q(1+|y|)^{q\theta}$, 
so \lemref{lem:lin} yields \eqref{eq:paramlip}.

For bounded Lipschitz $\phi$, \eqref{wass} with $p'=1$ yields
\begin{align*}
|\mu^{x'}(\phi)-\mu^x(\phi)|&\leq|P_t^{x'}\phi(0)-P_t^x\phi(0)|+|P_t^{x'}\phi(0)-\mu^{x'}(\phi)|+|P_t^x\phi(0)-\mu^x(\phi)|\\
&\leq[\phi]_{\rm Lip}\|Y_t^{x',0}-Y_t^{x,0}\|_2+2Ce^{-\ga_*t}[\phi]_{\rm Lip}.
\end{align*}
Letting $x'\to x$ via \eqref{eq:paramlip} and then $t\to\infty$ shows that $\mu^{x'}(\phi)\to\mu^x(\phi)$. For any closed set $\mathfrak F\subset\rr^{d_2}$, applying this to $\phi_j(z):=\max\{0,1-j\,\mathrm{dist}(z,\mathfrak F)\}$ and letting $j\to\infty$ gives $\limsup_{x'\to x}\mu^{x'}(\mathfrak F)\leq\mu^x(\mathfrak F)$, so $\mu^{x'}\Rightarrow\mu^x$ by the portmanteau theorem \cite[Theorem 2.1]{Bil99}.
\end{proof}
\begin{proof}[Proof of \lemref{lem:flow}]
\proofstep{Step 1. Proof of (ii)} Fix $1\leq i,j\leq d_1+d_2$. The process $\partial_i Y$ satisfies \eqref{lin-eq} and \eqref{lin-cond} with $\mathbf J_t=\partial_yb(x,Y_t)$, $\mathbf D_t=\partial_y\sg(x,Y_t)\partial_i Y_t$, $A_t=\partial_xb(x,Y_t)\partial_i x$, and $K_t=\partial_x\sg(x,Y_t)\partial_i x$. By \eqref{eq:coefgrowth}, $|A_t|+|K_t|\leq C(1+|Y_t|)^\theta|\partial_i x|$. If $i\leq d_1$, then $\partial_i Y_0=0$, so \lemref{lem:lin} with $q=q_1$ and \eqref{mom-unif} give $\|\partial_{x_i}Y_t\|_{q_1}\leq C(1+|y|)^\theta$. If $i=d_1+k$ with $1\leq k\leq d_2$, then $A_t=K_t=0$ and $|\partial_i Y_0|=1$, so \eqref{eq:lindecay} with $q=p$ gives $\|\partial_{y_k}Y_t\|_p\leq Ce^{-\kappa t}$. This establishes \eqref{flow-est} for $|\rho|=1$ and $q=q_\rho$. Next, for $\rho=e_i+e_j=(\al,\beta)$ with $|\al|+|\beta|=2$, $\partial_{ij} Y$ satisfies \eqref{lin-eq} and \eqref{lin-cond} with $\partial_{ij} Y_0=0$, $\mathbf J_t=\partial_yb(x,Y_t)$, $\mathbf D_t=\partial_y\sg(x,Y_t)\partial_{ij} Y_t$, $A_t=\nabla^2b(x,Y_t)[\partial_i(x,Y_t),\partial_j(x,Y_t)]$, and $K_t=\nabla^2\sg(x,Y_t)[\partial_i(x,Y_t),\partial_j(x,Y_t)]$. Applying \eqref{eq:coefgrowth}, H\"older's inequality with exponents $p/\theta,q_{e_i},q_{e_j}$, \eqref{q-frak}, \eqref{mom-unif}, and the first-order case of \eqref{flow-est}, we obtain for $g=b,\sg$
\bea\ad
\big\|\nabla^2g(x,Y_t)[\partial_i(x,Y_t),\partial_j(x,Y_t)]\big\|_{q_\rho}\\
\aad\leq C(1+|y|)^{(|\al|+1)\theta}e^{-\kappa|\beta|t}=C(1+|y|)^{(2|\al|+|\beta|-1)\theta}e^{-\kappa|\beta|t}.
\eea
Since $\int_0^te^{-\nu_q(t-s)}e^{-q\kappa s}ds\leq Ce^{-q\kappa't}$ for $0<\kappa'<\min\{\kappa,\nu_q/q\}$, \lemref{lem:lin} with $q=q_\rho$ yields \eqref{flow-est} for $|\rho|=2$ and $q=q_\rho$ (with $\kappa'$ in place of $\kappa$), and $\|\cdot\|_q\leq\|\cdot\|_{q_\rho}$ extends it to $2\leq q\leq q_\rho$.

\proofstep{Step 2. Proof of (i)} For $\dl\ne0$, let $Y^\dl:=Y^{x+\dl \partial_i x,y+\dl \partial_i y}$, $\Dl_\dl Y:=(Y^\dl-Y)/\dl$, $\phi^\dl:=\phi(x+\dl \partial_i x,Y_t^\dl)$, and $\Dl_\dl\phi:=(\phi^\dl-\phi(x,Y_t))/\dl$. Let $J_g^\dl(t):=\int_0^1\partial_yg(x+\dl \partial_i x,Y_t+s(Y_t^\dl-Y_t))ds$ for $g=b,\sg$. By the mean value theorem, we have
\bea
\Dl_\dl g=J_g^\dl\Dl_\dl Y+\int_0^1\partial_xg(x+s\dl \partial_i x,Y_t)\partial_i xds.
\eea
Hence, $\zeta_t:=\Dl_\dl Y_t-\partial_i Y_t$ satisfies \eqref{lin-eq} and \eqref{lin-cond} with $\zeta_0=0$, $\mathbf J_t=J_b^\dl(t)$, $\mathbf D_t=J_\sg^\dl(t)\zeta_t$, and forcing terms $A_t,K_t$ given (for $g=b,\sg$) by
\bea
(J_g^\dl(t)-\partial_yg(x,Y_t))\partial_i Y_t+\int_0^1(\partial_xg(x+s\dl \partial_i x,Y_t)-\partial_xg(x,Y_t))\partial_i xds.
\eea
By \eqref{coup}, \eqref{eq:paramlip}, and continuity of $\partial_xg,\partial_yg$, we have $A_t,K_t\to0$ in probability as $\dl\to0$ for each $t$, while \eqref{eq:coefgrowth}, \eqref{mom-unif}, and \eqref{flow-est} yield
\bed
\sup_{0<|\dl|\leq1}\sup_{t\leq T}\big(\|A_t\|_{p/(\theta+\theta_*)}+\|K_t\|_{p/(\theta+\theta_*)}\big)<\infty,\qquad \frac{p}{\theta+\theta_*}>2.
\eed
Vitali's convergence theorem and \lemref{lem:lin} with $q=2$ give $\sup_{t\leq T}\EE|\Dl_\dl Y_t-\partial_i Y_t|^2\to0$ as $\dl\to0$. Interpolating with $\sup_{0<|\dl|\leq1}\sup_{t\geq0}\|\Dl_\dl Y_t\|_{q_{e_i}}<\infty$ (from \eqref{coup} and \eqref{eq:paramlip}) shows that $\Dl_\dl Y_t\to\partial_i Y_t$ in $L^q$ for every $q<q_{e_i}$.

For the second derivative, let $\partial_j Y^\dl$ solve the first equation in \eqref{eq:var} with $(x,y,i)$ replaced by $(x+\dl \partial_i x,y+\dl \partial_i y,j)$. Let $\Dl_\dl\partial_j Y:=(\partial_j Y^\dl-\partial_j Y)/\dl$. Then, the difference $\zeta_t:=\Dl_\dl\partial_j Y_t-\partial_{ij} Y_t$ satisfies \eqref{lin-eq} and \eqref{lin-cond} with $\zeta_0=0$, $\mathbf J_t=\partial_yb^\dl$, $\mathbf D_t=\partial_y\sg^\dl\zeta_t$, and $A_t,K_t$ given (for $g=b,\sg$) by
\beq{eq:diffquot}
(\partial_yg^\dl-\partial_yg)\partial_{ij} Y+(\Dl_\dl \partial_yg)\partial_j Y+(\Dl_\dl \partial_xg)\partial_j x-\nabla^2g[\partial_i(x,Y),\partial_j(x,Y)],
\eeq
where unprimed functions are evaluated at $(x,Y_t)$. Since
\bea&
(\Dl_\dl \partial_yg)\partial_j Y+(\Dl_\dl \partial_xg)\partial_j x\\
&=\int_0^1\nabla^2g\big(x+s\dl \partial_i x,Y+s(Y^\dl-Y)\big)\big[(\partial_i x,\Dl_\dl Y),\partial_j(x,Y)\big]ds,
\eea
convergence of $\Dl_\dl Y\to\partial_i Y$ in probability and continuity of $\partial_yg,\nabla^2g$ imply that \eqref{eq:diffquot} tends to zero in probability as $\dl\to0$. Furthermore, \eqref{eq:coefgrowth} gives
\bed
|(\Dl_\dl \partial_yg)\partial_j Y+(\Dl_\dl \partial_xg)\partial_j x|\leq C(1+|Y|+|Y^\dl|)^\theta(|\partial_i x|+|\Dl_\dl Y|)(|\partial_j x|+|\partial_j Y|),
\eed
which is uniformly bounded in $L^{q_{e_i+e_j}}$ for $0<|\dl|\leq1$ and $t\leq T$ by H\"older's inequality with exponents $p/\theta,q_{e_i},q_{e_j}$, while $(\partial_yg^\dl-\partial_yg)\partial_{ij} Y$ and $\nabla^2g[\partial_i(x,Y),\partial_j(x,Y)]$ are uniformly bounded in $L^{\mathfrak q}$ (since $\theta/p+1/q_{e_i+e_j}\leq1/\mathfrak q$). Thus, \lemref{lem:lin} with $q=2$ and Vitali's theorem yield $\sup_{t\leq T}\EE|\Dl_\dl\partial_j Y_t-\partial_{ij} Y_t|^2\to0$. Because $\Dl_\dl\partial_j Y$ also solves \eqref{lin-eq} with zero initial value, $\mathbf J_t=\partial_yb^\dl$, $\mathbf D_t=\partial_y\sg^\dl\Dl_\dl\partial_j Y_t$, and forcing $(\Dl_\dl \partial_yg)\partial_j Y+(\Dl_\dl \partial_xg)\partial_j x$, \lemref{lem:lin} with $q=q_{e_i+e_j}$ gives uniform $L^{q_{e_i+e_j}}$-boundedness. Interpolation then implies $\Dl_\dl\partial_j Y_t\to\partial_{ij} Y_t$ in $L^q$ for all $q<q_{e_i+e_j}$. By symmetry of \eqref{eq:var} in $i$ and $j$, mixed partials commute.

\proofstep{Step 3. Proof of (iii)} Let $(x',y')\to(x,y)$ and $Y':=Y^{x',y'}$, writing $\phi':=\phi(x',Y_t')$. Then, $\zeta_t:=\partial_i Y_t'-\partial_i Y_t$ solves \eqref{lin-eq} and \eqref{lin-cond} with $\zeta_0=0$, $\mathbf J_t=\partial_yb'$, $\mathbf D_t=\partial_y\sg'\zeta_t$, and forcing $(\partial_yg'-\partial_yg)\partial_i Y+(\partial_xg'-\partial_xg)\partial_i x$ ($g=b,\sg$). By \eqref{mom-unif}, \eqref{eq:coefgrowth}, and \eqref{flow-est}, these forcing terms are uniformly bounded in $L^{p/(\theta+\theta_*)}$ on $[0,T]$ and tend to zero in probability by \eqref{coup} and \eqref{eq:paramlip}. Since $p/(\theta+\theta_*)>2$, \lemref{lem:lin} ($q=2$) and Vitali's theorem give $\sup_{t\leq T}\EE|\partial_i Y_t'-\partial_i Y_t|^2\to0$. Similarly, $\zeta_t:=\partial_{ij} Y_t'-\partial_{ij} Y_t$ solves \eqref{lin-eq} and \eqref{lin-cond} with $\zeta_0=0$, $\mathbf J_t=\partial_yb'$, $\mathbf D_t=\partial_y\sg'\zeta_t$, and forcing
\begin{align*}
&(\partial_yg'-\partial_yg)\partial_{ij} Y+(\nabla^2g'-\nabla^2g)[\partial_i(x,Y),\partial_j(x,Y)]\\
&\ +\nabla^2g'[\partial_i(x',Y')-\partial_i(x,Y),\partial_j(x',Y')]+\nabla^2g'[\partial_i(x,Y),\partial_j(x',Y')-\partial_j(x,Y)],
\end{align*}
where the first term is uniformly bounded in $L^{\mathfrak q}$ and the remaining three in $L^{q_{e_i+e_j}}$ (with $2<\mathfrak q\leq q_{e_i+e_j}$), and each converges to zero in probability. Thus, $\sup_{t\leq T}\EE|\partial_{ij} Y_t'-\partial_{ij} Y_t|^2\to0$, and interpolating with \eqref{flow-est} yields continuity in $(x,y)$ in $L^q$ for $q<q_{e_i}$ and $q<q_{e_i+e_j}$, respectively. For time continuity, taking $0\leq s\leq t\leq T$, the Cauchy--Schwarz inequality and It\^o's isometry give
\bea\ad
\EE|\partial_{ij} Y_t-\partial_{ij} Y_s|^2\\
\aad\leq C_T(t-s)\sup_{u\leq T}\sum_{g=b,\sg}\big\|\partial_yg(x,Y_u)\partial_{ij} Y_u +\nabla^2g(x,Y_u)[\partial_i(x,Y_u),\partial_j(x,Y_u)]\big\|_2^2<\infty
\eea
(since $\mathfrak q>2$), with the same bound for $\partial_i Y$. Interpolation again yields $L^q$-continuity in $t$.
\end{proof}
\begin{proof}[Proof of \corollaryref{cor:Pt}]
Using the notation of the proof of \lemref{lem:flow}, the mean value theorem gives
\bea&\disp 
\frac{P_t^{x+\dl\partial_i x}h^{x+\dl\partial_i x}(y+\dl\partial_i y)-P_t^xh^x(y)}\dl\\
& =\EE\int_0^1\nabla h\big(x+s\dl \partial_i x,Y_t+s(Y_t^\dl-Y_t)\big)[(\partial_i x,\Dl_\dl Y_t)]ds.
\eea
By \eqref{eq:hclass}, the integrand is bounded by $C(1+|Y_t|+|Y_t^\dl|)^m|\partial_i x|+C(1+|Y_t|+|Y_t^\dl|)^{m-1}|\Dl_\dl Y_t|$. By H\"older's inequality, \eqref{mom-unif}, and \lemref{lem:flow}, it is uniformly bounded in $L^{p/(m-1+\theta_*)}$ for $0<|\dl|\leq1$, with $p/(m-1+\theta_*)>1$. Since it converges in probability to $\nabla h(x,Y_t)\allowbreak[\partial_i(x,Y_t)]$ as $\dl\to0$, Vitali's theorem yields the first formula in \eqref{eq:chain}. For the second, writing $\partial_j(x+\dl \partial_i x,Y_t^\dl):=(\partial_j x,\partial_j Y_t^\dl)$, we have
\begin{align*}
\ad \frac{\partial_j(P_t^{x+\dl\partial_i x}h^{x+\dl\partial_i x})(y+\dl\partial_i y)-\partial_j(P_t^xh^x)(y)}\dl\\
\aad=\EE\int_0^1\nabla^2h\big(x+s\dl \partial_i x,Y_t+s(Y_t^\dl-Y_t)\big)\big[(\partial_i x,\Dl_\dl Y_t),\partial_j(x,Y_t)\big]ds+\EE\big(\partial_yh^\dl\,\Dl_\dl\partial_j Y_t\big).
\end{align*}
By \eqref{eq:hclass}, the first integrand is at most
\bea
\ad C(1+|Y_t|+|Y_t^\dl|)^m|\partial_i x||\partial_j x|+C(1+|Y_t|+|Y_t^\dl|)^{m-1}\big(|\partial_i x||\partial_j Y_t|\\
\ad\quad+|\Dl_\dl Y_t||\partial_j x|+|\Dl_\dl Y_t||\partial_j Y_t|\big),
\eea
and $|\partial_yh^\dl\,\Dl_\dl\partial_j Y_t|\leq C(1+|Y_t^\dl|)^{m-1}|\Dl_\dl\partial_j Y_t|$. These terms are uniformly bounded in $L^{p/(m-1+\theta+2\theta_*)}$ (with $p/(m-1+\theta+2\theta_*)>1$) and converge in probability to
\bed
\nabla^2h(x,Y_t)[\partial_i(x,Y_t),\partial_j(x,Y_t)]\quad\text{and}\quad\partial_yh(x,Y_t)\partial_{ij} Y_t,
\eed
respectively, giving the second formula in \eqref{eq:chain} by Vitali's theorem. Continuity of these derivatives in $(x,y)$ follows from \lemref{lem:flow}(iii) and the same bounds. Finally, \eqref{eq:chain} and \eqref{eq:hclass} yield
\begin{align*}
|\partial_i(P_t^xh^x)(y)|&\leq C\EE\big[(1+|Y_t|)^m|\partial_i x|+(1+|Y_t|)^{m-1}|\partial_i Y_t|\big],\\
|\partial_{ij}(P_t^xh^x)(y)|&\leq C\EE\big[(1+|Y_t|)^m|\partial_i x||\partial_j x|+(1+|Y_t|)^{m-1}\big(|\partial_i x||\partial_j Y_t|+|\partial_i Y_t||\partial_j x|\big)\big]\\
&\quad+C\EE\big[(1+|Y_t|)^{m-1}\big(|\partial_i Y_t||\partial_j Y_t|+|\partial_{ij} Y_t|\big)\big],
\end{align*}
which implies \eqref{Pt-est} by H\"older's inequality (the reciprocal exponents sum to at most $(m-1+\theta+2\theta_*)/p<1$), \eqref{mom-unif}, and \eqref{flow-est}. By the chain rule, the integrands in \eqref{eq:chain} are the partial $L^1$-derivatives of $(x,y)\mapsto h(x,Y_t^{x,y})$, establishing \eqref{Pt-diff-under-E}.
\end{proof}
\begin{proof}[Proof of \lemref{lem:dini}]

\proofstep{Step 1. Preliminary estimates} To extend the second bound in \eqref{eq:coefgrowth} to all $y,y'\in\rr^{d_2}$, suppose $|y-y'|>1$, pick the integer $N$ with $N-1<|y-y'|\leq N$, and set $y_k:=y+k(y'-y)/N$ ($0\leq k\leq N$). Then, $|y_k-y_{k-1}|\leq1$, $N\leq2|y-y'|$, and for $g=b,\sg$,
\bed
|\nabla^2g(x,y)-\nabla^2g(x,y')|\leq\sum_{k=1}^N|\nabla^2g(x,y_k)-\nabla^2g(x,y_{k-1})|\leq NC_R(1+|y|+|y'|)^\theta\dini(1).
\eed
Hence, for all $y,y'\in\rr^{d_2}$ and $g=b,\sg$,
\beq{eq:omegaext}
|\nabla^2g(x,y)-\nabla^2g(x,y')|\leq C(1+|y|+|y'|)^\theta\big(\dini(|y-y'|\wedge1)+|y-y'|\big).
\eeq
By \eqref{coup} and Chebyshev's inequality, $\PP(|Y_t-Y'_t|>e^{-\kappa t/2})^{1/p}\leq e^{\kappa t/2}\|Y_t-Y'_t\|_p\leq Ce^{-\kappa t/2}|y-y'|$. Using $\dini(|Y_t-Y_t'|\wedge1)\leq\dini(e^{-\kappa t/2})+\dini(1)\indi_{\{|Y_t-Y_t'|>e^{-\kappa t/2}\}}$, we obtain
\beq{eq:omega}
\big\|\dini(|Y_t-Y'_t|\wedge1)+|Y_t-Y'_t|\big\|_p\leq C\big(\dini(e^{-\kappa t/2})+e^{-\kappa t/2}|y-y'|\big).
\eeq

\proofstep{Step 2. Proof of \eqref{eq:Udiff}} By the mean value theorem and \eqref{eq:coefgrowth}, $|\nabla g(x,Y_t)-\nabla g(x,Y_t')|\leq C(1+|Y_t|+|Y_t'|)^\theta|Y_t-Y_t'|$. The difference $\zeta_t:=\partial_{x_i}Y_t-\partial_{x_i}Y_t'$ solves \eqref{lin-eq} and \eqref{lin-cond} with $\zeta_0=0$, $\mathbf J_t=\partial_yb(x,Y_t)$, $\mathbf D_t=\partial_y\sg(x,Y_t)\zeta_t$, and $A_t,K_t$ given (for $g=b,\sg$) by $(\partial_yg(x,Y)-\partial_yg(x,Y'))\partial_{x_i}Y'+\partial_{x_i}g(x,Y)-\partial_{x_i}g(x,Y')$. Since $p_1>2$, H\"older's inequality with exponents $p/\theta,p,q_1$, \eqref{mom-unif}, \eqref{coup}, and \eqref{flow-est} yield
\bea
\|A_t\|_{p_1}+\|K_t\|_{p_1}\ad\leq C\|1+|Y_t|+|Y_t'|\|_p^\theta\|Y_t-Y_t'\|_p(1+\|\partial_{x_i}Y_t'\|_{q_1})\\
\ad\quad\leq Ce^{-\kappa t}(1+|y|+|y'|)^{2\theta}|y-y'|,
\eea
so \lemref{lem:lin} with $q=p_1$ implies \eqref{eq:Udiff} (with a smaller $\kappa$).

\proofstep{Step 3. Proof of \eqref{eq:K}} For $1\leq i\leq d_1$, we have $\partial_{x_i}(x,Y)=(e_i,\partial_{x_i}Y)$ and likewise for $Y'$. For $g=b,\sg$, we define
\bed
\begin{split}
\CR_1&=(\partial_yg(x,Y)-\partial_yg(x,Y'))\partial_{x_ix_j}Y',\\
\CR_2&=(\nabla^2g(x,Y)-\nabla^2g(x,Y'))[\partial_{x_i}(x,Y'),\partial_{x_j}(x,Y')],\\
\CR_3&=\nabla^2g(x,Y)[\partial_{x_i}(x,Y)-\partial_{x_i}(x,Y'),\partial_{x_j}(x,Y)],\\
\CR_4&=\nabla^2g(x,Y)[\partial_{x_i}(x,Y'),\partial_{x_j}(x,Y)-\partial_{x_j}(x,Y')].
\end{split}
\eed
The difference $\zeta_t:=\partial_{x_ix_j}Y_t-\partial_{x_ix_j}Y_t'$ solves \eqref{lin-eq} and \eqref{lin-cond} with $\zeta_0=0$, $\mathbf J_t=\partial_yb(x,Y_t)$, $\mathbf D_t=\partial_y\sg(x,Y_t)\zeta_t$, and $A_t,K_t$ equal to $\CR_1+\CR_2+\CR_3+\CR_4$ for $g=b,\sg$.
In H\"older's inequality, the reciprocal exponents sum to $(\theta+2\theta_*+1)/p$ for $\CR_2$ and to $1/p_2=(2\theta+2\theta_*+1)/p$ for $\CR_1,\CR_3,\CR_4$, where $p_2>2$. By \eqref{eq:coefgrowth}, \eqref{eq:omegaext}, and the mean value theorem, we obtain
\begin{align*}
\|\CR_1\|_{p_2}&\leq C\|1+|Y_t|+|Y_t'|\|_p^\theta\|Y_t-Y_t'\|_p\|\partial_{x_ix_j}Y_t'\|_{q_2},\\
\|\CR_2\|_{p_2}&\leq C\|1+|Y_t|+|Y_t'|\|_p^\theta\big\|\dini(|Y_t-Y_t'|\wedge1)+|Y_t-Y_t'|\big\|_p(1+\max_k\|\partial_{x_k}Y_t'\|_{q_1})^2,\\
\|\CR_3\|_{p_2}&\leq C\|1+|Y_t|\|_p^\theta\|\partial_{x_i}Y_t-\partial_{x_i}Y_t'\|_{p_1}(1+\|\partial_{x_j}Y_t\|_{q_1}),\\
\|\CR_4\|_{p_2}&\leq C\|1+|Y_t|\|_p^\theta(1+\|\partial_{x_i}Y_t'\|_{q_1})\|\partial_{x_j}Y_t-\partial_{x_j}Y_t'\|_{p_1}.
\end{align*}
Combining these bounds with \eqref{mom-unif}, \eqref{coup}, \eqref{flow-est}, \eqref{eq:omega}, and \eqref{eq:Udiff} yields (for a smaller $\kappa>0$)
\begin{align*}
\|\CR_1\|_{p_2}+\|\CR_3\|_{p_2}+\|\CR_4\|_{p_2}&\leq Ce^{-\kappa t}(1+|y|+|y'|)^{4\theta}|y-y'|,\\
\|\CR_2\|_{p_2}&\leq C(1+|y|+|y'|)^{3\theta}(\dini(e^{-\kappa t})+e^{-\kappa t}|y-y'|).
\end{align*}
Applying \lemref{lem:lin} with $q=p_2$ gives
\bed
\|\partial_{x_ix_j}Y_t-\partial_{x_ix_j}Y_t'\|_{p_2}^{p_2}\leq C(1+|y|+|y'|)^{4\theta p_2}\int_0^t e^{-\nu_{p_2}(t-s)}(\dini(e^{-\kappa s})+e^{-\kappa s}|y-y'|)^{p_2}ds.
\eed
Splitting the integral at $t/2$ and using $\dini\leq\dini(1)$, we find
\begin{align*}
\int_0^{t/2}e^{-\nu_{p_2}(t-s)}(\dini(e^{-\kappa s})+e^{-\kappa s}|y-y'|)^{p_2}ds&\leq C(1+|y-y'|)^{p_2}e^{-\nu_{p_2}t/2},\\
\int_{t/2}^te^{-\nu_{p_2}(t-s)}(\dini(e^{-\kappa s})+e^{-\kappa s}|y-y'|)^{p_2}ds&\leq C(\dini(e^{-\kappa t/2})+e^{-\kappa t/2}|y-y'|)^{p_2},
\end{align*}
which proves \eqref{eq:K} after replacing $\kappa$ by $\min\{\kappa/2,\nu_{p_2}/(2p_2)\}$. By \eqref{eq:dini} and the substitution $r=e^{-\kappa t}$, $\int_0^\infty\wdt\dini(t)dt=\frac1\kappa+\frac1\kappa\int_0^1\dini(r)\frac{dr}r<\infty$.
\end{proof}
\begin{proof}[Proof of \propref{prop:second}]
Let $y,y'\in\rr^{d_2}$, $Y=Y^{x,y}$, and $Y'=Y^{x,y'}$. We define (evaluated at time $t$)
\begin{align*}
&\CI_1 =(\nabla^2h(x,Y)-\nabla^2h(x,Y'))[\partial_{x_i}(x,Y'),\partial_{x_j}(x,Y')],\\
&\CI_2 =\nabla^2h(x,Y)[\partial_{x_i}(x,Y)-\partial_{x_i}(x,Y'),\partial_{x_j}(x,Y)],\\
&\CI_3 =\nabla^2h(x,Y)[\partial_{x_i}(x,Y'),\partial_{x_j}(x,Y)-\partial_{x_j}(x,Y')],\\
&\CI_4 =(\partial_yh(x,Y)-\partial_yh(x,Y'))\partial_{x_ix_j}Y',\qquad \CI_5 =\partial_yh(x,Y)(\partial_{x_ix_j}Y-\partial_{x_ix_j}Y').
\end{align*}
By \eqref{eq:chain}, we have $
\partial_{x_ix_j}(P_t^xh^x)(y)-\partial_{x_ix_j}(P_t^xh^x)(y')=\EE(\CI_1+\CI_2+\CI_3+\CI_4+\CI_5)$. 
By the subdivision in Step 1 of the proof of \lemref{lem:dini} and the third bound in \eqref{eq:hclass}, for all $y,y'\in\rr^{d_2}$, we have
\beq{eq:h-omegaext}
|\nabla^2h(x,y)-\nabla^2h(x,y')|\leq C(1+|y|+|y'|)^{m-1}\big(\dini(|y-y'|\wedge1)+|y-y'|\big).
\eeq
Since $\partial_{x_i}(x,Y)-\partial_{x_i}(x,Y')=(0,\partial_{x_i}Y-\partial_{x_i}Y')$, \eqref{eq:hclass}, \eqref{eq:h-omegaext}, and the mean value theorem yield
\begin{align*}
|\CI_1|&\leq C(1+|Y|+|Y'|)^{m-1}\big(\dini(|Y-Y'|\wedge1)+|Y-Y'|\big)(1+|\partial_{x_i}Y'|)(1+|\partial_{x_j}Y'|),\\
|\CI_2|+|\CI_3|&\leq C(1+|Y|)^{m-1}\big(|\partial_{x_i}Y-\partial_{x_i}Y'|(1+|\partial_{x_j}Y|)+(1+|\partial_{x_i}Y'|)|\partial_{x_j}Y-\partial_{x_j}Y'|\big),\\
|\CI_4|&\leq C(1+|Y|+|Y'|)^{m-1}|Y-Y'||\partial_{x_ix_j}Y'|,\\
|\CI_5|&\leq C(1+|Y|)^{m-1}|\partial_{x_ix_j}Y-\partial_{x_ix_j}Y'|.
\end{align*}
Applying H\"older's inequality (with reciprocal exponent sums at most $\frac{m-1}{p}+\frac1{p_2}=\frac{m+2\theta+2\theta_*}{p}<1$), \eqref{mom-unif}, \eqref{coup}, \eqref{flow-est}, \eqref{eq:omega}, \eqref{eq:Udiff}, and \eqref{eq:K} gives
\begin{align*}
\EE|\CI_1|&\leq C(1+|y|+|y'|)^{m-1+2\theta}(1+|y-y'|)\wdt\dini(t),\\
\EE\big(|\CI_2|+|\CI_3|+|\CI_4|\big)&\leq C(1+|y|+|y'|)^{m-1+3\theta}|y-y'|e^{-\kappa t},\\
\EE|\CI_5|&\leq C(1+|y|+|y'|)^{m-1+4\theta}(1+|y-y'|)\wdt\dini(t).
\end{align*}
Arguing analogously for
\begin{align*}
&\partial_{x_i}(P_t^xh^x)(y)-\partial_{x_i}(P_t^xh^x)(y') =\EE\big(\partial_{x_i}h(x,Y)-\partial_{x_i}h(x,Y')\\
&\quad +(\partial_yh(x,Y)-\partial_yh(x,Y'))\partial_{x_i}Y'\big)+\EE\big(\partial_yh(x,Y)(\partial_{x_i}Y-\partial_{x_i}Y')\big)
\end{align*}
via \eqref{eq:hclass}, \eqref{coup}, and \eqref{eq:Udiff} yields
\beq{eq:osc}
\begin{split}
|\partial_x(P_t^xh^x)(y)-\partial_x(P_t^xh^x)(y')|&\leq Ce^{-\kappa t}(1+|y|+|y'|)^{m-1+2\theta}|y-y'|,\\
|\partial_x^2(P_t^xh^x)(y)-\partial_x^2(P_t^xh^x)(y')|&\leq C\wdt\dini(t)(1+|y|+|y'|)^{m-1+4\theta}(1+|y-y'|).
\end{split}
\eeq

We define $\CR^i_{t,s}:=\EE(\partial_y(P_t^xh^x)(Y_s)\partial_{x_i}Y_s)$ and
\begin{align*}
\CR^{ij}_{t,s}&=\EE\big(\partial_{x_iy}^2(P_t^xh^x)(Y_s)\partial_{x_j}Y_s+\partial_{x_jy}^2(P_t^xh^x)(Y_s)\partial_{x_i}Y_s\\
&\quad+\partial_y^2(P_t^xh^x)(Y_s)[\partial_{x_i}Y_s,\partial_{x_j}Y_s]+\partial_y(P_t^xh^x)(Y_s)\partial_{x_ix_j}Y_s\big).
\end{align*}
Differentiating $P_{t+s}^xh^x(y)=\EE P_t^xh^x(Y_s)$ with respect to $x$ as in the proof of \corollaryref{cor:Pt} (replacing $h$ by $(x,y)\mapsto P_t^xh^x(y)$ and \eqref{eq:hclass} by \eqref{Pt-est}) gives
\bed
\partial_{x_i}(P_{t+s}^xh^x)=P_s^x[\partial_{x_i}(P_t^xh^x)]+\CR_{t,s}^i,\quad \partial_{x_ix_j}(P_{t+s}^xh^x)=P_s^x[\partial_{x_ix_j}(P_t^xh^x)]+\CR_{t,s}^{ij}.
\eed
 By \eqref{Pt-est}, we have 
\begin{align*}
|\CR^i_{t,s}|&\leq Ce^{-\kappa t}\EE\big[(1+|Y_s|)^{m-1}|\partial_{x_i}Y_s|\big],\\
|\CR^{ij}_{t,s}|&\leq Ce^{-\kappa t}\EE\big[(1+|Y_s|)^{m-1+2\theta}\big(|\partial_{x_i}Y_s|+|\partial_{x_j}Y_s|\big)+(1+|Y_s|)^{m-1+\theta}|\partial_{x_i}Y_s||\partial_{x_j}Y_s|\big]\\
&\quad+Ce^{-\kappa t}\EE\big[(1+|Y_s|)^{m-1}|\partial_{x_ix_j}Y_s|\big],
\end{align*}
so H\"older's inequality (with reciprocal exponent sums at most $(m-1+2\theta+\theta_*)/p<1$ and $(m-1+\theta+2\theta_*)/p<1$), \eqref{mom-unif}, and \eqref{flow-est} imply $|\CR^i_{t,s}|\leq Ce^{-\kappa t}(1+|y|)^{m-1+\theta}$ and $|\CR^{ij}_{t,s}|\leq Ce^{-\kappa t}(1+|y|)^{m-1+3\theta}$. Furthermore, \eqref{eq:osc}, \eqref{mom-unif}, and $p>m+4\theta$ give
\begin{align*}
|P_s^x[\partial_x^2(P_t^xh^x)](y)-\partial_x^2(P_t^xh^x)(y)|
&\leq C\wdt\dini(t)\EE\big[(1+|Y_s|+|y|)^{m-1+4\theta}(1+|Y_s-y|)\big]\\
&\leq C\wdt\dini(t)(1+|y|)^{m+4\theta},
\end{align*}
and similarly $|P_s^x[\partial_x(P_t^xh^x)](y)-\partial_x(P_t^xh^x)(y)|\leq Ce^{-\kappa t}(1+|y|)^{m+2\theta}$. Combining these bounds yields, for all $s,t\geq0$,
\beq{cauchy}
\begin{split}
|\partial_x(P_{t+s}^xh^x)(y)-\partial_x(P_t^xh^x)(y)|&\leq Ce^{-\kappa t}(1+|y|)^{m+2\theta},\\
|\partial_x^2(P_{t+s}^xh^x)(y)-\partial_x^2(P_t^xh^x)(y)|&\leq C\wdt\dini(t)(1+|y|)^{m+4\theta}.
\end{split}
\eeq
By \eqref{cauchy}, the limits $\bar h_i(x):=\lim_{t\to\infty}\partial_{x_i}(P_t^xh^x)(y)$ and $\bar h_{ij}(x):=\lim_{t\to\infty}\partial_{x_ix_j}(P_t^xh^x)(y)$ exist locally uniformly. They are continuous in $x$ and independent of $y$ by \eqref{eq:osc}. By \eqref{wass}, $P_t^xh^x(y)\to\bar h(x)$ locally uniformly as $t\to\infty$. Letting $t\to\infty$ in
\bea
P_t^{x+\dl e_i}h^{x+\dl e_i}(y)-P_t^xh^x(y)&=\int_0^\dl\partial_{x_i}(P_t^{x+se_i}h^{x+se_i})(y)ds,\\
\partial_{x_j}(P_t^{x+\dl e_i}h^{x+\dl e_i})(y)-\partial_{x_j}(P_t^xh^x)(y)&=\int_0^\dl\partial_{x_ix_j}(P_t^{x+se_i}h^{x+se_i})(y)ds
\eea
for $\dl\in\rr$ yields $\bar h(x+\dl e_i)-\bar h(x)=\int_0^\dl\bar h_i(x+se_i)ds$ and $\bar h_j(x+\dl e_i)-\bar h_j(x)=\int_0^\dl\bar h_{ij}(x+se_i)ds$, whence $\bar h\in C^2(\rr^{d_1})$ with $\partial_{x_i}\bar h=\bar h_i$ and $\partial_{x_ix_j}\bar h=\bar h_{ij}$. Passing to the limit $s\to\infty$ in \eqref{cauchy} establishes \eqref{second-est}.
\end{proof}

\section{Sufficient conditions for well-posedness}\label{app:wellposed}

\begin{prop}\label{prop:wellposed}
Suppose that the coefficients in \eqref{eq:effective} are continuous. Then, the martingale problems for $\bar{\CL}$ and $\CA$ are well-posed under either of the following conditions:
\begin{enumerate}
\item The matrix $\bar a_\Phi(x)$ is positive definite for every $x$, and the maximal local solution of the martingale problem for $\bar{\CL}$ is nonexplosive for every initial state.
\item The functions $\bar F_\Phi$, $\bar G_1$, $\bar G_2$, and a matrix-valued function $D_*$ satisfying $D_*D_*^\top=D$ are locally Lipschitz, and the maximal local solution of \eqref{eq:diffusion} with $D^{1/2}$ replaced by $D_*$ is nonexplosive for every initial state. Here, we take the dimension of $\wdt W$ to be the number of columns of $D_*$.
\end{enumerate}
In both cases, nonexplosion holds whenever $\bar F_\Phi$ and $\bar a_\Phi$ are bounded.
\end{prop}
\begin{proof}
For each positive integer $R$, let $\chi_R$ be the map from Step 3 of the proof of \thmref{thm:conv}, and set $\bar F_{\Phi,R}:=\bar F_\Phi\circ\chi_R$ and $\bar a_{\Phi,R}:=\bar a_\Phi\circ\chi_R$. The truncated coefficients are bounded and continuous and agree with the original coefficients on $\{|x|\leq R\}$. We write $\bar{\CL}_R:=\bar F_{\Phi,R}\cdot\nabla+\half\bar a_{\Phi,R}:\nabla^2$.

In case (1), $\bar a_{\Phi,R}(x)\geq\kappa_R I_{d_1}$, where $\kappa_R:=\min_{u\in\overline{\chi_R(\rr^{d_1})}}\Lambda_{\min}(\bar a_\Phi(u))>0$ by compactness and continuity. By \cite[Theorem 7.2.1]{SV79}, the martingale problem for $\bar{\CL}_R$ is well-posed. In case (2), the drift $\bar F_{\Phi,R}$ and the diffusion coefficient $(\bar G_1,\bar G_2,D_*)\circ\chi_R$ are globally Lipschitz. The latter has covariance $\bar a_{\Phi,R}$. Hence, the truncated SDE has a pathwise unique global strong solution. By \cite{YW71} and \cite[Theorem 1.1]{Kur11}, the martingale problem for $\bar{\CL}_R$ is again well-posed.

For $R>|x_0|$, we denote the solution of the martingale problem for $\bar{\CL}_R$ starting at $x_0$ by $\bar X^R$ and write $\tau_R:=\inf\{t\geq0:|\bar X_t^R|\geq R\}$. As in Step 3 of the proof of \thmref{thm:conv}, the graphs of $\bar{\CL}$ and $\bar{\CL}_R$ on $C_c^\infty$ are separable in the uniform norm, so \cite[Hypothesis 17]{Pri15} holds. For $R'>R$, we have $\bar{\CL}_{R'}=\bar{\CL}_R=\bar{\CL}$ on $\{|x|<R\}$. Hence, the laws of $\bar X^{R'}$ and $\bar X^R$ stopped upon leaving this ball coincide by \cite[Corollary 24]{Pri15}. Thus, nonexplosion means that $\PP(\tau_R\leq t)\to0$ as $R\to\infty$ for every $x_0$ and $t>0$. By \cite[Corollary 28]{Pri15}, the martingale problem for $\bar{\CL}$ is well-posed.

In both cases, if $\bar F_\Phi$ and $\bar a_\Phi$ are bounded, then $\bar{\CL}_R(1+|x|^2)=2x^\top\bar F_{\Phi,R}(x)+\Tr\bar a_{\Phi,R}(x)\leq C(1+|x|^2)$ with $C$ independent of $R$. Applying It\^o's formula to $\bar X^R$ up to $t\wedge\tau_R$ and using Gronwall's inequality, we obtain $\EE(1+|\bar X^R_{t\wedge\tau_R}|^2)\leq(1+|x_0|^2)e^{Ct}$, whence $\PP(\tau_R\leq t)\leq(1+|x_0|^2)e^{Ct}(1+R^2)^{-1}\to0$ as $R\to\infty$, proving nonexplosion. Finally, Step 2 of the proof of \thmref{thm:conv} ensures existence and uniqueness for the martingale problem for $\CA$.
\end{proof}

\medskip
\section*{Statement of AI Use}
The author used generative AI tools, including ChatGPT Astra 6.2 (OpenAI) and Claude Fable 5.2 (Anthropic), to explore the construction of examples in Theorem 3.2, to check proofs, notation conflicts and cross-references, to polish the language and to improve the \LaTeX{} formatting. The author takes full responsibility for the mathematical content of the paper.

\end{document}